\documentclass[11pt]{amsart}
\usepackage[foot]{amsaddr}

\usepackage[T1]{fontenc}
\usepackage[utf8]{inputenc}
\usepackage{lmodern}
\usepackage{microtype}
\usepackage[a4paper,margin=30mm]{geometry}

\usepackage{amssymb,mathtools}
\usepackage{romanbar}

\usepackage[table]{xcolor}
\usepackage{graphicx}
\usepackage{subcaption}
\usepackage{placeins}
\usepackage{booktabs}
\usepackage{siunitx}
\usepackage{enumitem}

\usepackage[numbers,sort&compress]{natbib}

\usepackage[
colorlinks=true,
linkcolor=blue!55!black,
citecolor=blue!55!black,
urlcolor=blue!55!black
]{hyperref}
\usepackage[nameinlink,noabbrev]{cleveref}

\newtheorem{theorem}{Theorem}[section]
\newtheorem{proposition}[theorem]{Proposition}
\newtheorem{lemma}[theorem]{Lemma}
\newtheorem{corollary}[theorem]{Corollary}
\theoremstyle{definition}
\newtheorem{assumption}[theorem]{Assumption}

\theoremstyle{remark}
\newtheorem{remark}[theorem]{Remark}

\crefname{assumption}{Assumption}{Assumptions}
\Crefname{assumption}{Assumption}{Assumptions}

\newcommand{\R}{\mathbb{R}}
\newcommand{\T}{\mathcal{T}}
\newcommand{\E}{\mathcal{E}}
\newcommand{\G}{\mathcal{G}}
\newcommand{\Lin}{\mathcal{L}}
\newcommand{\Rh}{\mathcal{R}_h}
\newcommand{\Rhd}{\mathcal{R}_h^{D}}
\newcommand{\Ih}{I_h}
\newcommand{\Eh}{E_h}
\newcommand{\Mh}{M_h}
\newcommand{\X}{X}
\newcommand{\dd}{\,\mathrm{d}x}
\newcommand{\norm}[1]{\left\lVert #1\right\rVert}
\newcommand{\abs}[1]{\left\lvert #1\right\rvert}
\newcommand{\ip}[2]{\left(#1,#2\right)}
\newcommand{\dual}[2]{\left\langle#1,#2\right\rangle}
\newcommand{\diver}{\operatorname{div}}
\newcommand{\Cb}{\mathbb{B}}
\newcommand{\Cs}{\mathbb{C}}
\newcommand{\tr}{\operatorname{tr}}

\title[Morley FEM for Nonlinear Plates]{Error Estimates of the Morley Finite Element Method for Nonlinear Plates with Stretching--Bending Blended Energy}

\author[Yimi Ai]{Yimi Ai\textsuperscript{1}}
\author[Shuo Yang]{Shuo Yang\textsuperscript{2}}
\author[Yi Zhu]{Yi Zhu\textsuperscript{3}}

\thanks{\textsuperscript{1}Qiuzhen College, Tsinghua University, Beijing, 100084, China (\href{mailto:aym24@mails.tsinghua.edu.cn}{\texttt{aym24@mails.tsinghua.edu.cn}})}
\thanks{\textsuperscript{2}Beijing Institute of Mathematical Sciences and Applications, Beijing, 101408, China (\href{mailto:shuoyang@bimsa.cn}{\texttt{shuoyang@bimsa.cn}})}
\thanks{\textsuperscript{3}Yau Mathematical Sciences Center, Tsinghua University, Beijing 100084, China; and Beijing Institute of Mathematical Sciences and Applications, Beijing 101408, China (\href{mailto:yizhu@tsinghua.edu.cn}{\texttt{yizhu@tsinghua.edu.cn}})}

\date{}

\begin{document}
	
	\begin{abstract}
		We establish a priori error estimates for a quadratic Morley finite element approximation of a preasymptotic stretching--bending blended energy for nonlinear prestrained plates of thickness $\theta \in (0,1]$. The nonconvex stretching term, weighted by $\theta^{-2}$, and the external load are discretized via a local $H^1$-conforming quadratic Lagrange reconstruction, yielding a $\theta$-independent first-order nonconforming consistency error. For an $H^3$-regular stationary point whose metric defect scales as $\mathcal{O}(\theta^\gamma)$ with $\gamma \geq 1$, we develop two complementary error analyses. First, when the second variation is uniformly coercive in a state-dependent energy norm combining bending and $\theta^{-1}$-weighted linearized stretching, we prove local existence and uniqueness of a discrete stationary point near the Morley interpolant, together with a broken $H^2$ error estimate achieving the optimal $\mathcal{O}(h)$ rate for fixed $\theta$ under mesh--thickness resolution conditions. Second, when the compressive part of the metric defect is sufficiently small of order $\mathcal{O}(\theta^2)$, an exact energy expansion establishes global quadratic energy growth and yields, without any mesh--thickness restriction, an $\mathcal{O}(h+\theta^{-1}h^2)$ bound on both the broken $H^2$ error and the $\theta^{-1}$-weighted metric-defect error for every global discrete minimizer. Three benchmark numerical experiments validate the theoretical convergence rates and illustrate the mesh--thickness behavior.
	\end{abstract}
	
	\maketitle
	
	
	
	\section{Introduction}
	\label{sec:introduction}
	
	\subsection{Problem statement}
	Thin elastic sheets with incompatible prescribed metrics may deform spontaneously into nontrivial shapes. Examples include differential growth of leaves and soft tissues \cite{MarderSharonSmithRoman2003,RodriguezHogerMcCulloch1994} in nature, as well as programmable shape changes in responsive gels and elastomers \cite{KleinEfratiSharon2007,NojoomiArslanLeeYum2018,AharoniXiaZhangKamienYang2018}. 
	Rigorous dimension reduction from three-dimensional elasticity via $\Gamma$-convergence leads to limiting $2d$ theories as the thickness tends to zero \cite{FrieseckeJamesMuller2002,FrieseckeJamesMuller2006}. 
	This theory has been extended in \cite{BhattacharyaLewickaSchaeffner2016} to prestrained plates with a prescribed metric $g$, which is the setting considered in the present work. 
	
	We consider the preasymptotic energy in \cite[Section~2.2]{BonitoGuignardMorvant2024}.
	Let $\Omega\subset\R^2$ be a bounded Lipschitz domain, let $0<\theta\leq1$, and fix Lam\'e parameters $\mu>0$ and $\lambda\geq0$.  The prescribed target metric $g:\Omega\to\mathbb{R}^{2\times2}$ is also fixed.
	We define the admissible set 
	\begin{equation}\label{admissible-intro}
		\mathcal A_D:=\big\{y\in H^2(\Omega;\mathbb{R}^3) \,\,\, \text{s.t.} \,\,\,
		y=y_{_D}\,, \,\, \text{$\nabla y=\nabla y_{_D}$ on $\Gamma_D$}\big\}\,,
	\end{equation}
	where Dirichlet boundary data are given by trace and trace of gradient of a function $y_{_D}\in H^2(\Omega;\mathbb{R}^3)$.  We assume the Dirichlet boundary $\Gamma_D\subset\partial\Omega$ is non-empty.
	Given the external load $f\in L^2(\Omega;\R^3)$ and denoting the metric defect as $\G(y):=(\nabla y)^T\nabla y-g$, the goal is to compute the equilibrium deformation $y=(y_1,y_2,y_3)\in\mathcal A_D$ by solving 
	\begin{equation}
		\begin{aligned}
			&\min_{y\in\mathcal A_D}\E_\theta(y),\qquad
			\E_\theta(y):=E^B(y)+\theta^{-2}E^S(y)-\ip{f}{y},\\
			&E^B(y):=\frac1{24}\sum_{m=1}^3\int_\Omega
			\left[2\mu\abs{g^{-1/2}D^2y_mg^{-1/2}}^2
			+\frac{2\mu\lambda}{2\mu+\lambda}
			\bigl(\tr(g^{-1/2}D^2y_mg^{-1/2})\bigr)^2\right]\dd,\\
			&E^S(y):=\frac18\int_\Omega
			\left[2\mu\abs{g^{-1/2}\G(y)g^{-1/2}}^2
			+\lambda\bigl(\tr(g^{-1/2}\G(y)g^{-1/2})\bigr)^2\right]\dd.
		\end{aligned}
		\label{eq:continuous-minimization}
	\end{equation}
	We assume the following conditions on the given metric: 
	\begin{equation}
		g\in W^{1,\infty}(\Omega;\R^{2\times2}_{\rm sym}),\qquad
		g_{\min}I_2\preceq g(x)\preceq g_{\max}I_2
		\quad\text{a.e. in }\Omega,
		\label{eq:metric-data}
	\end{equation}
	with $0<g_{\min}\leq g_{\max}<\infty$. 
	
	For symmetric $2\times2$ matrices $A$, we introduce the coefficient operators
	\begin{equation}
		\begin{aligned}
			\Cb A:=\frac{\mu}{6}g^{-1}Ag^{-1}
			+\frac{\mu\lambda}{6(2\mu+\lambda)}\tr(g^{-1}A)g^{-1}, \quad 
			\Cs A:=\frac{\mu}{4}g^{-1}Ag^{-1}
			+\frac{\lambda}{8}\tr(g^{-1}A)g^{-1}.
		\end{aligned}
		\label{eq:material-operators}
	\end{equation}
	The operator $\Cb$ acts componentwise on Hessians of vector fields.
	Thus, \eqref{eq:continuous-minimization} can be rewritten as  
	\begin{equation}
		\begin{gathered}
			\E_\theta(y)=\tfrac12\norm{D^2y}_{\mathrm b}^2
			+\theta^{-2}\norm{\G(y)}_{\mathrm s}^2-\ip{f}{y}, \quad
			\norm{H}_{\mathrm b}^2:=\ip{\Cb H}{H},\quad
			\norm{A}_{\mathrm s}^2:=\ip{\Cs A}{A}. 
		\end{gathered}
		\label{eq:weighted-energy}
	\end{equation}
	Both operators are self-adjoint and uniformly positive definite on symmetric matrices. 
	In particular,
	\begin{equation}
		\begin{aligned}
			b_*\norm{H}_{L^2}^2&\leq\norm{H}_{\mathrm b}^2
			\leq b^*\norm{H}_{L^2}^2,
			&b_*&:=\frac{\mu}{6g_{\max}^2},\\
			s_*\norm{A}_{L^2}^2&\leq\norm{A}_{\mathrm s}^2
			\leq s^*\norm{A}_{L^2}^2,
			&s_*&:=\frac{\mu}{4g_{\max}^2}.
		\end{aligned}
		\label{eq:material-equivalence}
	\end{equation}
	The upper constants depend only on $\lambda$, $\mu$, and $g_{\min}$.
	Since \eqref{eq:metric-data} implies $g^{-1}\in W^{1,\infty}(\Omega;\R_{\rm sym}^{2\times2})$, it follows from \eqref{eq:material-operators} that
	\[
	\Cb,\Cs\in W^{1,\infty}\bigl(
	\Omega;\mathcal L(\R_{\rm sym}^{2\times2},
	\R_{\rm sym}^{2\times2})\bigr).
	\]
	Unless stated otherwise, constants appearing in the rest of paper may depend on the fixed material parameters and metric bounds, including $\norm{g}_{W^{1,\infty}}$, as well as the domain, boundary condition, and mesh shape regularity, but not on $\theta$ and meshsize $h$.   
	
	Moreover, we note that in the bending regime considered in \cite{BhattacharyaLewickaSchaeffner2016,BonitoGuignardNochettoYang2022}, letting the thickness $\theta\to0$ in $\E_{\theta}$ and assuming boundedness yield a minimization problem for $E^B$ subject to the exact metric constraint $\nabla y^T\nabla y=g$ almost everywhere. In contrast, the blended energy in \eqref{eq:continuous-minimization} allows for a small but positive thickness $\theta$ and a competition between the bending and stretching energies. In particular, its minimizer may exhibit a metric defect, so that $\G(y)$ is nonzero but typically small, with a scaling in $\theta$. 
	
	\subsection{Numerical analysis literature}
	There are several numerical methods proposed on these models. The bending energy minimization problem with the hard constraint $\nabla y^T\nabla y=g$ has been approximated using discrete Kirchhoff triangles \cite{Bartels2013,bartels2017bilayer,bartels2022stable}, interior penalty discontinuous Galerkin method \cite{bonito2021dg}, local discontinuous Galerkin methods \cite{BonitoGuignardNochettoYang2022,BonitoGuignardNochettoYang2023,bonito2024gamma}, and Specht triangles \cite{LiMing2023}.
	For the stretching-bending blended energy, \cite{BonitoGuignardMorvant2024} develops an $H^1$-conforming discretization with a reconstructed Hessian. 
	These studies on both models establish $\Gamma$-convergence results, which only ensure convergence of discrete almost global minimizers without rates, and a priori error estimates for their finite element approximations remain open.
	
	The first difficulty in developing an error analysis for \eqref{eq:continuous-minimization} is the nonconvexity of the stretching-bending blended energy (which is not even rank-one convex). 
	The Euler-Lagrange equation associated with $\E_{\theta}$ is nonlinear, and a typical framework of finite element error analysis for nonlinear elliptic PDEs is the local approximation theory for branches of nonsingular solutions by Brezzi, Rappaz, and Raviart \cite{BrezziRappazRaviart1980}.    
	For instance, for nonlinear von K\'arm\'an equations, optimal-order a priori error estimates near nonsingular solutions have been proved for conforming finite element approximations \cite{Brezzi1978}, Morley FEM \cite{MallikNataraj2016}, and $C^0$ interior penalty discontinuous Galerkin method \cite{BrennerNeilanReiserSung2017}.
	More generally, \citet{CarstensenMallikNataraj2021} established a priori and a posteriori error estimates near nonsingular solutions for conforming and nonconforming finite element approximations of a class of semilinear elliptic problems with trilinear nonlinearities.   
	
	One approach to a priori error estimates for global finite element minimizers of nonconvex energies is to combine discrete minimality with a quantitative estimate of how the energy grows away from an exact minimizer. For a class of polyconvex elastic energies under small loads, \citet{CarstensenDolzmann2004} used a quantitative stability estimate to bound the gradient error of any global discrete minimizer by the corresponding interpolation error on sufficiently fine meshes. For a relaxed two-well energy in two dimensions, \citet{CarstensenDolzmann2015} showed that, in suitable coordinates, an energy gap controls the deformation gradient error.

	A second difficulty is that the stretching energy penalizes the metric defect with weight $\theta^{-2}$ relative to bending, so the treatment of the discrete metric becomes particularly important.
	For the linear Naghdi shell model, \cite{ArnoldBrezzi1997} used weighted local projections in part of the shear and membrane energies and they proved a quasi-optimal error estimate in a mixed norm with a constant independent of the shell thickness.
	A closer analogue for the Morley discretization of \eqref{eq:continuous-minimization} is the singular perturbed scalar problem $\varepsilon^2\Delta^2 u-\Delta u=f$.
	It was shown in \cite{NilssenTaiWinther2001} that the standard Morley method can fail to converge to the limiting Poisson problem, and authors obtained uniform convergence in the energy norm by using an element conforming in $H^1$ but nonconforming in $H^2$.
	In \cite{WangXuHu2006} authors instead kept the Morley space and recovered uniform convergence by using the continuous piecewise linear nodal interpolant in both the gradient term and the load.
	
	\subsection{A roadmap and our contributions}
	We establish a priori error estimates for a quadratic Morley approximation of \eqref{eq:continuous-minimization}.  
	The weight $\theta^{-2}$ amplifies errors associated with the nonconvex stretching term, while nonconvexity allows several stable equilibria to coexist.  
	Our local analysis identifies mesh conditions under which the method approximates a prescribed stable equilibrium with first-order accuracy in broken $H^2$ norm for fixed $\theta$.  
	Under a condition of sufficiently small compression, a second argument gives an error bound for every global discrete minimizer without a mesh--thickness restriction.
	
	Both arguments concern a stationary point $y\in H^3(\Omega;\R^3)\cap\mathcal A_D$ satisfying the metric defect condition $\norm{\G(y)}_{L^2}\leq C_m\theta^\gamma$ for some $\gamma\geq1$ (Assumption~\ref{ass:metric-scale}).  
	The case $\gamma=1$ holds naturally when the scaled stretching energy $\theta^{-2}E^S(y)$ is uniformly bounded.  
	In the subsequent analysis, we denote
	\[
	Y:=1+\norm{y}_{H^3(\Omega)},\qquad
	\ell_h:=1+\left|\log\frac{h}{\operatorname{diam}(\Omega)}\right|.
	\]
	
	\subsubsection{Morley discretization and nonconforming consistency}
	The Morley element provides a piecewise constant Hessian for the bending energy, but its functions need not belong to $H^1(\Omega;\R^3)$.
	To properly discretize the stretching and the load terms, we reconstruct a continuous piecewise quadratic deformation.  
	The discrete energy is
	\begin{equation}\label{eq:discrete-energy-intro}
		\E_{\theta,h}(z_h)
		=\frac12\norm{D_h^2z_h}_{\mathrm b}^2
		+\theta^{-2}\norm{\G(\Rhd z_h)}_{\mathrm s}^2
		-\ip{f}{\Rhd z_h},
		\qquad z_h\in\mathbf M_h^D.
	\end{equation}
	Here $\mathbf M_h^D$ denotes the Morley finite element space with the Dirichlet boundary conditions incorporated by prescribing the corresponding degrees of freedom on $\Gamma_D$.
	The affine reconstruction $\Rhd$ preserves vertex values and averages the two traces at interior edge midpoints.  
	Its linear part $\Rh$ acts on the Morley finite element space $\mathbf M_h^0$ associated with homogeneous Dirichlet boundary conditions.
	
	A key advantage of the reconstruction operator $\Rhd$ in \eqref{eq:discrete-energy-intro} is that it enables us to exploit the Euler--Lagrange equation satisfied by the exact deformation in the consistency analysis.
	Indeed, both the stretching and load terms in the discrete first variation $\mathcal F_{\theta,h}:=D\E_{\theta,h}$ are evaluated against the same $H^1$-conforming test function $\Rh\varphi_h$.
	By the continuous Euler--Lagrange equation and the associated natural boundary conditions, their combined contribution can be expressed entirely in terms of bending quantities.
	This avoids estimating the stretching term separately with its singular prefactor $\theta^{-2}$.
	Consequently, Lemma~\ref{lem:consistency-exact} establishes the first-order consistency estimate
	\begin{equation}\label{eq:consistency-est-intro}
		\abs{\mathcal F_{\theta,h}(y)[\varphi_h]}
		\lesssim h\norm{y}_{H^3}\norm{D_h^2\varphi_h}_{L^2}
		\qquad\forall\varphi_h\in\mathbf M_h^0,
	\end{equation}
	with a constant independent of $\theta$.
	\subsubsection{Local approximation of a stable equilibrium}
	Following \citet{BrezziRappazRaviart1980}, we seek a discrete
	stationary point near the Morley interpolant $\Ih y$.  
	For a discrete energy $\E_h$ with variation space $X_h$ and $\mathcal F_h:=D\E_h$, the local argument requires three estimates in a suitable norm $\norm{\cdot}_h$ on $X_h$:
	\begin{equation}\label{eq:local-fw-cond-intro}
		\begin{aligned}
			D\mathcal F_h(\Ih y)[v_h,v_h]
			&\geq\beta_h\norm{v_h}_h^2
			\qquad\forall v_h\in X_h,\\
			\norm{\mathcal F_h(\Ih y)}_{h,*}&\leq\eta_h,\\
			\operatorname{Lip}_{B_r(\Ih y)}(D\mathcal F_h)&\leq L_h(r).
		\end{aligned}
	\end{equation}
	Here $\norm{\cdot}_h$ defines the closed ball $B_r(\Ih y)$ and induces the dual norm $\|\cdot\|_{h,*}$.  
	If $\beta_h>0$ and
	\[
	\frac{\eta_h}{\beta_h}\leq\frac r2,\qquad
	\frac{rL_h(r)}{\beta_h}\leq\frac12,
	\]
	the map $z_h\mapsto z_h-[D\mathcal F_h(\Ih y)]^{-1}\mathcal F_h(z_h)$ is a contraction of $B_r(\Ih y)$ into itself.  
	Its unique fixed point $y_h$ satisfies $\norm{y_h-\Ih y}_h\leq 2\eta_h/\beta_h$.  For $\E_h=\E_{\theta,h}$, the choice of norm determines how the estimates in \eqref{eq:local-fw-cond-intro} scale with $\theta$.
	
	\smallskip
	\noindent\textbf{Stability.}
	We note that the stretching terms in $D^2\E_{\theta}$ can be negative when the material is under compression. 
	We impose a stability condition on the stationary point $y$, requiring the full second variation to control both the bending and the linearized metric change $\Lin_y(v)=(\nabla y)^T\nabla v+(\nabla v)^T\nabla y$:
	\begin{equation}\label{eq:stab-cond-intro}
		D^2\E_\theta(y)[v,v]\geq\beta\norm{v}_{\theta,y}^2,\qquad
		\norm{v}_{\theta,y}^2
		:=\norm{D^2v}_{L^2}^2+\theta^{-2}\norm{\Lin_y(v)}_{L^2}^2,
		\quad v\in\X,
	\end{equation}
	where $\X$ is the space of homogeneous variations and $\beta>0$ is independent of $\theta$ (Assumption~\ref{ass:continuous-stability}).
	This makes $y$ a strict local minimizer.  
	On $X_h=\mathbf M_h^0$ we take
	\begin{equation}\label{eq:discrete-energy-norm-intro}
		\norm{v_h}_{\theta,y,h}^2
		:=\norm{D_h^2v_h}_{L^2}^2
		+\theta^{-2}\norm{\Lin_y(\Rh v_h)}_{L^2}^2.
	\end{equation}
	For each fixed $\theta$, a compactness argument transfers coercivity to the discrete linearization at $y$ for $h\leq h_{\rm stab}(\theta)$.
	A perturbation estimate then yields $\beta_h=\beta/4$ at $\Ih y$ when $hY/\theta$ is sufficiently small (Lemmas~\ref{lem:discrete-coercivity-exact} and~\ref{lem:coercivity-interpolant}).
	
	\smallskip
	\noindent\textbf{Residual at the interpolant.}
	The consistency estimate controls $\mathcal F_{\theta,h}(y)$.
	In the estimate of $\mathcal F_{\theta,h}(\Ih y)-\mathcal F_{\theta,h}(y)$, the critical term coupling the metric defect to the reconstructed interpolation error $e_h:=\Rhd\Ih y-y$ is $\frac{2}{\theta^2}\ip{\Cs\G(y)}{\Lin_{e_h}(\Rh\varphi_h)}$.
	Pairing $\nabla e_h$ in $L^{2p/(p-2)}$ with $\nabla\Rh\varphi_h$ in $L^p$ leads to, for $4\leq p<\infty$,
	\[
	\norm{\Lin_{e_h}(\Rh\varphi_h)}_{L^2}
	\lesssim \sqrt p\,h^{2-2/p}Y\norm{\varphi_h}_{\theta,y,h}.
	\]
	Choosing $p$ of order $\ell_h$ improves the factor $h^{3/2}$ obtained with $p=4$ to $h^2\sqrt{\ell_h}$ (Corollary~\ref{cor:unequal-exponent-product}).  
	With the assumed metric-defect scale, Lemma~\ref{lem:interpolant-residual} thus shows, for $hY\lesssim\theta$,
	\[
	\eta_h:=\norm{\mathcal F_{\theta,h}(\Ih y)}_{\theta,y,h,*}
	\lesssim hY+h^2\sqrt{\ell_h}\,\theta^{\gamma-2}Y.
	\]
	
	\smallskip
	\noindent\textbf{Nonlinear neighborhood and mesh resolution.}
	The bending contribution to $D\mathcal F_{\theta,h}$ is independent of the deformation and hence cancels in the Lipschitz estimate.
	In the stretching terms, the estimate $\norm{\Lin_y(\Rh v_h)}_{L^2}\leq\theta\norm{v_h}_{\theta,y,h}$ recovers one power of $\theta$, and Lemma~\ref{lem:lipschitz-derivative} yields
	\[
	L_h(r)\lesssim\theta^{-1}+\theta^{-2}(r+h^{3/2}Y).
	\]
	For $hY\lesssim\theta$, taking $r=c_1\theta$ with $c_1$ sufficiently small we obtain $rL_h(r)\leq\beta_h/2$.  
	
	Since $r=c_1\theta$ and $\beta_h=\beta/4$, the condition $\eta_h/\beta_h\leq r/2$ is satisfied provided that both terms in the residual estimate for $\eta_h$ are bounded by a sufficiently small multiple of $\theta$.
	Together with the stability threshold, this leads to the mesh conditions
	\begin{equation}\label{eq:main-smallness-intro}
		h\leq h_{\rm stab}(\theta),\qquad
		hY\leq c_0\theta,\qquad
		h^2\sqrt{\ell_h}\,\theta^{\gamma-2}Y\leq c_0\theta.
	\end{equation}
	For $c_0$ sufficiently small, Theorem~\ref{thm:main-error} establishes the existence of a unique stationary point $y_h$ in $B_{c_1\theta}(\Ih y)$.  
	It is a local minimizer of $\E_{\theta,h}$ and satisfies the error estimate 
	\[
	\norm{D_h^2(y_h-y)}_{L^2}
	\lesssim hY\bigl(1+h\sqrt{\ell_h}\,\theta^{\gamma-2}\bigr).
	\]
	For $\gamma=1$ and $Y=\mathcal O(1)$, the last two conditions in \eqref{eq:main-smallness-intro} reduce to $h\ell_h^{1/4}\lesssim\theta$, while $h\sqrt{\ell_h}\lesssim\theta$ makes the first-order error bound uniform in $\theta$ (Remark~\ref{cor:explicit-mesh}).
	The same estimates ensure quadratic convergence of Newton's method from sufficiently close initial data (Remark~\ref{rem:newton-method}).
	We emphasize that the state-dependent norms $\norm{\cdot}_{\theta,y}$ and $\norm{\cdot}_{\theta,y,h}$ appear only in the analysis; the iterations require only the computation of the first and second variations of the energy $\E_{\theta,h}$.
	
	The choice of norm in \eqref{eq:stab-cond-intro} affects both the strength of the stability assumption and the resulting mesh conditions.
	Requiring coercivity \eqref{eq:stab-cond-intro} only in the $H^2$ seminorm weakens the assumption but loses the weighted control of the linearized metric in the discrete analysis, reducing the contraction radius from order $\theta$ to $\theta^2$.
	Conversely, adding $\theta^{-1}\norm{\nabla v}_{L^2}^2$ to the squared norm in \eqref{eq:stab-cond-intro} allows for a contraction radius of order $\theta^{1/2}$, but the stronger uniform coercivity assumption fails for the benchmark example in Section~\ref{subsec:num-cylinder}. See Remark~\ref{rem:choice-stability-norm} for further discussion.
	
	\subsubsection{Global discrete minimizers and quadratic energy growth}
	We also consider a global argument, motivated by \cite{CarstensenDolzmann2004,CarstensenDolzmann2015}, that combines discrete minimality with a lower bound on the energy gap.
	For the plate energy \eqref{eq:weighted-energy}, we now consider the case in which an equilibrium material state $y$ satisfies the condition
	\begin{equation}\label{eq:metric-cond-intro}
		\norm{\G(y)_-}_{L^2}\leq c_{\rm cmp}\theta^2
	\end{equation}
	with $c_{\rm cmp}$ sufficiently small, i.e., the material is not subject to significant compression.   
	Combined with an exact expansion of the energy, this condition ensures that, for every $v\in\X$,
	\begin{equation}\label{eq:continuous-global-growth-intro}
		\E_\theta(y+v)-\E_\theta(y)
		\geq c\norm{D^2v}_{L^2}^2
		+\theta^{-2}\norm{\G(y+v)-\G(y)}_{\mathrm s}^2.
	\end{equation}
	In particular, $y$ is the unique global minimizer.
	
	Since a Morley function need not be admissible for the continuous problem, we cannot apply \eqref{eq:continuous-global-growth-intro} directly to $y_h$. Instead, we use $\Ih y$ in a discrete counterpart of \eqref{eq:continuous-global-growth-intro}. 
	With an error measure $d_h(z_h,y)$, it therefore suffices to prove
	\begin{equation}\label{eq:global-discrete-energy-lb}
		\E_{\theta,h}(z_h)-\E_{\theta,h}(\Ih y)
		\geq c\,d_h(z_h,y)^2-\varepsilon_h d_h(z_h,y)-\sigma_h^2,
	\end{equation}
	where $\varepsilon_h$ and $\sigma_h$ measure the consistency and interpolation errors, respectively.
	The left-hand side is nonpositive at any global discrete minimizer $z_h=y_h$, so $d_h(y_h,y)\lesssim\varepsilon_h+\sigma_h$.
	
	To establish \eqref{eq:global-discrete-energy-lb}, we expand both $\E_{\theta,h}(z_h)$ and $\E_{\theta,h}(\Ih y)$ about the exact global minimizer $y$. 
	The difference of the first-order terms in these expansions is precisely $\mathcal F_{\theta,h}(y)[z_h-\Ih y]$, which is controlled by the consistency estimate \eqref{eq:consistency-est-intro}.
	Together with interpolation estimates, this gives $\varepsilon_h\lesssim hY$ and $\sigma_h\lesssim hY+h^2Y^2/\theta$ for the following error measure (Theorem~\ref{thm:energy-comparison}):
	\[
	d_h(y_h,y):=\norm{D_h^2(y_h-y)}_{L^2}
	+\theta^{-1}\norm{\G(\Rhd y_h)-\G(y)}_{L^2}
	\lesssim hY+\frac{h^2}{\theta}Y^2.
	\]
	This bound holds without additional mesh--thickness resolution conditions and reduces to $\mathcal O(hY)$ provided, in addition, that $hY\lesssim\theta$. 
	Moreover, assumption \eqref{eq:metric-cond-intro} guarantees discrete coercivity at $y$ without requiring the threshold $h_{\rm stab}(\theta)$ used in the local framework.
	Under the last two conditions in \eqref{eq:main-smallness-intro}, with a possibly different sufficiently small constant, every global discrete minimizer lies in $B_{c_1\theta}(\Ih y)$.
	Therefore, the locally constructed stationary point near $\Ih y$, with $y$ satisfying \eqref{eq:metric-cond-intro}, is the unique global discrete minimizer (Corollary~\ref{cor:local-global-identification}).
	
	\subsubsection{Outline}
	The remainder of the paper is organized as follows.
	Sections~\ref{sec:continuous} and~\ref{sec:discrete} introduce the variational problem and the Morley method, respectively.
	Sections~\ref{sec:stability-consistency} and~\ref{subsec:energy-comparison} develop the local and global error analyses.
	Section~\ref{sec:numerics} describes the implementation and the Newton solvers.
	Two benchmark examples illustrate the distinction between the results: in the first example, the manufactured solution is the unique global minimizer, whereas in the second example, the solution and its reflection are distinct, locally stable global minimizers.
	These examples accordingly fit into the global and local error estimate frameworks, respectively.
	In both cases, we observe first-order convergence in the broken $H^2$ seminorm on sufficiently fine meshes.
	We also computationally investigate the mesh--thickness resolution condition and study free disks with prescribed positive or negative Gaussian curvature.
	Section~\ref{sec:conclusion} summarizes and concludes the paper.
	
	\section{Continuous problem and stable stationary points}
	\label{sec:continuous}
	
	\subsection{Variational setting}
	Let $\Gamma_D\subset\partial\Omega$ be nonempty and $|\Gamma_D|>0$, and $\Gamma_N:=\partial\Omega\setminus\Gamma_D$. 
	We define
	\begin{equation}
		\begin{aligned}
			H_D^1(\Omega;\R^3)
			&:=\{v\in H^1(\Omega;\R^3):v=0\text{ on }\Gamma_D\},\\
			\X=H_D^2(\Omega;\R^3)
			&:=\{v\in H^2(\Omega;\R^3):
			v=0,\ \partial_n v=0\text{ on }\Gamma_D\}.
		\end{aligned}
		\label{eq:mixed-spaces}
	\end{equation}
	Let $y_{_D}\in H^3(\Omega;\mathbb{R}^3)$ be a lifting of the prescribed Dirichlet boundary data on $\Gamma_D$, and set $\mathcal A_D:=y_{_D}+\X$, the admissible set of functions $y\in H^2(\Omega;\mathbb{R}^3)$ satisfying the clamped boundary conditions $y=y_{_D}$ and $\nabla y=\nabla y_{_D}$ on $\Gamma_D$.
	The clamped boundary condition eliminates the affine kernel of $D^2$, and therefore
	\begin{equation}\label{eq:partial-clamped-poincare}
		\norm{v}_{H^2(\Omega)}\leq C_D\norm{D^2v}_{L^2(\Omega)} \qquad\forall v\in\X.
	\end{equation}
	
	For $v,y\in H^2(\Omega;\R^3)$, we define the metric defect and its linearization by
	\begin{equation}
		\G(y):=(\nabla y)^T\nabla y-g,
		\qquad
		\Lin_y(v):=(\nabla v)^T\nabla y+(\nabla y)^T\nabla v.
		\label{eq:metric-operators}
	\end{equation}
	The embedding $H^2(\Omega)\hookrightarrow W^{1,4}(\Omega)$ in $\Omega\subset\mathbb{R}^2$ implies $\G(y),\Lin_y(v)\in L^2(\Omega;\R^{2\times2})$.
	
	\begin{proposition}[Existence of a global minimizer]
		\label{prop:continuous-existence}
		For every fixed $\theta>0$, the functional \eqref{eq:continuous-minimization}
		has a minimizer in $\mathcal A_D$.
	\end{proposition}
	
	\begin{proof}
		Inequalities \eqref{eq:partial-clamped-poincare} and \eqref{eq:material-equivalence}, together with Young's inequality, give
		\[
		\E_\theta(y_{_D}+v)
		\geq c\norm{D^2v}_{L^2(\Omega)}^2-C,
		\]
		where $C$ may depend on $\theta$, $y_{_D}$, and $f$.  Hence a minimizing sequence is bounded in $H^2$.  After extraction it converges weakly in $H^2$ and strongly in $W^{1,4}$.  Consequently the metric defects converge strongly in $L^2$, the load term converges, and the bending term is weakly lower semicontinuous. The direct method then completes the proof.
	\end{proof}
	
	The first variation of $\E_\theta$ at $z\in\mathcal A_D$ is the functional
	$\mathcal F_\theta(z)\in\X^*$ given by
	\begin{equation}
		\begin{aligned}
			\mathcal F_\theta(z)[\varphi]
			:={}&\ip{\Cb D^2z}{D^2\varphi}
			+\frac{2}{\theta^2}\ip{\Cs\G(z)}{\Lin_z(\varphi)}
			-\ip{f}{\varphi},
			\qquad \varphi\in\X.
		\end{aligned}
		\label{eq:continuous-residual}
	\end{equation}
	A stationary point $y\in\mathcal A_D$ satisfies
	\begin{equation}
		\mathcal F_\theta(y)[\varphi]=0
		\qquad\forall\varphi\in\X.
		\label{eq:continuous-stationarity}
	\end{equation}
	For smooth $y$, the formal Euler-Lagrange equation is
	\begin{equation}
		\diver\diver(\Cb D^2y)
		-\frac{4}{\theta^2}\diver\!\bigl(\nabla y\,\Cs\G(y)\bigr)=f
		\quad\text{in }\Omega.
		\label{eq:strong-equilibrium}
	\end{equation}
	Indeed, $\Cs\G(y)$ is symmetric and $(\Cs\G(y)):\Lin_y(v)=2(\nabla y\,\Cs\G(y)):\nabla v$.
	The divergence of a component-wise matrix field is taken row-wise. 
    
    The Fr\'echet derivative of \eqref{eq:continuous-residual} at $y$ is the
	symmetric bilinear form
	\begin{equation}
		\begin{aligned}
			a_{\theta,y}(v,\varphi)
			&:=D\mathcal F_\theta(y)[v,\varphi] \\ 
			&=\ip{\Cb D^2v}{D^2\varphi}
			+\frac{2}{\theta^2}\ip{\Cs\Lin_y(v)}{\Lin_y(\varphi)}+\frac{4}{\theta^2}
			\int_\Omega (\Cs\G(y)):\bigl((\nabla v)^T\nabla\varphi\bigr)\dd.
		\end{aligned}
		\label{eq:continuous-linearization}
	\end{equation}
	
	\subsection{Euler-Lagrange equation}
	\label{subsec:weak-natural-equilibrium}
	Let $y\in H^3(\Omega;\R^3)\cap\mathcal A_D$ satisfy \eqref{eq:continuous-stationarity}.  
	We define 
	\begin{equation}
		M_y:=\Cb D^2y\in H^1(\Omega;\R^{3\times2\times2}),\qquad
		S_y:=\frac{4}{\theta^2}\nabla y\,\Cs\G(y)
		\in L^2(\Omega;\R^{3\times2}).
		\label{eq:stretching-flux}
	\end{equation}
	The regularity of $M_y$ follows from \eqref{eq:metric-data}, and
	\begin{equation}
		\norm{M_y}_{H^1}\leq C\norm{y}_{H^3}.
		\label{eq:bending-moment-bound}
	\end{equation}
	By symmetry of $\Cs\G(y)$, \eqref{eq:continuous-stationarity} can be rewritten as
	\begin{equation}
		\ip{M_y}{D^2\varphi}+\ip{S_y}{\nabla\varphi}-\ip{f}{\varphi}=0
		\qquad\forall\varphi\in\X.
		\label{eq:stationarity-flux-form}
	\end{equation}
	For an open straight side $e$ contained in $\Gamma_N$, we fix a unit tangent $t_e$ and let $n_e$ be the outer unit normal.  
	We define two components of $M_y$ as
	\[
	m_{nn,e}(y):=n_e^TM_y n_e,\qquad
	m_{nt,e}(y):=t_e^TM_y n_e.
	\]
	
	\begin{proposition}[Euler-Lagrange equation and natural boundary conditions]
		\label{prop:natural-equilibrium-consequence}
		Every stationary point $y\in H^3(\Omega;\R^3)$ satisfies  
		\begin{equation}
			S_y-\diver M_y\in H(\diver;\Omega)^3,\qquad
			-\diver(S_y-\diver M_y)=f
			\quad\text{a.e. in }\Omega.
			\label{eq:interior-flux-equilibrium}
		\end{equation}
		Moreover, on every open straight side $e$ contained in $\Gamma_N$, 
		\begin{equation}
			m_{nn,e}(y)=0, \quad (S_y-\diver M_y)n_e=\partial_{t_e}m_{nt,e}(y)
			\quad\text{in the sense of distribution}. 
			\label{eq:natural-moment}
		\end{equation}
		Consequently, for a segment $e'\subset\overline e$ with relative interior contained in $e$,
		\begin{equation}
			\dual{(S_y-\diver M_y)n_e}{\psi}_{e'}
			=-\ip{m_{nt,e}(y)}{\partial_{t_e}\psi}_{e'}
			\qquad\forall\psi\in H_0^1(e';\R^3).
			\label{eq:weak-free-edge-balance}
		\end{equation}
	\end{proposition}
	
	\begin{proof}
		Testing \eqref{eq:stationarity-flux-form} with $\varphi\in C_c^\infty(\Omega;\R^3)$ and integrating the first term once yields 
		\[(S_y-\diver M_y,\nabla\varphi)=(f,\varphi).\]
		It is clear that $S_y-\diver M_y$ is $L^2$, and its distributional divergence equals $-f\in L^2$.  
		This proves \eqref{eq:interior-flux-equilibrium} and defines its normal trace in $H^{-1/2}(\partial\Omega;\R^3)$.
		
		Substituting $f= -\diver(S_y-\diver M_y)$ into \eqref{eq:stationarity-flux-form} and
		integration by parts for the first and third term lead to
		\[
		\ip{M_yn}{\nabla\varphi}_{\partial\Omega}+\dual{(S_y-\diver M_y)n}{\varphi}_{\partial\Omega}=0. 
		\]
		Let $\varphi\in\X$ be smooth and supported near the relative interior of $e$ (only non-zero in the line segment $e$), then decomposing $\nabla\varphi$ in normal and tangential directions yields  
		\[
		\dual{(S_y-\diver M_y)n_e}{\varphi}_e
		+\ip{m_{nn,e}(y)}{\partial_{n_e}\varphi}_e
		+\ip{m_{nt,e}(y)}{\partial_{t_e}\varphi}_e=0.
		\]
		Further taking $\varphi=0$ on $e$ makes the first and third term vanishing, and thus $m_{nn,e}(y)=0$.  
		Integration by parts in the remaining tangential term proves \eqref{eq:natural-moment}.  
		Restriction to $e'$ and density of $C_c^\infty(e')$ in $H_0^1(e')$ prove \eqref{eq:weak-free-edge-balance}.
	\end{proof}
	
	When the coefficients and solution are sufficiently smooth, the free-edge relations \eqref{eq:natural-moment} become
	\begin{equation}
		m_{nn,e}(y)=0,\qquad
		- (\diver M_y)n_e-\partial_{t_e}m_{nt,e}(y)+S_y n_e=0
		\quad\text{on }e.
		\label{eq:classical-natural-boundary}
	\end{equation}
Thus \eqref{eq:strong-equilibrium} and \eqref{eq:classical-natural-boundary} are the classical strong-form Euler-Lagrange equation and natural boundary conditions corresponding to \eqref{eq:continuous-stationarity}. 
	
	\subsection{State-dependent energy norm}
	For $v\in\X$, we define an energy norm as 
	\begin{equation} \label{eq:continuous-stability-norm}
		\norm{v}_{\theta,y}^2:=\norm{D^2v}_{L^2}^2+\theta^{-2}\norm{\Lin_y(v)}_{L^2}^2.
	\end{equation}
	This is a norm on $\X$ by \eqref{eq:partial-clamped-poincare}.  
	It is the graph norm of the linearized metric operator $\Lin_y$ with the physical
	stretching weight $\theta^{-1}$.   
	The norm therefore corresponds, up to the fixed material and metric factors in
	\eqref{eq:material-equivalence}, to the first two positive definite terms of the second order variation \eqref{eq:continuous-linearization}; the remaining third term can be indefinite.
	
	For every fixed $\theta>0$, this norm is equivalent to the standard $H^2$ energy norm.  
	More precisely, for $y\in W^{1,\infty}(\Omega,\mathbb{R}^3)$, the Poincar\'e inequality and $\norm{\Lin_y(v)}_{L^2}\leq C\norm{\nabla y}_{L^\infty}\norm{D^2v}_{L^2}$ imply
	\begin{equation}
		\norm{D^2v}_{L^2}
		\leq\norm{v}_{\theta,y}
		\leq
		\left(1+C\theta^{-2}\norm{\nabla y}_{L^\infty}^2\right)^{1/2}
		\norm{D^2v}_{L^2}.
		\label{eq:state-norm-equivalence}
	\end{equation}
	The upper equivalence constant is not uniform as $\theta\to0$; this enables a parameter-explicit local analysis.
	We emphasize that the norm is an analytical device and is not used to assemble or solve the discrete equations.  
	Its dependence on the unknown exact state is a priori, analogous to stability and regularity constants evaluated at a nonsingular solution in local nonlinear approximation theory \citep{BrezziRappazRaviart1980,CarstensenMallikNataraj2021}.
	
	Let $y$ be a stationary point of \eqref{eq:continuous-minimization}. We assume $y$ satisfies the following two assumptions. 
	\begin{assumption}[Stable stationary point]
		\label{ass:continuous-stability}
		There exists $0<\beta\leq\min\{1,b_*\}$ independent of $\theta$ such that
		\begin{equation} \label{eq:continuous-coercivity}
			a_{\theta,y}(v,v)\geq\beta\norm{v}_{\theta,y}^2\qquad\forall v\in\X.
		\end{equation}
		The upper bound on $\beta$ is imposed without loss of generality by decreasing a positive coercivity constant.
	\end{assumption}
	
	This assumption asserts that $y$ is a strictly stable stationary point in the stated norm and thus a local minimizer.   
	Moreover, the effect of this norm choice on discrete stability and the sufficient mesh conditions will be discussed in Remark \ref{rem:choice-stability-norm}.
	
	\begin{assumption}[Metric-defect scale]
		\label{ass:metric-scale}
		There are $C_m>0$ and $\gamma\geq1$, independent of $h$ and $\theta$, such that
		\begin{equation}
			\norm{\G(y)}_{L^2(\Omega)}
			\leq C_m\theta^\gamma.
			\label{eq:metric-defect-scale}
		\end{equation}
	\end{assumption}
	
	The size of the metric defect enters the residual and error estimates in later sections.
	The scale $\gamma=1$ is natural for low-energy minimizers.  
	For instance, if the total energy, the bending energy and the load are uniformly controlled, comparison in \eqref{eq:continuous-minimization} gives $\theta^{-2}\norm{\G(y)}_{\mathrm s}^2\lesssim1$; \eqref{eq:material-equivalence} then gives \eqref{eq:metric-defect-scale} with $\gamma=1$.  
	Stronger scales, such as $\gamma=2$, occur for the manufactured family in \Cref{sec:numerics}.
	
	\section{Morley discretization and basic properties}
	\label{sec:discrete}
	
	\subsection{Morley finite element spaces}
	
	Let $\{\T_h\}_{h>0}$ be a shape-regular family of conforming triangulations of $\Omega$ into triangles. 
	For $K\in\T_h$ and an edge $e$, set $h_K:=\operatorname{diam}(K)$, $h_e:=\operatorname{diam}(e)$ and $h:=\max_{K\in\T_h}h_K$,  and let the piecewise constant meshsize function $h_{\T}$ be defined by $h_{\T}|_K=h_K$.  
	For $0<h\leq \operatorname{diam}(\Omega)$, we set $ \ell_h:=1+\left|\log\frac{h}{\operatorname{diam}(\Omega)}\right|$.
	Let $\mathcal E_h^i$ and $\mathcal E_h^b$ denote the set of interior and boundary edges.  We assume that the boundary decomposition is fitted by the mesh and write $\mathcal E_h^D$ and $\mathcal E_h^N$ for the boundary edges contained in $\Gamma_D$ and $\Gamma_N$, respectively.  
	Let $\mathcal V_h^D$ be the set of boundary vertices in $\Gamma_D$.  
	On every edge fix one unit normal $n_e$.
	
	The scalar homogeneous Morley space is
	\begin{equation}
		\begin{aligned}
			\Mh^0&:=\bigl\{v_h\in L^2(\Omega):
			v_h|_K\in\mathbb P_2(K),
			\ v_h\text{ is continuous at every mesh vertex},\\
			&v_h=0\text{ at vertices in }\mathcal V_h^D,
			\ \int_e[\partial_{n_e}v_h]=0,\quad e\in\mathcal E_h^i , \int_e\partial_{n_e}v_h=0,\quad e\in\mathcal E_h^D
			\bigr\}.
		\end{aligned}
		\label{eq:morley-space}
	\end{equation}
	For quadratic polynomials, the edge average of the normal derivative equals its midpoint value.  
	We denote the vector-valued space as $\mathbf M_h^0:=(\Mh^0)^3$.
	
	The affine Morley space $\mathbf M_h^D$ is obtained by prescribing the vertex values and normal-derivative moments from $y_{_D}$ on the clamped boundary $\Gamma_D$.
	Equivalently, $\mathbf M_h^D=\Ih y_{_D}+\mathbf M_h^0$,  where $\Ih$ is the componentwise Morley interpolant.  
	The broken gradient and Hessian are denoted by $\nabla_h$ and $D_h^2$.  
	On $\mathbf M_h^0$,
	\begin{equation}
		\norm{v_h}_{2,h}:=\norm{D_h^2v_h}_{L^2(\Omega)}
		\label{eq:broken-H2-norm}
	\end{equation}
	is a norm.  
	Indeed, a function in the kernel of $D_h^2$ is piecewise affine.
	Vertex continuity and continuity of the normal-derivative moments make it globally affine, while the two homogeneous conditions on any nondegenerate clamped side force that affine function to vanish.  
	We also recall the following discrete Poincar\'e inequality \citep{CarstensenMallikNataraj2021,Gallistl2015}: 
	\begin{equation}
		\norm{v_h}_{L^2}
		+\norm{\nabla_hv_h}_{L^2}
		\leq C\norm{v_h}_{2,h}
		\qquad\forall v_h\in\mathbf M_h^0,
		\label{eq:morley-discrete-sobolev}
	\end{equation}
	where $C$ is independent of $h$. 
	
	The standard local Morley interpolation estimates read
	\begin{equation}
		\norm{D_h^m(v-\Ih v)}_{L^2(K)}
		\leq Ch_K^{3-m}\abs{v}_{H^3(K)},
		\qquad m=0,1,2,\quad K\in\T_h.
		\label{eq:morley-interpolation-local}
	\end{equation}
	Consequently, after summation over the elements,
	\begin{equation}
		\sum_{m=0}^2
		h^m\norm{D_h^m(v-\Ih v)}_{L^2(\Omega)}
		\leq Ch^3\abs{v}_{H^3(\Omega)}.
		\label{eq:morley-interpolation-weighted}
	\end{equation}
	Moreover, for $2\leq q<\infty$, the following estimate is valid:  
	\begin{equation}
		\begin{aligned}
			\norm{\nabla_h(v-\Ih v)}_{L^q(K)}
			&\leq C_q h_K^{1+2/q}\abs{v}_{H^3(K)}.
		\end{aligned}
		\label{eq:morley-W1q-interpolation}
	\end{equation}
	In particular, the constants in \eqref{eq:morley-W1q-interpolation} can be chosen uniformly for $2\leq q\leq4$.  
	The Morley interpolation operator satisfies the elementwise Hessian projection property
	\begin{equation}\label{eq:morley-interp-hess-proj}
		D_h^2\Ih v=\Pi_0D^2v,
	\end{equation}
	where $\Pi_0$ is the elementwise $L^2$-projection onto constants.  
	We refer to \citep{CarstensenGaddamNatarajPaniShylaja2021,MallikNataraj2016,Gallistl2015} for more discussion on Morley interpolation.
	
	With the bending coefficient tensor $\Cb$, for $v\in H^3$ and $\varphi_h\in\mathbf M_h^0$ we have 
	\begin{equation}
		\label{eq:morley-interp-hess-proj-B}
		\ip{\Cb D_h^2(\Ih v-v)}{D_h^2\varphi_h}=\ip{(\Cb-\Pi_0\Cb)D_h^2(\Ih v-v)}{D_h^2\varphi_h}.
	\end{equation} 
	Here $\Pi_0$ acts on the coefficient tensor $\Cb$ componentwise. This follows from the fact that $D^2_h\varphi_h$ is constant on each element and \eqref{eq:morley-interp-hess-proj}.     
	In particular, $\Cb-\Pi_0\Cb$ vanishes for constant $g$.
	Moreover, \eqref{eq:morley-interp-hess-proj-B}, combined with $\norm{\Cb-\Pi_0\Cb}_{L^\infty(K)}\leq Ch_K\norm{\nabla\Cb}_{L^\infty(K)}$ and \eqref{eq:morley-interpolation-local}, yields   
	\begin{equation}
		\begin{aligned}
			&\left|\ip{\Cb D_h^2(\Ih v-v)}{D_h^2\varphi_h}\right|
			\leq Ch^2\norm{\nabla\Cb}_{L^\infty}\abs{v}_{H^3}
			\norm{\varphi_h}_{2,h}.
		\end{aligned}
		\label{eq:weighted-morley-defect}
	\end{equation}  
	
	We also consider an enriching operator $\Eh:\mathbf M_h^0\longrightarrow \X$.  
	Such an operator can be constructed in a fixed-degree $C^1$ macro-element space; see
	\citep{Gallistl2015,CarstensenGallistlNataraj2015,BrennerSungZhangZhang2013}.  
	We note that $\Eh$ preserves function values at vertices of $\mathcal{T}_h$. 
	The construction is performed with vanishing degrees of freedom only on $\Gamma_D$, and it preserves the mixed boundary conditions.  
	Denoting $\omega_K$ for the element patch on which the local construction over $K$ depends, we have estimates
	\begin{equation}
		\begin{aligned}
			\norm{D_h^m(v_h-\Eh v_h)}_{L^2(K)}
			&\leq Ch_K^{2-m}
			\norm{D_h^2v_h}_{L^2(\omega_K)},
			\quad m=0,1,2,\\
			\sum_{m=0}^2h^m
			\norm{D_h^m(v_h-\Eh v_h)}_{L^2(\Omega)}
			&\leq Ch^2\norm{v_h}_{2,h},
			\quad
			\norm{\Eh v_h}_{H^2}\leq C\norm{v_h}_{2,h}.
		\end{aligned}
		\label{eq:companion-estimates}
	\end{equation}
	Moreover, the enriching operator satisfies 
	\begin{equation}
		\int_K D_h^2(v_h-\Eh v_h)\dd=0
		\qquad\forall K\in\T_h.
		\label{eq:companion-moment}
	\end{equation}
	
	\subsection{An $H^1$-conforming reconstruction}\label{sec:H1recon-op}
	Let $S_h^2$ be the continuous quadratic Lagrange finite element space and set $S_{h,D}^2:=S_h^2\cap H_D^1(\Omega,\mathbb{R})$. 
	For each edge $e$, we let $m_e$ denote its midpoint, $K_e^+$ and $K_e^-$ be the two triangles sharing an interior edge $e$, and $K_e$ be the triangle adjacent to a boundary edge $e$. 
	For $v_h\in\Mh^0$, we define the $H^1$-conforming reconstruction $\Rh v_h$ by its quadratic Lagrange nodal values. At every mesh vertex $a$, we set $(\Rh v_h)(a)=v_h(a)$.
	At each edge midpoint, we set
	\begin{equation}\label{eq:Rh-midpt}
		(\Rh v_h)(m_e)=
		\begin{cases}
			\displaystyle
			\frac12\left((v_h|_{K_e^+})(m_e)+(v_h|_{K_e^-})(m_e)\right),
			& e\in\mathcal E_h^i,\\[6pt]
			(v_h|_{K_e})(m_e),
			& e\in\mathcal E_h^N,\\[2pt]
			0,  & e\in\mathcal E_h^D.
		\end{cases}
	\end{equation}
	These six nodal values determine a unique quadratic polynomial on each triangle. 
	This nodal prescription defines a linear map $\Rh:\Mh^0\to S_{h,D}^2$, which we apply componentwise to $\mathbf M_h^0$.
	
	For $z_h\in\mathbf M_h^D$, we define $\Rhd z_h\in(S_h^2)^3$ in the same way except prescribing
	\[
	(\Rhd z_h)(m_e)=y_{_D}(m_e)
	\qquad\text{for every }e\in\mathcal E_h^D.
	\]
	Since $z_h(a)=y_{_D}(a)$ at every $a\in\mathcal V_h^D$, the trace of $\Rhd z_h$ on each edge in $\mathcal E_h^D$ is the quadratic interpolant of $y_{_D}$ at its endpoints and midpoint. This reconstruction is affine, with linear part $\Rh$:
	\begin{equation}
		\Rhd(z_h+v_h)=\Rhd z_h+\Rh v_h
		\qquad
		\forall z_h\in\mathbf M_h^D,\quad v_h\in\mathbf M_h^0.
		\label{eq:affine-reconstruction-difference}
	\end{equation}
	
	Standard Oswald-type averaging and scaling arguments, as in \citep{KarakashianPascal2003}, give
	\begin{equation}
		\norm{D_h^m(v_h-\mathcal R_hv_h)}_{L^2(K)}^2
		\le
		C\sum_{e\subset\partial K}
		h_e^{1-2m}\norm{[v_h]}_{L^2(e)}^2,
		\qquad m=0,1,2.
		\label{eq:reconstruction-jump}
	\end{equation}
	We observe that the jump on an interior edge is a quadratic polynomial vanishing at both endpoints. Thus, the $1D$ Poincar\'e inequality and the scaled trace inequality yield $\norm{[v_h]}_{L^2(e)}\le Ch_e^{3/2}\norm{D_h^2v_h}_{L^2(\omega_e)}$.    
	Substituting it into \eqref{eq:reconstruction-jump}, we deduce the local estimate
	\begin{equation}
		\norm{D_h^m(v_h-\Rh v_h)}_{L^2(K)}
		\leq Ch_K^{2-m}
		\norm{D_h^2v_h}_{L^2(\omega_K)},
		\qquad m=0,1,2,
		\label{eq:reconstruction-local}
	\end{equation}
	where $\omega_K$ is the patch of elements sharing edges with $K$.  
	Summing \eqref{eq:reconstruction-local} over the finite-overlap patches yields
	\begin{equation}
		\sum_{m=0}^2h^m
		\norm{D_h^m(v_h-\Rh v_h)}_{L^2(\Omega)}
		\leq Ch^2\norm{v_h}_{2,h}.
		\label{eq:reconstruction-weighted}
	\end{equation}
	Together with the discrete Poincar\'e inequality \eqref{eq:morley-discrete-sobolev}, this yields
	\begin{equation}
		\norm{\nabla\Rh v_h}_{L^2}
		+\norm{D_h^2\Rh v_h}_{L^2}
		\leq C\norm{v_h}_{2,h}.
		\label{eq:reconstruction-stability}
	\end{equation}
	
	\begin{lemma}[Reconstructed gradient bounds]
		\label{lem:reconstruction-GN}
		For every $v_h\in\mathbf M_h^0$,
		\begin{equation}
			\norm{\nabla\Rh v_h}_{L^p}
			\leq C\sqrt p\,\norm{v_h}_{2,h},
			\quad 4\leq p<\infty.
			\label{eq:reconstruction-Lp}
		\end{equation}
		The constant $C$ is independent of $p$ and $h$.
	\end{lemma}
	
	\begin{proof}
		Write
		$\nabla\Rh v_h=\nabla\Eh v_h+\nabla(\Rh v_h-\Eh v_h)$.
		The standard two-dimensional Sobolev inequality and \eqref{eq:companion-estimates} lead to 
		\begin{equation}\label{eq:nabla-E-sob}
			\norm{\nabla\Eh v_h}_{L^p}
			\leq C\sqrt p\,\norm{\Eh v_h}_{H^2}
			\leq C\sqrt p\,\norm{v_h}_{2,h}.
		\end{equation}
		By \eqref{eq:companion-estimates} and
		\eqref{eq:reconstruction-local},
		\[
		\norm{\nabla(\Rh v_h-\Eh v_h)}_{L^2(K)}
		\leq Ch_K\norm{D_h^2v_h}_{L^2(\omega_K)}.
		\]
		The local inverse inequality therefore yields
		\[
		\norm{\nabla(\Rh v_h-\Eh v_h)}_{L^p(K)}
		\leq Ch_K^{2/p-1}
		\norm{\nabla(\Rh v_h-\Eh v_h)}_{L^2(K)}
		\leq Ch_K^{2/p}\norm{D_h^2v_h}_{L^2(\omega_K)}.
		\]
		Summing over $K$, using $\ell^2\hookrightarrow\ell^p$ and the bounded overlap of the patches, we deduce 
		\[
		\norm{\nabla(\Rh v_h-\Eh v_h)}_{L^p}\leq C\norm{v_h}_{2,h},
		\]
		and it, combined with \eqref{eq:nabla-E-sob}, implies \eqref{eq:reconstruction-Lp}.   
	\end{proof}
	
	\begin{lemma}[Reconstructed Morley interpolation]
		\label{lem:reconstructed-interpolation}
		Let $v\in H^3(\Omega;\R^3)\cap\mathcal A_D$.  
		Then, for $2\leq q<\infty$,
		\begin{equation}
			\begin{aligned}
				\norm{\nabla(\Rhd\Ih v-v)}_{L^q}
				\leq C_qh^{1+2/q}\norm{v}_{H^3}.
			\end{aligned}
			\label{eq:reconstructed-W1q}
		\end{equation}
	\end{lemma}
	
	\begin{proof}
		
		We rewrite 
		\[
		\Rhd\Ih v-v=(\Rhd\Ih v-\Ih v)+(\Ih v-v).
		\]
		The second term is estimated using the interpolation estimate \eqref{eq:morley-W1q-interpolation}.  
		It remains to estimate $\rho_h:=\Rhd\Ih v-\Ih v$.  This quadratic function vanishes
		at the vertices of $K$, while its midpoint values on an edge $e$ satisfy
		\[
		\abs{\rho_h|_K(m_e)}
		\leq Ch_K^2\abs{v}_{H^3(\omega_K)},
		\]
		which follows from the definition of $\Rh$ and a local interpolation estimate on interior edges, is trivial on $\Gamma_N$, and follows from $v=y_{_D}$ and the local interpolation estimate on $\Gamma_D$.  
		Expanding $\rho_h|_K$ in the quadratic midpoint basis and using the scaling argument lead to 
		\[
		\norm{\nabla_h\rho_h}_{L^q(K)}
		\leq C_qh_K^{1+2/q}\abs{v}_{H^3(\omega_K)}.
		\]
		Summing over $K$ and using the embedding $\ell^2\hookrightarrow\ell^q$ for $q\geq2$, we conclude that 
		\[
		\norm{\nabla(\Rhd\Ih v-v)}_{L^q(\Omega)}
		\leq C_qh^{1+2/q}\norm{v}_{H^3(\Omega)}.
		\]
	\end{proof}
	
	\begin{corollary}[Discrete Sobolev estimates]
		\label{cor:unequal-exponent-product}
		Let $v\in H^3(\Omega;\R^3)\cap\mathcal A_D$.  
		For $4\leq p<\infty$ we define $q_p:=\frac{2p}{p-2}$ so that $\frac12+\frac1{q_p}+\frac1p=1$. 
		Then $2<q_p\leq4$ and
		\begin{equation}
			\norm{\nabla (\Rhd\Ih v-v)}_{L^{q_p}}
			\norm{\nabla\Rh w_h}_{L^p}
			\leq C\sqrt p\,h^{2-2/p}
			\norm{v}_{H^3}\norm{w_h}_{2,h},
			\label{eq:unequal-product-fixed-p}
		\end{equation}
		for all $w_h\in\mathbf M_h^0$.  In particular, one may choose $p=p_h:=\max\left\{4,2\left|\log\frac{h}{\operatorname{diam}(\Omega)}\right|\right\}$ so that
		\begin{equation}
			\norm{\nabla (\Rhd\Ih v-v)}_{L^{q_{p_h}}}
			\norm{\nabla\Rh w_h}_{L^{p_h}}
			\leq Ch^2\sqrt{\ell_h}
			\norm{v}_{H^3}\norm{w_h}_{2,h}.
			\label{eq:unequal-product-log}
		\end{equation}
	\end{corollary}
	
	\begin{proof}
		Since $1+2/q_p=2-2/p$, the reconstructed interpolation estimate \eqref{eq:reconstructed-W1q} and \eqref{eq:reconstruction-Lp} give \eqref{eq:unequal-product-fixed-p}.  
		The interpolation constant is uniform because $q_p\in(2,4]$.  
		To obtain \eqref{eq:unequal-product-log}, take $p=p_h=\max\left\{4,2\left|\log\frac{h}{\operatorname{diam}(\Omega)}\right|\right\}$.
		Then $(h/\operatorname{diam}(\Omega))^{-2/p_h}\leq e$ and thus $h^{-2/p_h}$ is uniformly bounded. 
		We also note that $\sqrt{p_h}\leq C\sqrt{\ell_h}$.  
		Substituting into \eqref{eq:unequal-product-fixed-p}, we conclude \eqref{eq:unequal-product-log}. 
	\end{proof}
	
	The preceding tools imply the following compactness result.
	\begin{lemma}[Morley compactness]
		\label{lem:morley-compactness}
		Suppose $\{v_h\}_h$ is uniformly bounded in $\norm{\cdot}_{2,h}$.
		Then, there exists a subsequence of $\{v_h\}_h$ (without relabeling) and a $v\in\X$ such that
		\begin{equation}
			D_{h}^2v_{h}\rightharpoonup D^2v
			\quad\text{in }L^2,
			\qquad
			\nabla\mathcal R_{h}v_{h}\to\nabla v
			\quad\text{in }L^q
			\label{eq:morley-compactness}
		\end{equation}
		for every $2\leq q<\infty$, as $h\to0$. 
	\end{lemma}
	
	\begin{proof}
		By \eqref{eq:companion-estimates}, $E_{h}v_{h}$ is uniformly bounded in $\X$.  
		Therefore, they have a subsequence converging weakly in $H^2$ to some $v\in\X$ and strongly in $W^{1,q}$ for every finite $q$ by the compact Sobolev embedding in $2D$.
		For any smooth tensor field $\Phi$ and its elementwise mean $\Phi_K$, the property \eqref{eq:companion-moment} and the standard local Poincar\'e inequality lead to 
		\[
		\begin{aligned}
			&\left|\ip{D_{h}^2(v_{h}-E_{h}v_{h})}{\Phi}\right|=\left|\sum_{K\in\T_{h}}\int_{K}(D_{h}^2(v_{h}-E_{h}v_{h}))(\Phi-\Phi_K)\right|\\
			&\quad\leq C\norm{v_{h}}_{2,h}
			\left(\sum_{K\in\T_{h}}h_K^2
			\norm{\nabla\Phi}_{L^2(K)}^2\right)^{1/2}
			\leq Ch\norm{v_{h}}_{2,h}\norm{\nabla\Phi}_{L^2}.
		\end{aligned}
		\]
		Therefore, $D_{h}^2(v_{h}-E_{h}v_{h})\rightharpoonup0$ in $L^2$, and hence $D_{h}^2v_{h}\rightharpoonup D^2v$.
		Moreover, inverse estimates and \eqref{eq:companion-estimates} imply
		\[
		\norm{\nabla_h(v_{h}-E_{h}v_{h})}_{L^q}
		\leq C_qh^{2/q}\norm{v_{h}}_{2,h}\to0,
		\qquad 2\leq q<\infty.
		\]
		The same argument with \eqref{eq:reconstruction-local} gives, for $2\leq q<\infty$,
		\[
		\norm{\nabla_h(\mathcal R_{h}v_{h}-v_{h})}_{L^q}
		\leq C_qh^{2/q}\norm{v_{h}}_{2,h}\to0.
		\]
		As $E_{h}v_{h}\to v$ in $W^{1,q}$, we conclude that $\nabla \mathcal R_{h}v_h\to\nabla v$ in $L^{q}$.
	\end{proof}
	
	\subsection{Discrete energy}
	For $z_h\in\mathbf M_h^D$, we define the discrete energy
	\begin{equation}
		\begin{aligned}
			\E_{\theta,h}(z_h)
			:={}&\frac12\norm{D_h^2z_h}_{\mathrm b}^2
			+\frac{1}{\theta^2}\norm{\G(\Rhd z_h)}_{\mathrm s}^2
			-\ip{f}{\Rhd z_h}.
		\end{aligned}
		\label{eq:discrete-energy}
	\end{equation}
	The bending term uses the elementwise Morley Hessian with the prescribed coefficient tensor $\Cb(x)$.  
	The reconstruction is used in the stretching and load terms and introduces no additional degrees of freedom.  
	The analysis assumes exact integration of the coefficient-dependent forms.
	
	\begin{proposition}[Discrete minimizers]
		\label{prop:discrete-existence}
		For each $h>0$ and $\theta>0$, the functional
		\eqref{eq:discrete-energy} has a minimizer in $\mathbf M_h^D$.
	\end{proposition}
	
	\begin{proof}
		Write $z_h=\Ih y_{_D}+v_h$ with $v_h\in\mathbf M_h^0$.  
		Noting that the second term of \eqref{eq:discrete-energy} is non-negative, and applying \eqref{eq:material-equivalence}, the discrete Poincar\'e inequality, \eqref{eq:reconstruction-stability}, and Young's inequality to the third term, we show that $\E_{\theta,h}(z_h)\geq c\norm{v_h}_{2,h}^2-C$.  
		Existence then follows from coercivity and continuity in the finite-dimensional space.
	\end{proof}
	
	The first variation of \eqref{eq:discrete-energy} is
	\begin{equation}
		\begin{aligned}
			\mathcal F_{\theta,h}(z_h)[\varphi_h]
			:={}&\ip{\Cb D_h^2z_h}{D_h^2\varphi_h}
			+\frac{2}{\theta^2}
			\ip{\Cs\G(\Rhd z_h)}
			{\Lin_{\Rhd z_h}(\Rh\varphi_h)}
			-\ip{f}{\Rh\varphi_h},
		\end{aligned}
		\label{eq:discrete-residual}
	\end{equation}
	for $\varphi_h\in\mathbf M_h^0$.  A discrete stationary point satisfies
	$\mathcal F_{\theta,h}(y_h)=0$.  Its derivative is
	\begin{equation}
		\begin{aligned}
			&D\mathcal F_{\theta,h}(z_h)[\psi_h,\varphi_h]
			=\ip{\Cb D_h^2\psi_h}{D_h^2\varphi_h}
			+\frac{2}{\theta^2}
			\ip{\Cs\Lin_{\Rhd z_h}(\Rh\psi_h)}
			{\Lin_{\Rhd z_h}(\Rh\varphi_h)}
			\\
			&\qquad\quad
			+\frac{4}{\theta^2}
			\ip{\Cs\G(\Rhd z_h)}
			{(\nabla\Rh\psi_h)^T\nabla\Rh\varphi_h}.
		\end{aligned}
		\label{eq:discrete-derivative}
	\end{equation}
	
	\section{Local error analysis}
	\label{sec:stability-consistency}
	Throughout this section, $y\in H^3(\Omega;\R^3)\cap\mathcal A_D$ is a stationary point satisfying Assumption~\ref{ass:continuous-stability} (i.e. a strict local minimizer).  
	For $v_h\in\mathbf M_h^0$, we define a discrete state-dependent energy norm 
	\begin{equation}
		\norm{v_h}_{\theta,y,h}^2
		:=\norm{D_h^2v_h}_{L^2}^2
		+\theta^{-2}\norm{\Lin_y(\Rh v_h)}_{L^2}^2.
		\label{eq:discrete-stability-norm}
	\end{equation}
	Its dual norm is denoted by $\norm{\cdot}_{\theta,y,h,*}$.  
The definition \eqref{eq:discrete-stability-norm} and Lemma \ref{lem:reconstruction-GN} imply for $4\leq p<\infty$, 
	\begin{equation}
		\begin{gathered}
			\norm{D_h^2v_h}_{L^2}\leq\norm{v_h}_{\theta,y,h},
			\norm{\Lin_y(\Rh v_h)}_{L^2}
			\leq\theta\norm{v_h}_{\theta,y,h},
			\norm{\nabla\Rh v_h}_{L^p}
			\leq C\sqrt p\,\norm{v_h}_{\theta,y,h}, 
			\\
			\norm{\nabla\Rh v_h}_{L^2}
			+\norm{\nabla\Rh v_h}_{L^4}
			\leq C\norm{v_h}_{\theta,y,h}.
		\end{gathered}
		\label{eq:basic-discrete-controls}
	\end{equation}
	In particular, for fixed $\theta$ the state-dependent norm is equivalent to
	the broken $H^2$ norm:
	\begin{equation}
		\norm{v_h}_{2,h}
		\leq\norm{v_h}_{\theta,y,h}
		\leq
		\left(1+C\theta^{-2}\norm{\nabla y}_{L^\infty}^2\right)^{1/2}
		\norm{v_h}_{2,h}.
		\label{eq:discrete-state-norm-equivalence}
	\end{equation}
	The second inequality follows from $\norm{\Lin_y(\Rh v_h)}_{L^2}\leq C\norm{\nabla y}_{L^\infty}\norm{\nabla\Rh v_h}_{L^2}$ and \eqref{eq:reconstruction-stability}.
	
	\subsection{Discrete stability}
	Extend the exact linearization \eqref{eq:continuous-linearization} to $\mathbf M_h^0$ by
	\begin{equation}
		\begin{aligned}
			a_{\theta,y,h}(\psi_h,\varphi_h)
			:={}&\ip{\Cb D_h^2\psi_h}{D_h^2\varphi_h}
			+\frac{2}{\theta^2}
			\ip{\Cs\Lin_y(\Rh\psi_h)}{\Lin_y(\Rh\varphi_h)}
			\\
			&+\frac{4}{\theta^2}
			\ip{\Cs\G(y)}{(\nabla\Rh\psi_h)^T\nabla\Rh\varphi_h}.
		\end{aligned}
		\label{eq:exact-discrete-linearization}
	\end{equation}
	
	\begin{lemma}[Discrete coercivity at the exact state]
		\label{lem:discrete-coercivity-exact}
		For every fixed $\theta>0$, there exists $h_{\rm stab}(\theta)>0$ such that
		\begin{equation}
			a_{\theta,y,h}(v_h,v_h)
			\geq\frac{\beta}{2}\norm{v_h}_{\theta,y,h}^2,
			\qquad\forall v_h\in\mathbf M_h^0,  
			\label{eq:discrete-coercivity-exact}
		\end{equation}
		whenever $h\leq h_{\rm stab}(\theta)$, where $0<\beta\leq\min\{1,b_*\}$ is the constant appearing in Assumption~\ref{ass:continuous-stability}. 
	\end{lemma}
	
	\begin{proof}
		Suppose that, for a fixed $\theta>0$, there are $h_j\to0$ and $v_j\in\mathbf M_{h_j}^0$ with $\norm{v_j}_{\theta,y,h_j}=1$ and $a_{\theta,y,h_j}(v_j,v_j)<\beta/2$.
		By Lemma \ref{lem:morley-compactness}, a subsequence satisfies $D_{h_j}^2v_j\rightharpoonup D^2v$ in $L^2$ and $\nabla\mathcal R_{h_j}v_j\to\nabla v$ in $L^4$ for some $v\in\X$.
		Hence $\Lin_y(\mathcal R_{h_j}v_j)\to\Lin_y(v)$ in $L^2$, and $\norm{D^2v}_{L^2}\le \liminf_{j\to\infty}\norm{D_{h_j}^2v_j}_{L^2}$. 
		After another extraction, set
		\[
		\delta:=\lim_{j\to\infty}\norm{D_{h_j}^2v_j}_{L^2}^2
		-\norm{D^2v}_{L^2}^2\geq0.
		\]
		The facts that $\norm{v_j}_{\theta,y,h_j}=1$ and $\Lin_y(\mathcal R_{h_j}v_j)\to\Lin_y(v)$ ensure  $\norm{v}_{\theta,y}^2+\delta=1$.
		Weak convergence and \eqref{eq:material-equivalence} imply
		\[
		\begin{aligned}
			\liminf_{j\to\infty}\norm{D_{h_j}^2v_j}_{\mathrm b}^2
			&=\norm{D^2v}_{\mathrm b}^2
			+\liminf_{j\to\infty}\norm{D_{h_j}^2v_j-D^2v}_{\mathrm b}^2\geq\norm{D^2v}_{\mathrm b}^2+b_*\delta.
		\end{aligned}
		\]
		The second and third term of \eqref{eq:exact-discrete-linearization} converge strongly to those in \eqref{eq:continuous-linearization}, since $\Cs$ is bounded and $\nabla\mathcal R_{h_j}v_j\to\nabla v$ in $L^4$.
		Using \eqref{eq:continuous-coercivity} and $\beta\leq b_*$, we conclude
		\[
		\liminf_{j\to\infty}a_{\theta,y,h_j}(v_j,v_j)
		\geq a_{\theta,y}(v,v)+b_*\delta
		\geq\beta\norm{v}_{\theta,y}^2+b_*\delta
		\geq\beta,
		\]
		which is a contradiction.
	\end{proof}
	
	\begin{remark}[Tensile metric defect]
		\label{cor:positive-metric}
		If $\G(y)\succeq0$ almost everywhere, then $\Cs\G(y)\succeq0$ by \eqref{eq:material-operators} and $\mu,\lambda\geq0$.  
		Thus the third terms of $ a_{\theta,y}(v,v)$ and $ a_{\theta,y,h}(v_h,v_h)$ are nonnegative, and \eqref{eq:material-equivalence} guarantees 
		\begin{equation}
			\begin{aligned}
				a_{\theta,y}(v,v)\geq\min\{b_*,2s_*\}\norm{v}_{\theta,y}^2, \quad 
				a_{\theta,y,h}(v_h,v_h)\geq\min\{b_*,2s_*\}\norm{v_h}_{\theta,y,h}^2,
			\end{aligned}
			\label{eq:positive-metric-coercivity}
		\end{equation}
		without the need for the Assumption \ref{ass:continuous-stability} and no need to impose a threshold on $h$ to guarantee the discrete stability as in Lemma \ref{lem:discrete-coercivity-exact}.
	\end{remark}
	
	For a symmetric matrix $A$, let $A_+$ and $A_-$ denote its positive and
	negative spectral parts, so that $A=A_+-A_-$ and $A_\pm\succeq0$.
	
	\begin{remark}[Small compressive metric defect]
		\label{cor:small-negative-metric}
		There is a constant $c_{\rm cmp}>0$, depending only on the problem data and shape regularity, such that
		\begin{equation}
			\norm{\G(y)_-}_{L^2}\leq c_{\rm cmp}\theta^2
			\label{eq:small-negative-metric}
		\end{equation}
		implies
		\begin{equation}
			a_{\theta,y,h}(v_h,v_h)\geq c\norm{v_h}_{\theta,y,h}^2
			\qquad\forall v_h\in\mathbf M_h^0
			\label{eq:small-negative-discrete-coercivity}
		\end{equation}
		for any $h>0$, with $c>0$ independent of $h$ and $\theta$.
		Indeed, $\Cs(\G(y)_\pm)\succeq0$ and boundedness of $\Cs$ yield
		\begin{equation}
			\ip{\Cs\G(y)}{(\nabla v)^T\nabla v}
			\geq-C\norm{\G(y)_-}_{L^2}\norm{\nabla v}_{L^4}^2
			\qquad\forall v\in W^{1,4}(\Omega;\R^3).
			\label{eq:weighted-compression-bound}
		\end{equation}
		Applying this bound to $v=\Rh v_h$ and using \eqref{eq:reconstruction-Lp} and \eqref{eq:material-equivalence}, we obtain 
		\[
		\begin{aligned}
			a_{\theta,y,h}(v_h,v_h)
			\geq{}&\left(b_*-C\theta^{-2}\norm{\G(y)_-}_{L^2}\right)
			\norm{D_h^2v_h}_{L^2}^2
			+2s_*\theta^{-2}\norm{\Lin_y(\Rh v_h)}_{L^2}^2.
		\end{aligned}
		\]
		Choosing $c_{\rm cmp}$ sufficiently small proves the claim.  
		The same argument proves continuous coercivity.  
		Thus the hypothesis controls the negative part of the metric defect.
	\end{remark}
	
	Set $e_h:=\Rhd\Ih y-y$. 
	By Lemma \ref{lem:reconstructed-interpolation}, with $Y:=1+\norm{y}_{H^3(\Omega)}$, we have $\norm{\nabla e_h}_{L^2}\leq Ch^2Y$ and 
	\begin{equation}
		\norm{\nabla e_h}_{L^4}\leq Ch^{3/2}Y,
		\qquad
		\norm{\Lin_y(e_h)}_{L^2}\leq C\norm{\nabla y}_{L^{\infty}} \norm{\nabla e_h}_{L^2}\leq Ch^2Y^2.
		\label{eq:eh-estimates}
	\end{equation}
	Moreover, for $p\geq4$ and $q_p=\frac{2p}{p-2}$, it is clear that $\norm{\nabla e_h}_{L^{q_p}}\leq Ch^{2-2/p}Y$, and 
	\begin{equation}
		\norm{\Lin_{e_h}(\Rh v_h)}_{L^2}\leq C\norm{\nabla e_h}_{L^{q_p}}\norm{\nabla \Rh v_h}_{L^p}
		\leq C\sqrt p\,h^{2-2/p}Y
		\norm{v_h}_{\theta,y,h},
		\label{eq:eh-unequal-estimates}
	\end{equation}
	by Corollary \ref{cor:unequal-exponent-product}.  
	Moreover, with the choice $p=p_h$ in Corollary \ref{cor:unequal-exponent-product}, the last coefficient is bounded by $Ch^2\sqrt{\ell_h}Y$.
	
	\begin{lemma}[Coercivity at the Morley interpolant]
		\label{lem:coercivity-interpolant}
		There is a constant $C$, independent of $h$ and $\theta$, such that
		\begin{equation}
			\begin{aligned}
				&\norm{
					D\mathcal F_{\theta,h}(\Ih y)-a_{\theta,y,h}
				}_{\mathcal L(\mathbf M_h^0,(\mathbf M_h^0)^*)}
				\leq C\left(
				\frac{h^2\sqrt{\ell_h}Y}{\theta}
				+\frac{h^2Y^2+h^3Y^2+h^4\ell_hY^2}{\theta^2}
				\right),
			\end{aligned}
			\label{eq:coercivity-transfer-bound}
		\end{equation}
		where the operator norm is induced by $\norm{\cdot}_{\theta,y,h}$ and its dual.  
		Consequently, if $h\leq h_{\rm stab}(\theta)$ and the right-hand side is at most $\beta/4$, then
		\begin{equation}
			D\mathcal F_{\theta,h}(\Ih y)[v_h,v_h]
			\geq\frac\beta4\norm{v_h}_{\theta,y,h}^2.
			\label{eq:coercivity-at-interpolant}
		\end{equation}
	\end{lemma}
	
	\begin{proof}
		The identities
		\[
		\Lin_{y+e_h}(v)=\Lin_y(v)+\Lin_{e_h}(v),
		\qquad
		\G(y+e_h)-\G(y)=\Lin_y(e_h)+(\nabla e_h)^T\nabla e_h
		\]
		imply the following exact expansion, where $\Psi_h:=\Rh\psi_h$ and $\Phi_h:=\Rh\varphi_h$:
		\begin{align*}
			&\bigl(D\mathcal F_{\theta,h}(\Ih y)-a_{\theta,y,h}\bigr)
			[\psi_h,\varphi_h]
			\\
			={}&\frac{2}{\theta^2}\Bigl[
			\ip{\Cs\Lin_y(\Psi_h)}{\Lin_{e_h}(\Phi_h)}
			+\ip{\Cs\Lin_{e_h}(\Psi_h)}{\Lin_y(\Phi_h)}
			+\ip{\Cs\Lin_{e_h}(\Psi_h)}{\Lin_{e_h}(\Phi_h)}
			\Bigr]
			\\
			&+\frac{4}{\theta^2}
			\int_\Omega\Cs\Bigl[\Lin_y(e_h)+(\nabla e_h)^T\nabla e_h\Bigr]
			:\bigl((\nabla\Psi_h)^T\nabla\Phi_h\bigr)\dd.
		\end{align*}
		To evaluate the induced operator norm, take $\norm{\psi_h}_{\theta,y,h}=\norm{\varphi_h}_{\theta,y,h}=1$.  
		Then
		\begin{align*}
			\norm{\Lin_y(\Psi_h)}_{L^2}
			+\norm{\Lin_y(\Phi_h)}_{L^2}&\leq2\theta,\\
			\norm{\nabla\Psi_h}_{L^4}
			+\norm{\nabla\Phi_h}_{L^4}&\leq C,\\
			\norm{\Lin_{e_h}(\Psi_h)}_{L^2}
			+\norm{\Lin_{e_h}(\Phi_h)}_{L^2}
			&\leq Ch^2\sqrt{\ell_h}Y.
		\end{align*}
		Here the first inequality follows immediately from $\theta^{-2}\norm{\Lin_y(\Rh v_h)}_{L^2}^2
		\leq\norm{v_h}_{\theta,y,h}^2$.
		The last inequality follows from \eqref{eq:eh-unequal-estimates} with the exponent $p_h$.
		Therefore, using boundedness of $\Cs$,
		\begin{align*}
			\norm{
				D\mathcal F_{\theta,h}(\Ih y)-a_{\theta,y,h}
			}_{\mathcal L(\mathbf M_h^0,(\mathbf M_h^0)^*)}
			&\leq Ch^2\sqrt{\ell_h}Y/\theta+Ch^4\ell_hY^2/\theta^2 \\
			&+C\theta^{-2}\left(
			\norm{\Lin_y(e_h)}_{L^2}
			+\norm{\nabla e_h}_{L^4}^2
			\right).
		\end{align*}
		Applying \eqref{eq:eh-estimates} concludes the proof of \eqref{eq:coercivity-transfer-bound}.  
		Then, \eqref{eq:coercivity-at-interpolant} is a direct consequence of \eqref{eq:coercivity-transfer-bound} and Lemma \ref{lem:discrete-coercivity-exact} whenever the right-hand side of \eqref{eq:coercivity-transfer-bound} is smaller than $\beta/4$.   
	\end{proof}
	
	\subsection{Consistency, residual estimates and Lipschitz continuity}
	We extend the first variation of discrete energy to the exact deformation by setting
	\begin{equation}
		\begin{aligned}
			\mathcal F_{\theta,h}(y)[\varphi_h]
			:={}&\ip{\Cb D^2y}{D_h^2\varphi_h}
			+\frac{2}{\theta^2}\ip{\Cs\G(y)}{\Lin_y(\Rh\varphi_h)}
			-\ip{f}{\Rh\varphi_h}.
		\end{aligned}
		\label{eq:discrete-residual-exact-extension}
	\end{equation}
	
	\begin{lemma}[Nonconforming consistency]
		\label{lem:consistency-exact}
		Let $y\in H^3(\Omega;\R^3)\cap\mathcal A_D$ satisfy
		\eqref{eq:continuous-stationarity}.  Then
		\begin{equation}
			\begin{aligned}
				\abs{\mathcal F_{\theta,h}(y)[\varphi_h]}
				&\leq Ch\norm{y}_{H^3}\norm{\varphi_h}_{2,h}
				\leq Ch\norm{y}_{H^3}\norm{\varphi_h}_{\theta,y,h}
				\qquad\forall\varphi_h\in\mathbf M_h^0.
			\end{aligned}
			\label{eq:consistency-exact}
		\end{equation}
		The constant is independent of $h$, $\theta$.
	\end{lemma}
	
	\begin{proof}
		Set $d_h:=\varphi_h-\Eh\varphi_h$ and $w_h:=\Rh\varphi_h-\Eh\varphi_h$.  
		Testing \eqref{eq:continuous-stationarity} with $\Eh\varphi_h\in\X$ and subtracting from \eqref{eq:discrete-residual-exact-extension} yields
		\begin{equation}
			\mathcal F_{\theta,h}(y)[\varphi_h]
			=\ip{M_y}{D_h^2d_h}+\ip{S_y}{\nabla w_h}-\ip{f}{w_h}.
			\label{eq:consistency-companion-split}
		\end{equation}
		Recall that both $\Eh$ and $\Rh$ preserve the vertex values of functions, and thus $(\Eh\varphi_h)(p)=\varphi_h(p)=(\Rh\varphi_h)(p)$ at every mesh vertex $p$.   
		Hence $w_h\in H_D^1$, and its piecewise polynomial trace belongs to
		$H_0^1(e;\R^3)$ on each $e\in\mathcal E_h^N$.
		Multiplying \eqref{eq:interior-flux-equilibrium} by $w_h$ and integration by parts, together with \eqref{eq:weak-free-edge-balance}, yield
		\begin{equation}
			\begin{aligned}
				\mathcal F_{\theta,h}(y)[\varphi_h]
				={}&\ip{M_y}{D_h^2d_h}
				+\ip{\diver M_y}{\nabla w_h}
				-\sum_{e\in\mathcal E_h^N}
				\ip{m_{nt,e}(y)}{\partial_{t_e}w_h}_e.
			\end{aligned}
			\label{eq:consistency-bending-identity}
		\end{equation}
		Note that the contribution on $\Gamma_D$ vanishes because $w_h\in H_D^1$. 
		
		By \eqref{eq:companion-moment} and \eqref{eq:companion-estimates},
		\begin{equation}
			\begin{aligned}
				\left|\ip{M_y}{D_h^2d_h}\right|
				&=\left|\ip{M_y-\Pi_0M_y}{D_h^2d_h}\right|\leq C\left(\sum_{K\in\T_h}h_K^2\abs{M_y}_{H^1(K)}^2\right)^{1/2}
				\norm{\varphi_h}_{2,h}.
			\end{aligned}
			\label{eq:consistency-first-term}
		\end{equation}
		The local estimates \eqref{eq:companion-estimates} and
		\eqref{eq:reconstruction-local} give
		\[
		\norm{\nabla w_h}_{L^2(K)}+h_K\norm{D_h^2w_h}_{L^2(K)}
		\leq Ch_K\norm{D_h^2\varphi_h}_{L^2(\omega_K)}.
		\]
		Consequently, bounded patch overlap implies
		\begin{equation}
			\left|\ip{\diver M_y}{\nabla w_h}\right|
			\leq Ch\abs{M_y}_{H^1}\norm{\varphi_h}_{2,h}.
			\label{eq:consistency-volume-term}
		\end{equation}
		
		For $e\in\mathcal E_h^N$, let $K_e$ be the adjacent element and set
		$c_e:=t_e^T(\Pi_0M_y|_{K_e})n_e$.
		Since $w_h$ vanishes at both endpoints,
		$\ip{c_e}{\partial_{t_e}w_h}_e=c_e\cdot\int_e\partial_{t_e}w_h\,ds=0$.
		Scaled trace and Poincar\'e inequalities give
		\[
		\norm{m_{nt,e}(y)-c_e}_{L^2(e)}
		\leq Ch_e^{1/2}\abs{M_y}_{H^1(K_e)},\qquad
		\norm{\partial_{t_e}w_h}_{L^2(e)}
		\leq Ch_e^{1/2}\norm{D_h^2\varphi_h}_{L^2(\omega_{K_e})}.
		\]
		Subtracting $c_e$ and summing over free boundary edges therefore yields
		\begin{equation}
			\left|\sum_{e\in\mathcal E_h^N}
			\ip{m_{nt,e}(y)}{\partial_{t_e}w_h}_e\right|
			\leq C\left(\sum_{K\in\T_h}h_K^2\abs{M_y}_{H^1(K)}^2\right)^{1/2}
			\norm{\varphi_h}_{2,h}.
			\label{eq:consistency-boundary-term}
		\end{equation}
		We finally insert \eqref{eq:consistency-first-term}--\eqref{eq:consistency-boundary-term} into \eqref{eq:consistency-bending-identity} and use \eqref{eq:bending-moment-bound} and $\norm{\varphi_h}_{2,h}\leq\norm{\varphi_h}_{\theta,y,h}$ to conclude \eqref{eq:consistency-exact}.
	\end{proof}
	
	\begin{remark}[Role of the natural boundary condition]
		\label{rem:natural-equilibrium-consistency}
		We use the natural boundary condition \eqref{eq:weak-free-edge-balance} derived from the Euler-Lagrange equation, thereby avoiding direct estimation of the stretching term in \eqref{eq:consistency-companion-split}; such direct estimation may preserve the factor $\theta^{-2}$ in $S_y$ and weaken the results.
	\end{remark}
	
	Recall that the residual can be written as
	\begin{equation}
		\mathcal F_{\theta,h}(\Ih y)
		=\mathcal F_{\theta,h}(y)
		+\bigl(\mathcal F_{\theta,h}(\Ih y)
		-\mathcal F_{\theta,h}(y)\bigr).
		\label{eq:residual-split}
	\end{equation}
	The first term is controlled by Lemma \ref{lem:consistency-exact}.  
	The remaining task is to estimate the second term.
	
	\begin{lemma}[Residual of $\mathcal F_{\theta,h}$]
		\label{lem:interpolant-residual}
		Let $y\in H^3(\Omega;\R^3)$ be a stationary point solving \eqref{eq:continuous-stationarity}. 
		Under the Assumption \ref{ass:metric-scale}, for every $4\leq p<\infty$,
		\begin{equation}
			\begin{aligned}
				\norm{\mathcal F_{\theta,h}(\Ih y)}_{\theta,y,h,*}
				\leq C\Bigg[&
				hY
				+\sqrt p\,h^{2-2/p}\theta^{\gamma-2}Y
				+\frac{h^2}{\theta}Y^2
				\\
				&+\frac{\sqrt p\,h^{4-2/p}}{\theta^2}Y^3
				+\frac{h^3}{\theta}Y^2
				+\frac{\sqrt p\,h^{5-2/p}}{\theta^2}Y^3
				\Bigg].
			\end{aligned}
			\label{eq:interpolant-residual-fixed-p}
		\end{equation}
		The constant $C$ is independent of $p$, $h$, and $\theta$.  
		With the mesh-dependent choice $p=p_h$ as in Corollary \ref{cor:unequal-exponent-product}, this becomes
		\begin{equation}
			\begin{aligned}
				\norm{\mathcal F_{\theta,h}(\Ih y)}_{\theta,y,h,*}\leq C\Bigg[&
				hY
				+h^2\sqrt{\ell_h}\,\theta^{\gamma-2}Y
				+\frac{h^2}{\theta}Y^2
				\\
				&+\frac{h^4\sqrt{\ell_h}}{\theta^2}Y^3
				+\frac{h^3}{\theta}Y^2
				+\frac{h^5\sqrt{\ell_h}}{\theta^2}Y^3
				\Bigg].
			\end{aligned}
			\label{eq:interpolant-residual}
		\end{equation}
	\end{lemma}
	\begin{proof}
		Recall $e_h:=\Rhd\Ih y-y$. A direct calculation yields   
		\begin{align}
			\bigl(\mathcal F_{\theta,h}(\Ih y)
			-&\mathcal F_{\theta,h}(y)\bigr)[\varphi_h]
			=\ip{\Cb D_h^2(\Ih y-y)}{D_h^2\varphi_h}+\frac{2}{\theta^2}\ip{\Cs\G(y)}{\Lin_{e_h}(\Rh\varphi_h)}
			\nonumber\\
			&+\frac{2}{\theta^2}\ip{\Cs\Lin_y(e_h)}{\Lin_y(\Rh\varphi_h)}
			+\frac{2}{\theta^2}\ip{\Cs\Lin_y(e_h)}{\Lin_{e_h}(\Rh\varphi_h)}
			\nonumber\\
			&+\frac{2}{\theta^2}
			\ip{\Cs\bigl((\nabla e_h)^T\nabla e_h\bigr)}{\Lin_y(\Rh\varphi_h)}
			+\frac{2}{\theta^2}
			\ip{\Cs\bigl((\nabla e_h)^T\nabla e_h\bigr)}{\Lin_{e_h}(\Rh\varphi_h)}.
			\label{eq:residual-expansion}
		\end{align}
		The bending term is estimated by \eqref{eq:weighted-morley-defect}:
		\[
		\left|\ip{\Cb D_h^2(\Ih y-y)}{D_h^2\varphi_h}\right|
		\leq Ch^2Y\norm{\varphi_h}_{2,h}.
		\]
		It vanishes when $g$ is constant; for variable $g$ it contributes at most $ChY$ to the dual residual as $h\lesssim 1$.

		Let $\norm{\varphi_h}_{\theta,y,h}=1$.  Then using \eqref{eq:discrete-stability-norm}, \eqref{eq:reconstruction-Lp} and \eqref{eq:eh-unequal-estimates}, we have 
		\[
		\norm{\Lin_y(\Rh\varphi_h)}_{L^2}\leq\theta,
		\qquad
		\norm{\nabla\Rh\varphi_h}_{L^p}\leq C\sqrt p,
		\qquad
		\norm{\Lin_{e_h}(\Rh\varphi_h)}_{L^2}
		\leq C\sqrt p\,h^{2-2/p}Y.
		\]
		Combining them with \eqref{eq:eh-estimates} and $\norm{\G(y)}_{L^2}\leq C_m\theta^\gamma$, boundedness of $\Cs$ shows that the five stretching terms in
		\eqref{eq:residual-expansion} are bounded, respectively, by
		\[
		C\sqrt p\,h^{2-2/p}\theta^{\gamma-2}Y,
		\quad
		C\frac{h^2}{\theta}Y^2,
		\quad
		C\frac{\sqrt p\,h^{4-2/p}}{\theta^2}Y^3,
		\quad
		C\frac{h^3}{\theta}Y^2,
		\quad
		C\frac{\sqrt p\,h^{5-2/p}}{\theta^2}Y^3.
		\]
		Combining these bounds with the bending defect and \eqref{eq:consistency-exact} yields \eqref{eq:interpolant-residual-fixed-p}.  
		Finally, $h^{-2/p_h}\lesssim1$ and $\sqrt{p_h}\lesssim\sqrt{\ell_h}$ as in Corollary \ref{cor:unequal-exponent-product}, and this implies \eqref{eq:interpolant-residual}.
	\end{proof}
	
	For $r>0$, we define $B_r(\Ih y):=\left\{z_h\in\mathbf M_h^D:\norm{z_h-\Ih y}_{\theta,y,h}\leq r\right\}$ and show the following Lipschitz continuity.
	
	\begin{lemma}[Lipschitz continuity of $D\mathcal F_{\theta,h}$]
		\label{lem:lipschitz-derivative}
		For $z_h^{(1)},z_h^{(2)}\in B_r(\Ih y)$,
		\begin{equation}
			\begin{aligned}
				&\norm{
					D\mathcal F_{\theta,h}(z_h^{(1)})
					-D\mathcal F_{\theta,h}(z_h^{(2)})
				}
				\leq
				C\left[
				\frac1\theta
				+\frac{r+h^{3/2}Y}{\theta^2}
				\right]
				\norm{z_h^{(1)}-z_h^{(2)}}_{\theta,y,h}.
			\end{aligned}
			\label{eq:lipschitz-derivative}
		\end{equation}
		In particular, if $r+h^{3/2}Y\leq c\theta$, then the Lipschitz constant is bounded by $C\theta^{-1}$.
	\end{lemma}
	\begin{proof}
		Set $w_h:=z_h^{(1)}-z_h^{(2)}$.
		For $i=1,2$, $\Rhd z_h^{(i)}-y=\Rh(z_h^{(i)}-\Ih y)+(\Rhd\Ih y-y)$.
		Hence the ball condition, \eqref{eq:eh-estimates}, and
		\eqref{eq:basic-discrete-controls} imply
		\begin{equation}
			\begin{aligned}
				\norm{\nabla(\Rhd z_h^{(i)}-y)}_{L^4}
				&\leq C\bigl(r+h^{3/2}Y\bigr), \quad
				\norm{\nabla\Rh w_h}_{L^4}
				\leq C\norm{w_h}_{\theta,y,h},\\
				\norm{\Lin_y(\Rh w_h)}_{L^2}
				&\leq\theta\norm{w_h}_{\theta,y,h}.
			\end{aligned}
			\label{eq:lipschitz-basic-bounds}
		\end{equation}
		
		Let $\psi_h,\varphi_h\in\mathbf M_h^0$ satisfy $\norm{\psi_h}_{\theta,y,h}=\norm{\varphi_h}_{\theta,y,h}=1$.
		Since $\Lin_{\Rhd z_h^{(i)}}=\Lin_y+\Lin_{\Rhd z_h^{(i)}-y}$, 
		H\"older's inequality, \eqref{eq:lipschitz-basic-bounds}, and
		\eqref{eq:basic-discrete-controls} give
		\[
		\begin{aligned}
			&\norm{\Lin_{\Rhd z_h^{(i)}}(\Rh\psi_h)}_{L^2}
			+\norm{\Lin_{\Rhd z_h^{(i)}}(\Rh\varphi_h)}_{L^2}
			\leq
			C\bigl(\theta+r+h^{3/2}Y\bigr).
		\end{aligned}
		\]
		Similarly,
		\[
		\norm{\Lin_{\Rh w_h}(\Rh\psi_h)}_{L^2}
		+\norm{\Lin_{\Rh w_h}(\Rh\varphi_h)}_{L^2}
		\leq C\norm{w_h}_{\theta,y,h}.
		\]
		
		The bending terms cancel in the difference of the two derivatives.  
		For the linearized-metric part, the identity $\Lin_{\Rhd z_h^{(1)}}-\Lin_{\Rhd z_h^{(2)}}=\Lin_{\Rh w_h}$ leads to 
		\begin{align*}
			&\ip{\Cs\Lin_{\Rhd z_h^{(1)}}(\Rh\psi_h)}
			{\Lin_{\Rhd z_h^{(1)}}(\Rh\varphi_h)}
			-\ip{\Cs\Lin_{\Rhd z_h^{(2)}}(\Rh\psi_h)}
			{\Lin_{\Rhd z_h^{(2)}}(\Rh\varphi_h)}
			\\
			&\quad=
			\ip{\Cs\Lin_{\Rh w_h}(\Rh\psi_h)}
			{\Lin_{\Rhd z_h^{(1)}}(\Rh\varphi_h)}
			+
			\ip{\Cs\Lin_{\Rhd z_h^{(2)}}(\Rh\psi_h)}
			{\Lin_{\Rh w_h}(\Rh\varphi_h)}.
		\end{align*}
		Boundedness of $\Cs$ and multiplication by $\theta^{-2}$ give the bound $C\theta^{-2}\bigl(\theta+r+h^{3/2}Y\bigr)\norm{w_h}_{\theta,y,h}$.
		
		Moreover,
		\[
		\begin{aligned}
			\G(\Rhd z_h^{(1)})-\G(\Rhd z_h^{(2)})
			={}&\Lin_y(\Rh w_h)+\bigl(\nabla(\Rhd z_h^{(1)}-y)\bigr)^T\nabla\Rh w_h\\
			&+(\nabla\Rh w_h)^T
			\nabla(\Rhd z_h^{(2)}-y).
		\end{aligned}
		\]
		Therefore, by \eqref{eq:lipschitz-basic-bounds},
		\[
		\norm{\G(\Rhd z_h^{(1)})-\G(\Rhd z_h^{(2)})}_{L^2}
		\leq
		C\bigl(\theta+r+h^{3/2}Y\bigr)
		\norm{w_h}_{\theta,y,h}.
		\]
		Furthermore, \eqref{eq:basic-discrete-controls} yields
		\[
		\norm{
			(\nabla\Rh\psi_h)^T\nabla\Rh\varphi_h
		}_{L^2}
		\leq
		\norm{\nabla\Rh\psi_h}_{L^4}
		\norm{\nabla\Rh\varphi_h}_{L^4}
		\leq C.
		\]
		Using boundedness of $\Cs$ once more, the difference corresponding to the last term in \eqref{eq:discrete-derivative}, has the same bound $C\theta^{-2}\bigl(\theta+r+h^{3/2}Y\bigr)
		\norm{w_h}_{\theta,y,h}$. 
		Combining the two nonlinear contributions gives
		\[
		\begin{aligned}
			&\left|
			\bigl(
			D\mathcal F_{\theta,h}(z_h^{(1)})
			-D\mathcal F_{\theta,h}(z_h^{(2)})
			\bigr)[\psi_h,\varphi_h]
			\right|\leq
			C\left[
			\frac1\theta+\frac{r+h^{3/2}Y}{\theta^2}
			\right]
			\norm{z_h^{(1)}-z_h^{(2)}}_{\theta,y,h}.
		\end{aligned}
		\]
		This concludes the proof of \eqref{eq:lipschitz-derivative}.
	\end{proof}
	
	\subsection{Local error estimates}
	\label{sec:error}
	We now combine the preceding estimates.  
	Constants hidden in $\lesssim$ depend on the problem data as specified after \eqref{eq:material-equivalence}, and may also depend on $\beta$ and $C_m$, but not on $h$ or $\theta$.

	\begin{theorem}[Local existence and error estimates]
		\label{thm:main-error}
		Let $y\in H^3(\Omega;\R^3)$ be a local minimizer of $\E_\theta$ solving \eqref{eq:continuous-stationarity} and satisfying Assumption \ref{ass:continuous-stability} and Assumption \ref{ass:metric-scale}. 
		There are constants $c_0,c_1,C>0$ such that, if
		\begin{equation}
			h\leq h_{\rm stab}(\theta),
			\qquad
			hY\leq c_0\theta,
			\qquad
			h^2\sqrt{\ell_h}\,\theta^{\gamma-2}Y\leq c_0\theta,
			\label{eq:main-smallness}
		\end{equation}
		then the discrete stationary equation
		\begin{equation}
			\mathcal F_{\theta,h}(y_h)[\varphi_h]=0
			\qquad\forall\varphi_h\in\mathbf M_h^0
			\label{eq:discrete-stationarity}
		\end{equation}
		has a unique solution $y_h$ in the ball $B_{c_1\theta}(\Ih y)$ in the norm \eqref{eq:discrete-stability-norm}, and $y_h$ is a local minimizer of $\E_{\theta,h}$.  
		Moreover,
		\begin{equation}
			\norm{D_h^2(y_h-y)}_{L^2}
			\leq ChY\left(1+h\sqrt{\ell_h}\,\theta^{\gamma-2}\right).
			\label{eq:main-simplified-error}
		\end{equation}
		In particular, for every fixed $\theta>0$,
		$\norm{D_h^2(y_h-y)}_{L^2}=\mathcal{O}(h)$.
	\end{theorem}
	
	\begin{proof}
		Under \eqref{eq:main-smallness}, the condition $hY\leq c_0\theta$ gives
		\[
		\frac{h^2\sqrt{\ell_h}Y}{\theta}
		\leq c_0h\sqrt{\ell_h},
		\qquad
		\frac{h^2Y^2+h^3Y^2+h^4\ell_hY^2}{\theta^2}
		\leq Cc_0^2.
		\]
		Thus the right-hand side of \eqref{eq:coercivity-transfer-bound} is at most $\beta/4$ when $c_0$ is chosen sufficiently small relative to the given $\beta>0$.  
		Hence \eqref{eq:coercivity-at-interpolant} holds, $D\mathcal F_{\theta,h}(\Ih y)$ is invertible and $ \norm{D\mathcal F_{\theta,h}(\Ih y)^{-1}}\leq\frac4\beta$. 
		Let $M:=4/\beta$.  
		The smallness conditions in \eqref{eq:main-smallness} and Lemma \ref{lem:interpolant-residual} imply
		\begin{equation}
			\norm{\mathcal F_{\theta,h}(\Ih y)}_{\theta,y,h,*}\leq c\theta,
			\qquad
			h^{3/2}Y\leq c\theta,
			\label{eq:eta-small}
		\end{equation}
		with $c$ depending on $c_0$.  
		Consider the fixed-point map
		\[
		\Phi_h(z_h):=z_h-D\mathcal F_{\theta,h}(\Ih y)^{-1}\mathcal F_{\theta,h}(z_h).
		\]
		It is clear that $\norm{\Phi_h(\Ih y)-\Ih y}_{\theta,y,h}\leq M\norm{\mathcal F_{\theta,h}(\Ih y)}_{\theta,y,h,*}$.
		Choose $c_1>0$ small enough so that $CMc_1\leq1/2$ and set $\rho:=c_1\theta$.
		Choosing $c_0$ sufficiently small, we further have $M\norm{\mathcal F_{\theta,h}(\Ih y)}_{\theta,y,h,*}\leq\rho/2$ and thus $\Phi_h(\Ih y)\in B_\rho(\Ih y)$. 
		
		By Lemma \ref{lem:lipschitz-derivative} (Lipschitz continuity of $D\mathcal F_{\theta,h}$), $D\mathcal F_{\theta,h}$ is $C\theta^{-1}$-Lipschitz on $B_\rho(\Ih y)$, and therefore for any $z_h\in B_\rho(\Ih y)$,  
		\begin{equation}\label{eq:zh-property-ball}
			\begin{aligned}
				D\Phi_h(z_h)&=D\mathcal F_{\theta,h}(\Ih y)^{-1}
				\bigl(D\mathcal F_{\theta,h}(\Ih y)-D\mathcal F_{\theta,h}(z_h)\bigr),\\ 
				\sup_{z_h\in B_\rho(\Ih y)}\norm{D\Phi_h(z_h)}
				&\leq CM\theta^{-1}\rho\leq\frac12 \\ 
				\norm{D\mathcal F_{\theta,h}(z_h)-D\mathcal F_{\theta,h}(I_hy)} &\leq Cc_1\leq \beta/8.
			\end{aligned}
		\end{equation}
		Moreover, for $z_h\in B_\rho(\Ih y)$, we derive 
		\begin{align}\label{eq:phi-Ih-rel}
			\norm{\Phi_h(z_h)-\Ih y}_{\theta,y,h}&\leq \norm{\Phi_h(z_h)-\Phi_h(\Ih y)}_{\theta,y,h}+\norm{\Phi_h(\Ih y)-\Ih y}_{\theta,y,h} \\ \nonumber
			&\leq \frac12\norm{z_h-\Ih y}_{\theta,y,h}+M\norm{\mathcal F_{\theta,h}(\Ih y)}_{\theta,y,h,*}
			\leq\rho,
		\end{align}
		and so $\Phi_h$ is the contraction mapping the closed ball $B_\rho(\Ih y)$ into itself.
		Banach's fixed-point theorem ensures the existence of locally unique stationary point $y_h$ so that $\Phi_h(y_h)=y_h$ and by \eqref{eq:phi-Ih-rel} and \eqref{eq:zh-property-ball} respectively we obtain 
		\begin{equation}\label{eq:local-discrete-error}
			\begin{aligned}
				&\norm{y_h-\Ih y}_{\theta,y,h}
				\leq2M\norm{\mathcal F_{\theta,h}(\Ih y)}_{\theta,y,h,*}, \\ 
				&D\mathcal F_{\theta,h}(y_h)[v_h,v_h] \geq \frac{\beta}{8}\|v_h\|_{\theta,y,h}^2 \quad\forall v_h\in\mathbf M_h^0,
			\end{aligned}
		\end{equation}
		so that $y_h$ is a local minimizer of $\E_{\theta,h}$.  
		Finally,
		\[
		\norm{D_h^2(y_h-y)}_{L^2}
		\leq\norm{y_h-\Ih y}_{\theta,y,h}
		+\norm{D_h^2(\Ih y-y)}_{L^2}.
		\]
		We apply \eqref{eq:local-discrete-error}, Lemma \ref{lem:interpolant-residual}, and \eqref{eq:morley-interpolation-weighted} to obtain
		\begin{equation}
			\begin{aligned}
				\norm{D_h^2(y_h-y)}_{L^2}
				\leq C\Bigg[&
				hY
				+\frac{h^2}{\theta^{2-\gamma}}\sqrt{\ell_h}Y
				+\frac{h^2}{\theta}Y^2
				+\frac{h^4\sqrt{\ell_h}}{\theta^2}Y^3
				+\frac{h^3}{\theta}Y^2
				+\frac{h^5\sqrt{\ell_h}}{\theta^2}Y^3
				\Bigg].
			\end{aligned}
			\label{eq:main-full-error}
		\end{equation}
		The conditions in \eqref{eq:main-smallness} then yields \eqref{eq:main-simplified-error}.
	\end{proof}
	
	\begin{remark}[Relation to Newton's method]
		\label{rem:newton-method}
	
		For the Newton iteration to compute the minimizer of \eqref{eq:discrete-energy}, at each iteration one needs to solve
		\[
		D\mathcal F_{\theta,h}(z_h^k)[d_h^k,\varphi_h]
		=-\mathcal F_{\theta,h}(z_h^k)[\varphi_h]
		\quad\forall\varphi_h\in\mathbf M_h^0,
		\qquad z_h^{k+1}=z_h^k+d_h^k.
		\]
		Under mesh conditions in \eqref{eq:main-smallness}, coercivity and Lipschitz continuity of $D\mathcal F_{\theta,h}$ established in Lemma \ref{lem:coercivity-interpolant} and Lemma \ref{lem:lipschitz-derivative} ensure uniformly bounded inverse derivatives on a sufficiently small ball of radius $c\theta$ about $I_hy$, i.e., the interpolant of exact solution.    
		Starting from an initial state $z_h^0$ in this ball, the classical theory on Newton method \cite{Berger1977} guarantees the well-posedness of each iteration and yields the quadratic estimate: 
		\[
		\norm{z_h^{k+1}-y_h}_{\theta,y,h}
		\leq C\theta^{-1}\norm{z_h^k-y_h}_{\theta,y,h}^2.
		\]
		We emphasize that the exact state is used only in the analysis of the convergence neighborhood, whereas the practical computation requires only the discrete residual and derivative in \eqref{eq:discrete-residual}--\eqref{eq:discrete-derivative}.
	\end{remark}
	
	\begin{remark}[Resolution condition]
		\label{cor:explicit-mesh}
		Suppose $h\leq h_{\rm stab}(\theta)$ is satisfied, then Theorem \ref{thm:main-error} applies if $hY\leq c_0\theta$ and $h\ell_h^{1/4}\leq c_0\theta^{(3-\gamma)/2}Y^{-1/2}$ with a sufficiently small constant $c_0>0$. 
		For $\gamma=1$ and $Y=\mathcal{O}(1)$, the condition reads 
		\begin{equation}
			h\ell_h^{1/4}\lesssim\theta.
			\label{eq:energy-scale-existence-condition}
		\end{equation}
		Moreover, in this case, the local error constant in $ \norm{D_h^2(y_h-y)}_{L^2}\lesssim h$ is uniform in $\theta$ under the slightly stronger condition
		\begin{equation}
			h\sqrt{\ell_h}\lesssim \theta.
			\label{eq:energy-scale-uniform-rate}
		\end{equation}
		
		The two explicit restrictions in \eqref{eq:main-smallness} have different origins.  
		The consistency residual $\mathcal{O}(hY)$ must fit into the $\mathcal{O}(\theta)$ neighborhood allowed by Lemma \ref{lem:lipschitz-derivative} .
		The term $h^2\sqrt{\ell_h}\,\theta^{\gamma-2}Y$ is the stretching residual associated with the exact metric defect and the reconstructed interpolation error.
	\end{remark}
	
	\begin{remark}[Choice of the stability norm]
		\label[remark]{rem:choice-stability-norm}
		The norm equivalences \eqref{eq:state-norm-equivalence} and \eqref{eq:discrete-state-norm-equivalence} hold for each fixed $\theta$, but their constants need not be uniform as $\theta\to0$.
		Consequently, changing the norm affects both the strength of the uniform stability hypothesis and the parameter dependence of the nonlinear estimates.  
		The compactness argument in \Cref{lem:discrete-coercivity-exact} also applies to the alternatives described below, provided the corresponding continuous coercivity condition holds.  
		
		Under a modified version of Assumption \ref{ass:continuous-stability}, in which coercivity holds only for the $H^2$-seminorm, i.e., the first term of the norm in \eqref{eq:continuous-stability-norm}, which is a norm on $X$, one may carry out the local analysis using only the weaker norm $\norm{v_h}_{2,h}=\norm{D_h^2 v_h}_{L^2}$.
		However, direct estimates in this norm do not exploit the weighted control of $\Lin_y(\Rh v_h)$ in \eqref{eq:basic-discrete-controls}.
		They give a derivative Lipschitz bound of order $\theta^{-2}$ and a sufficient contraction radius of order $\theta^2$.
		By comparison, \eqref{eq:lipschitz-derivative} gives a bound of order $\theta^{-1}$ on a neighborhood of radius $\mathcal{O}(\theta)$ in the present norm.
		For uniformly $H^3$-bounded families satisfying Assumption \ref{ass:metric-scale}, the direct broken-$H^2$ argument therefore leads to the sufficient condition $h\lesssim\theta^2$, which is more restrictive than \eqref{eq:energy-scale-existence-condition}, while the first-order $H^2$ convergence rate for fixed $\theta$ can still be achieved. 
		
		Alternatively, one may strengthen the continuous and discrete norms by adding, respectively,
		\[
		\theta^{-1}\norm{\nabla v}_{L^2}^2
		\qquad\text{and}\qquad
		\theta^{-1}\norm{\nabla\Rh v_h}_{L^2}^2
		\]
		to their squares.
		The resulting three-term norms provide stronger gradient control; under the corresponding stronger uniform coercivity assumption:
		\begin{equation}\label{eq:coercivity-three-term}
			a_{\theta,y}(v,v)
			\geq \beta\left(
			\norm{v}_{\theta,y}^2
			+\theta^{-1}\norm{\nabla v}_{L^2}^2
			\right)
			\qquad\forall v\in\X,
		\end{equation}
		with $\beta$ independent of $\theta$, they yield a derivative Lipschitz bound of order $\theta^{-1/2}$ on a neighborhood of radius $\mathcal{O}(\theta^{1/2})$ and can relax the explicit mesh condition.
		However, condition \eqref{eq:coercivity-three-term} is a stronger stability
		requirement that excludes some uniformly stable families.  
		For instance, the manufactured solution \eqref{eq:cylinder-solution} in \Cref{sec:numerics} satisfies Assumption \ref{ass:continuous-stability}, but fails this stronger stability condition.
		
		The present two-term norm keeps the weighted metric control used in the local analysis while covering more examples.  
	\end{remark}
	
	\section{Global error analysis}
	\label{subsec:energy-comparison}
	The preceding theorem concerns a selected stable stationary branch.  
	When the material is not significantly compressive, the quartic structure of the energy gives a different argument that is global and avoids both the inverse-function radius and the stability-transfer threshold.  
	For $v\in W^{1,4}(\Omega;\R^3)$ we define $Q(v):=(\nabla v)^T\nabla v$.
	
	\begin{lemma}[Exact continuous energy growth]
		\label{lem:continuous-energy-growth}
		Let $y\in\mathcal A_D$ be a stationary point and let $v\in\X$.  Then
		\begin{equation}
			\begin{aligned}
				\E_\theta(y+v)-\E_\theta(y)
				={}&\frac12\norm{D^2v}_{\mathrm b}^2
				+\frac{2}{\theta^2}\ip{\Cs\G(y)}{Q(v)}
				+\frac{1}{\theta^2}\norm{\G(y+v)-\G(y)}_{\mathrm s}^2.
			\end{aligned}
			\label{eq:continuous-energy-growth}
		\end{equation}
		If
		\begin{equation}
			\norm{\G(y)_-}_{L^2}\leq c_{\rm cmp}\theta^2
			\label{eq:continuous-small-compression}
		\end{equation}
		with $c_{\rm cmp}>0$ sufficiently small, then
		\begin{equation}
			\E_\theta(y+v)-\E_\theta(y)
			\geq c\norm{D^2v}_{L^2}^2
			+\frac{1}{\theta^2}\norm{\G(y+v)-\G(y)}_{\mathrm s}^2,
			\label{eq:continuous-global-growth}
		\end{equation}
		and $y$ is the unique global minimizer in $\mathcal A_D$.
	\end{lemma}
	\begin{proof}
		A direct expansion of the energy $\E_\theta(y+v)$, using $\G(y+v)=\G(y)+\Lin_y(v)+Q(v)$, together with the cancellations implied by \eqref{eq:continuous-stationarity} and the self-adjointness of $\Cs$, yields \eqref{eq:continuous-energy-growth}.
		By \eqref{eq:weighted-compression-bound}, the Sobolev embedding $H^2\hookrightarrow W^{1,4}$, and \eqref{eq:partial-clamped-poincare}, the possibly negative second term on the right-hand side of \eqref{eq:continuous-energy-growth} is bounded below by $-C\theta^{-2}\norm{\G(y)_-}_{L^2}\norm{D^2v}_{L^2}^2$.
		We then use \eqref{eq:material-equivalence} and choose $c_{\rm cmp}$ small enough to absorb this term into the bending energy and concludes the proof of \eqref{eq:continuous-global-growth}. The growth condition \eqref{eq:continuous-global-growth} then ensures that $y$ is the unique global minimizer in $\mathcal A_D$.   
	\end{proof}
	
	In particular, the tensile case $\G(y)\succeq0$ satisfies the condition \eqref{eq:continuous-small-compression} with $c_{\rm cmp}=0$.
	
	\begin{theorem}[Error estimate for global discrete minimizers]
		\label{thm:energy-comparison}
		Let $y\in H^3(\Omega;\R^3)\cap\mathcal A_D$ be a stationary point satisfying Assumption \ref{ass:metric-scale} and \eqref{eq:continuous-small-compression} with $c_{\rm cmp}$ sufficiently small, i.e., $y$ is the unique global minimizer of \eqref{eq:continuous-minimization}.   
		For every global minimizer $y_h\in\mathbf M_h^D$ of \eqref{eq:discrete-energy},
		\begin{equation}
			\norm{D_h^2(y_h-y)}_{L^2}
			+\frac1\theta\norm{\G(\Rhd y_h)-\G(y)}_{L^2}
			\leq C\left(hY+\frac{h^2}{\theta}Y^2\right).
			\label{eq:energy-comparison-error}
		\end{equation}
	\end{theorem}
	\begin{proof}
		Set $\delta_h:=y_h-\Ih y$, $e_h:=\Rhd\Ih y-y$, and $u_h:=e_h+\Rh\delta_h$.
		By \eqref{eq:affine-reconstruction-difference}, $\Rhd y_h=y+u_h$.  
		
		For any homogeneous increment $\delta_h$, using the relation 
		\begin{equation}
			\begin{aligned}
				\ip{\Cb D_h^2\Ih y}{D_h^2\delta_h}
				={}&\ip{\Cb D^2y}{D_h^2\delta_h}
				+\ip{\Cb D_h^2(\Ih y-y)}{D_h^2\delta_h},
			\end{aligned}
			\label{eq:energy-comparison-moment}
		\end{equation}
		$\G(y+u_h)-\G(y)=\Lin_y(u_h)+Q(u_h)$ and \eqref{eq:discrete-residual-exact-extension}, we expand the energy as:  
		\begin{equation}
			\begin{aligned}
				\E_{\theta,h}(\Ih y+\delta_h)-\E_\theta(y)
				={}&b_h(y)+\tfrac12\norm{D_h^2\delta_h}_{\mathrm b}^2
				+\mathcal F_{\theta,h}(y)[\delta_h]+\ip{\Cb D_h^2(\Ih y-y)}{D_h^2\delta_h}
				\\
				&+\frac{2}{\theta^2}\ip{\Cs\G(y)}{Q(u_h)}+\frac{1}{\theta^2}
				\norm{\G(\Rhd(\Ih y+\delta_h))-\G(y)}_{\mathrm s}^2,
			\end{aligned}
			\label{eq:discrete-energy-growth}
		\end{equation}
		where
		\[
		\begin{aligned}
			b_h(y):={}&\tfrac12\left(
			\norm{D_h^2\Ih y}_{\mathrm b}^2-\norm{D^2y}_{\mathrm b}^2\right)
			+\frac{2}{\theta^2}\ip{\Cs\G(y)}{\Lin_y(e_h)}-\ip{f}{e_h}
		\end{aligned}
		\]
		is independent of $\delta_h$.  
		This is the nonconforming counterpart of \eqref{eq:continuous-energy-growth}.

		By \eqref{eq:weighted-morley-defect} and \eqref{eq:consistency-exact}, we first deduce 
		\begin{equation}
			\begin{aligned}
				&\abs{\mathcal F_{\theta,h}(y)[\delta_h]}
				+\left|\ip{\Cb D_h^2(\Ih y-y)}{D_h^2\delta_h}\right|
				\leq ChY\norm{\delta_h}_{2,h}.
			\end{aligned}
			\label{eq:energy-comparison-consistency}
		\end{equation}
		Using the minimality inequality $\E_{\theta,h}(y_h)\leq\E_{\theta,h}(\Ih y)$ and applying \eqref{eq:discrete-energy-growth} with $\Ih y$ replacing $y_h=\Ih y+\delta_h$ on the left-hand side (i.e. taking $\delta_h=0$), we deduce  
		\begin{equation}
			\begin{aligned}
				&\tfrac12\norm{D_h^2\delta_h}_{\mathrm b}^2
				+\mathcal F_{\theta,h}(y)[\delta_h]
				+\ip{\Cb D_h^2(\Ih y-y)}{D_h^2\delta_h}\\
				&\quad+\frac{2}{\theta^2}\ip{\Cs\G(y)}{Q(u_h)}
				+\frac{1}{\theta^2}\norm{\G(\Rhd y_h)-\G(y)}_{\mathrm s}^2\\
				&\leq\frac{2}{\theta^2}\ip{\Cs\G(y)}{Q(e_h)}
				+\frac{1}{\theta^2}\norm{\G(y+e_h)-\G(y)}_{\mathrm s}^2.
			\end{aligned}
			\label{eq:minimizer-energy-comparison}
		\end{equation}
		By \eqref{eq:material-equivalence} and \eqref{eq:eh-estimates}, we have 
		\begin{equation}
			\norm{\G(y+e_h)-\G(y)}_{\mathrm s}
			\leq C\left(\norm{\Lin_y(e_h)}_{L^2}+\norm{Q(e_h)}_{L^2}\right)
			\leq C(h^2+h^3)Y^2.
			\label{eq:energy-comparison-metric-interpolation}
		\end{equation}
		We then use \eqref{eq:weighted-compression-bound}, \eqref{eq:continuous-small-compression}, $u_h:=e_h+\Rh\delta_h$, $\norm{\nabla e_h}_{L^4}\leq Ch^{3/2}Y$ and
		$\norm{\nabla \Rh\delta_h}_{L^4}\leq C\norm{\delta_h}_{2,h}$ (by \eqref{eq:eh-estimates} and \eqref{eq:reconstruction-Lp}) to obtain
		\[
		\frac{2}{\theta^2}\ip{\Cs\G(y)}{Q(u_h)}
		\geq-Cc_{\rm cmp}\left(h^3Y^2+\norm{\delta_h}_{2,h}^2\right).
		\]
		For sufficiently small $c_{\rm cmp}$ the last term is absorbed into the bending energy in \eqref{eq:minimizer-energy-comparison}.
		On the right-hand side, Assumption \ref{ass:metric-scale}, boundedness of $\Cs$, and \eqref{eq:eh-estimates} imply
		\[
		\frac{2}{\theta^2}\abs{\ip{\Cs\G(y)}{Q(e_h)}}
		\leq Ch^3\theta^{\gamma-2}Y^2.
		\]
		Combining these bounds with \eqref{eq:energy-comparison-consistency}, \eqref{eq:energy-comparison-metric-interpolation}, and Young's inequality, the norm equivalences \eqref{eq:material-equivalence} yields 
		\begin{equation}
			\begin{aligned}
				&\norm{D_h^2\delta_h}_{L^2}^2
				+\theta^{-2}\norm{\G(\Rhd y_h)-\G(y)}_{L^2}^2\\
				&\qquad\leq C\left[h^2Y^2+h^3Y^2
				+h^3\theta^{\gamma-2}Y^2+\frac{h^4+h^6}{\theta^2}Y^4\right].
			\end{aligned}
			\label{eq:energy-comparison-squared}
		\end{equation}
		Since $0<\theta\leq1$, $\gamma\geq1$, and $Y\geq1$,
		\[
		h^{3/2}\theta^{(\gamma-2)/2}Y
		\leq h^{3/2}\theta^{-1/2}Y
		\leq\tfrac12hY+\tfrac12\frac{h^2}{\theta}Y^2.
		\]
		Taking square roots in \eqref{eq:energy-comparison-squared} and using $h\lesssim 1$ therefore yields
		\[
		\norm{D_h^2\delta_h}_{L^2}
		+\theta^{-1}\norm{\G(\Rhd y_h)-\G(y)}_{L^2}
		\leq C\left(hY+\frac{h^2}{\theta}Y^2\right).
		\]
		Finally, \eqref{eq:morley-interpolation-weighted} and the triangle inequality prove \eqref{eq:energy-comparison-error}.
	\end{proof}
	
	Note that there is no mesh-thickness smallness condition and no occurrence of $h_{\rm stab}(\theta)$ in this result, and the estimate holds on every mesh in the shape-regular family.  
	Moreover, if we further assume the mesh condition $hY\lesssim\theta$, then the parameter-uniform first-order estimate holds: 
	\begin{equation}
		\norm{D_h^2(y_h-y)}_{L^2}
		+\theta^{-1}\norm{\G(\Rhd y_h)-\G(y)}_{L^2}
		\lesssim hY.
		\label{eq:energy-comparison-uniform}
	\end{equation}
	
	\begin{corollary}[Global discrete minimizers]
		\label{cor:local-global-identification}
		Let $y\in H^3(\Omega;\R^3)\cap\mathcal A_D$ be a stationary point satisfying
		Assumption~\ref{ass:metric-scale} and \eqref{eq:continuous-small-compression},
		with $c_{\rm cmp}>0$ sufficiently small, i.e., $y$ is the unique global minimizer of \eqref{eq:continuous-minimization}.   
		There exist constants $\widetilde c_0,c_1>0$, independent of $h$ and $\theta$, such that, if
		\[
		hY\leq \widetilde c_0\theta,
		\qquad
		h^2\sqrt{\ell_h}\,\theta^{\gamma-2}Y\leq \widetilde c_0\theta,
		\]
		then the discrete stationary point $y_h$ constructed by the local argument of Theorem~\ref{thm:main-error} in the ball $B_{c_1\theta}(\Ih y)$ is the unique global minimizer of $\E_{\theta,h}$ in $\mathbf M_h^D$.
	\end{corollary}
	
	\begin{proof}
		We first note that $y$ is the unique global minimizer of $\E_\theta$ from Lemma~\ref{lem:continuous-energy-growth}.
		Moreover, recall that, under the assumption \eqref{eq:continuous-small-compression}, the discrete coercivity \eqref{eq:small-negative-discrete-coercivity} holds uniformly as in Remark~\ref{cor:small-negative-metric} so that the proof of Theorem~\ref{thm:main-error} applies without the additional condition $h\leq h_{\rm stab}(\theta)$. 
		We therefore obtain a unique discrete stationary point $y_h$ in $B_{c_1\theta}(\Ih y)$.
		
		Let $\widetilde y_h\in\mathbf M_h^D$ be an arbitrary global minimizer of $\E_{\theta,h}$, whose existence follows from Proposition~\ref{prop:discrete-existence}. Theorem~\ref{thm:energy-comparison} and the Morley interpolation estimate \eqref{eq:morley-interpolation-weighted} imply
		\begin{align}
			\norm{D_h^2(\widetilde y_h-\Ih y)}_{L^2}
			&\leq
			\norm{D_h^2(\widetilde y_h-y)}_{L^2}
			+\norm{D_h^2(\Ih y-y)}_{L^2}
			\leq
			C\left(
			hY+\frac{h^2}{\theta}Y^2
			\right).
			\label{eq:global-minimizer-hessian-local}
		\end{align}
		Consequently, Lemma~\ref{lem:reconstruction-GN},
		\eqref{eq:global-minimizer-hessian-local}, and
		\eqref{eq:reconstructed-W1q} with $q=4$ give
		\begin{align}
			\norm{\nabla(\Rhd\widetilde y_h-y)}_{L^4}
			&\leq
			\norm{\nabla\Rh(\widetilde y_h-\Ih y)}_{L^4}
			+\norm{\nabla(\Rhd\Ih y-y)}_{L^4}
			\notag\\
			&\leq
			C\left(
			hY+\frac{h^2}{\theta}Y^2+h^{3/2}Y
			\right).
			\label{eq:global-minimizer-gradient-local}
		\end{align}
		Using
		\[
		\begin{aligned}
			\Lin_y\bigl(\Rh(\widetilde y_h-\Ih y)\bigr)
			={}&
			\G(\Rhd\widetilde y_h)-\G(y)
			-Q(\Rhd\widetilde y_h-y)-\Lin_y(\Rhd\Ih y-y),
		\end{aligned}
		\]
		Theorem~\ref{thm:energy-comparison}, \eqref{eq:global-minimizer-gradient-local}, and \eqref{eq:eh-estimates} yield
		\begin{align}
			\theta^{-1}
			\norm{\Lin_y(\Rh(\widetilde y_h-\Ih y))}_{L^2}
			\leq{}&
			C\left(
			hY+\frac{h^2}{\theta}Y^2
			\right)
			+
			\frac{C}{\theta}
			\left(
			hY+\frac{h^2}{\theta}Y^2+h^{3/2}Y
			\right)^2 .
			\label{eq:global-minimizer-linearized-metric}
		\end{align}
		Since $hY\leq \widetilde c_0\theta$ and $h\leq1$, we have $\frac{h^2}{\theta}Y^2\leq \widetilde c_0hY$ and $h^{3/2}Y\leq hY$. 
		Combining \eqref{eq:global-minimizer-hessian-local} and \eqref{eq:global-minimizer-linearized-metric} with the definition \eqref{eq:discrete-stability-norm} therefore gives
		\[
		\norm{\widetilde y_h-\Ih y}_{\theta,y,h}
		\leq ChY
		\leq C\widetilde c_0\theta.
		\]
		Taking $\widetilde c_0$ small enough so that $C\widetilde c_0<c_1$, we conclude that any discrete global minimizer $\widetilde y_h$ is in $B_{c_1\theta}(\Ih y)$.
		
		Since $\E_{\theta,h}$ is differentiable on the finite-dimensional affine space $\mathbf M_h^D$, every global minimizer is a discrete stationary point. 
		There is only one discrete stationary point in $B_{c_1\theta}(\Ih y)$ by Theorem~\ref{thm:main-error}. 
		Hence $\widetilde y_h=y_h$, and $y_h$ is the unique global minimizer of $\E_{\theta,h}$.
	\end{proof}
	
	\section{Numerical experiments}
	\label{sec:numerics}
	We present three benchmark experiments that illustrate the numerical analysis theory developed above and demonstrate the performance of the proposed Morley FEM for \eqref{eq:continuous-minimization}.
	
	\subsection{Implementation and solvers}
	\label{subsec:num-implementation}
	We use the Newton's method to minimize \eqref{eq:discrete-energy}. 
	Given $z_h^k\in\mathbf M_h^D$, the Newton step seeks $d_h^k\in\mathbf M_h^0$ such that
	\begin{equation}
		D\mathcal F_{\theta,h}(z_h^k)[d_h^k,\varphi_h]
		=-\mathcal F_{\theta,h}(z_h^k)[\varphi_h],
		\quad\forall\,\varphi_h\in\mathbf M_h^0,
		\label{eq:num-newton-direction}
	\end{equation}
	and updates $z_h^{k+1}=z_h^k+d_h^k$. 
	
	Let $\{\phi_j\}_{j=1}^N$ be the scalar Morley basis of $\Mh^0$.
	The corresponding vector-valued basis of $\mathbf M_h^0$ is given by 
	\[\Phi_{(c-1)N+j}:=\phi_j\boldsymbol e_c, \qquad j=1,\ldots,N,\quad c=1,2,3,\]
	where $\boldsymbol e_c$ denotes the $c$-th standard Cartesian basis vector in $\R^3$.
	Expanding the increment of Newton step as $d_h^k=\sum_{j=1}^{3N}d_j^k\Phi_j$ and testing \eqref{eq:num-newton-direction} with $\varphi_h=\Phi_i$ for $i=1,\ldots,3N$ yields the linear system
	\[H^k d^k=-r^k, \qquad d^k=(d_j^k)_{j=1}^{3N}\in\R^{3N},\]
	where the residual vector $r^k\in\R^{3N}$ and system matrix
	$H^k\in\R^{3N\times 3N}$ have entries
	\[r_i^k:=\mathcal F_{\theta,h}(z_h^k)[\Phi_i], \qquad H_{ij}^k:=D\mathcal F_{\theta,h}(z_h^k)[\Phi_j,\Phi_i], \qquad i,j=1,\ldots,3N.\]
	Setting $U_h^k:=\Rhd z_h^k$ and $V_i:=\Rh\Phi_i$, we deduce from
	\eqref{eq:discrete-residual} and \eqref{eq:discrete-derivative} that
	\begin{equation}
		\begin{aligned}
			r_i^k
			&=\ip{\Cb D_h^2z_h^k}{D_h^2\Phi_i}
			+\frac{2}{\theta^2}
			\ip{\Cs\G(U_h^k)}{\Lin_{U_h^k}(V_i)}
			-\ip{f}{V_i},\\
			H_{ij}^k
			&=B_{ij}
			+\frac{2}{\theta^2}
			\ip{\Cs\Lin_{U_h^k}(V_j)}{\Lin_{U_h^k}(V_i)}
			+\frac{4}{\theta^2}
			\ip{\Cs\G(U_h^k)}{(\nabla V_j)^T\nabla V_i},
		\end{aligned}
		\label{eq:num-newton-entries}
	\end{equation}
	where $B=(B_{ij})_{i,j=1}^{3N}$ corresponds to the bending term with entries
	$B_{ij}:=\ip{\Cb D_h^2\Phi_j}{D_h^2\Phi_i}$.
	While $B$ is assembled once in the standard manner and remains fixed
	throughout the Newton iterations, assembling the stretching and load
	terms additionally requires the reconstructed basis functions $V_i$ and
	the reconstructed iterate $U_h^k$.
	
	On each triangle $K\in\T_h$, let
	\[\boldsymbol q(x)=(q_1(x),\ldots,q_6(x)):=(1,x_1,x_2,x_1^2,x_1x_2,x_2^2)\]
	be the row vector of quadratic monomials, and let $\{d_i^K\}_{i=1}^6$
	denote the local Morley degrees of freedom, consisting of the three
	vertex values and the three edge-average normal derivatives taken with
	respect to fixed global edge normals.
	Let $A_K\in\R^{6\times 6}$ be the matrix with entries
	$(A_K)_{ij}:=d_i^K(q_j)$, and let $C_K\in\R^{6\times 6}$ satisfy
	$A_KC_K=I_6$.
	The local Morley basis functions on $K$ are then given by
	\[(\phi_1^K(x),\ldots,\phi_6^K(x))=\boldsymbol q(x)C_K.\]
	Consequently, any polynomial $p\in\mathbb P_2(K)$ admits the
	representation
	\begin{equation}
		p(x)=\boldsymbol q(x)C_K\boldsymbol d_K(p),
		\qquad
		\boldsymbol d_K(p):=(d_1^K(p),\ldots,d_6^K(p))^T.
		\label{eq:local-morley-evaluation}
	\end{equation}
	The gradients and Hessians of the local basis functions are obtained
	directly by differentiating the monomial entries of $\boldsymbol q$.
	
	Let $\{\ell_j\}_{j=1}^N$ be the nodal basis of $S_{h,D}^2$ associated
	with the free quadratic Lagrange nodes $\{x_j\}_{j=1}^N$.
	The scalar reconstruction $\Rh$ is represented by the sparse matrix
	$P_h\in\R^{N\times N}$ defined via
	\begin{equation}
		\Rh\phi_i=\sum_{j=1}^N(P_h)_{ji}\ell_j,
		\qquad
		(P_h)_{ji}:=(\Rh\phi_i)(x_j).
		\label{eq:num-reconstructed-basis}
	\end{equation}
	When $x_j$ is a vertex, the entry $(P_h)_{ji}=\phi_i(x_j)$ is read directly from the Morley degrees of freedom.
	At an edge midpoint $x_j=m_e$, we evaluate the trace $\phi_i\vert{}_K(m_e)$
	on each adjacent triangle $K\in\T_h$ using
	\eqref{eq:local-morley-evaluation},
	\[\phi_i\vert{}_K(m_e)=\boldsymbol q(m_e)C_K\boldsymbol d_K(\phi_i\vert{}_K),\]
	and then apply the definition \eqref{eq:Rh-midpt}.
	Because $P_h$ depends only on the mesh, it is also assembled once.
	
	The componentwise reconstruction on $\mathbf M_h^0$ is therefore
	represented by the block-diagonal matrix
	$R_h:=I_3\otimes P_h\in\R^{3N\times 3N}$, whose $i$-th column corresponds to the quadratic Lagrange coefficients of $V_i$. 
	For the lifting $y_{_D}$ of the boundary data, we let $z_{h,D}:=I_hy_{_D}$ and let $I_h^{\mathrm L}y_{_D}$ denote its quadratic Lagrange interpolant. 
	Expanding the iterate as $z_h^k=z_{h,D}+\sum_{i=1}^{3N}z_i^k\Phi_i$, we compute the reconstructed iterate as
	\[
	U_h^k
	=I_h^{\mathrm L}y_{_D}+\sum_{i=1}^{3N}z_i^kV_i,
	\]
	where the lifting contribution $I_h^{\mathrm L}y_{_D}$ is computed only once.

	It is challenging to find a good initial guess $z_h^0$ for Newton's method applied to this problem, especially when no exact solution is known explicitly.
	We consider a modified Newton method with energy line search. 
	We define $(M_R)_{ij}:=\ip{D_h^2\Phi_j}{D_h^2\Phi_i}$ and measure stationarity by the residual
	\begin{equation}\label{eq:newton-residual}
		R(z_h^k)
		=\bigl((r^k)^T M_R^{-1}r^k\bigr)^{1/2}.
	\end{equation}
	If $(r^k)^T d^k\geq0$ at a nonstationary iterate, we conduct an Armijo backtracking as follows. 
	We find $\widetilde{d^k}$ by $M_R\widetilde{d^k}=-r^k$ so that $(r^k)^T\widetilde{d^k}=-R(z_h^k)^2<0$. 
	Let $\widetilde{d^k_h}$ denote the Morley finite element function represented by the coefficient vector $\widetilde{d^k}$.   
	Starting with $\alpha_k=1$, we halve the step length $\alpha_k$ until
	\[
	\E_{\theta,h}(z_h^k+\alpha_k \widetilde{d^k_h})
	\leq \E_{\theta,h}(z_h^k)
	+c_{\mathrm A}\alpha_k(r^k)^T\widetilde{d^k},
	\qquad c_{\mathrm A}=10^{-4}.
	\]
	The accepted updates are $z_h^{k+1}=z_h^k+\alpha_k \widetilde{d^k_h}$. We terminate the iteration when $R(z_h^k)\leq10^{-8}$.

	When a manufactured solution $y^*$ is available, we measure the following errors in our numerical simulations: 
	\begin{equation}
		\begin{aligned}
			E_{2,h}
			&:=\norm{D_h^2(y_h-y^*)}_{L^2(\Omega)},\\
			E_{\theta,y^*,h}
			&:=\Bigl(E_{2,h}^2+\theta^{-2}
			\norm{\Lin_{y^*}(\Rhd y_h-y^*)}_{L^2(\Omega)}^2
			\Bigr)^{1/2},\\
			\widetilde E_{\theta,y^*,h}
			&:=E_{2,h}+\theta^{-1}
			\norm{\G(\Rhd y_h)-\G(y^*)}_{L^2(\Omega)}.
		\end{aligned}
		\label{eq:num-errors}
	\end{equation}
	The last quantity is precisely the left-hand side of the
	global error estimate in \Cref{thm:energy-comparison},
	which we report to validate the global theory. 
	For two successive mesh sizes $h>h'$, the experimental order of convergence (EOC) is calculated by $\log(E_h/E_{h'})/\log(h/h')$. 
	When no explicit expression for the exact solution is known, we measure the error using a reference solution $y_h^{\mathrm{ref}}$ computed on the finest mesh, and replace $y^*$ by $y_h^{\mathrm{ref}}$ in the above definitions of $E_{2,h}$ and $E_{\theta,y^*,h}$.

	Moreover, the integrals on $K\in\T_h$ are evaluated by mapping each physical triangle to the unit square through a Duffy transformation \cite{Duffy1982}, followed by tensor-product Gauss--Legendre quadrature. 
	With $q$ representing the number of Gauss points in each coordinate direction (i.e. $q^2$ quadrature points per triangle), we take $q=10$ for the bending and stretching terms in \eqref{eq:discrete-energy} and their contributions to \eqref{eq:discrete-residual} and \eqref{eq:discrete-derivative}, while $q=14$ is used for the load term and the error measures in \eqref{eq:num-errors}.
	
	\subsection{Benchmark example: stretched cylinder}
	\label{subsec:num-cylinder}
	We set $\Omega=(0,1)^2$, $g=I_2$, $\mu>0$, and $\lambda=0$.
	With $R>0$, $\kappa>0$, and $a_\theta:=(1+\kappa\theta^2/\mu)^{1/2}$, we define a manufactured solution 
	\begin{equation}
		y_\theta^*(x_1,x_2)=
		\begin{pmatrix}
			a_\theta R\sin(x_1/R)\\ x_2\\
			a_\theta R(1-\cos(x_1/R))
		\end{pmatrix}.
		\label{eq:cylinder-solution}
	\end{equation}
	We impose the Dirichlet boundary condition $y=y_\theta^*$ and $\partial_n y=\partial_n y_\theta^*$ on the two vertical sides, i.e., $\Gamma_D=(\{0\}\cup\{1\})\times(0,1)$. 
	We readily verify that 
	\begin{equation}
		\G(y_\theta^*)=\frac{\kappa\theta^2}{\mu}
		e_1\otimes e_1,\quad
		\frac4{\theta^2}\Cs\G(y_\theta^*)
		=\kappa e_1\otimes e_1, \quad 
		e_1=(1,0)^T\in\mathbb R^2.
		\label{eq:cylinder-metric}
	\end{equation}
	We take the associated manufactured body force to be $f_\theta=\frac{\mu}{6}\partial_{1111}y_\theta^*-\kappa\partial_{11}y_\theta^*$.  Moreover, $y_\theta^*$ satisfies the stationary equation $\mathcal F_\theta(y_\theta^*)[v]=0$ for any $v\in\X$ by a direct calculation.
	
	Since $\G(y_\theta^*)\succeq0$, Lemma \ref{lem:continuous-energy-growth} ensures that  $y_\theta^*$ is the unique continuous global minimizer.
	Moreover, $y_\theta^*$ satisfies the Assumption \ref{ass:metric-scale} due to \eqref{eq:cylinder-metric}, 
	and the global estimate in \Cref{thm:energy-comparison} applies to every global discrete minimizer.
	
	We take $\mu=6$, $R=\frac{1}{\pi}$, $\kappa=1$ and examine errors for (i) fixed $\theta$ with $h\downarrow0$ and (ii) $\theta=ch$ with $c=0.5,2$.
	We initialize the Newton iterates \eqref{eq:num-newton-direction} with $I_hy^*$. 
	In all the cases, we observe first-order error rate in discrete $H^2$ norm and energy norms in \eqref{eq:num-errors}, and the data are reported in \Cref{tab:num-cylinder-results}, \Cref{tab:num-cylinder-theta-c0p5-h} and \Cref{tab:num-cylinder-theta-c2-h}.    
	
	Here and in the tables throughout the remainder of the paper, $\rm{red}$ denotes the mesh refinement level, $\rm{DOFs}$ the number of degrees of freedom, $N_{\rm nl}$ the number of Newton iterations, and $R_{\rm final}$ the final residual, defined in \eqref{eq:newton-residual}, upon termination of the Newton iterations.    
	
	\begin{table}[htbp]
		\centering\small
		\caption{Stretched cylinder with fixed $\theta=10^{-1}$. The errors in all three norms defined in \eqref{eq:num-errors} decay approximately linearly, consistent with the global error estimates of Theorem~\ref{thm:energy-comparison} for fixed $\theta$.}
		\label{tab:num-cylinder-results}
		\resizebox{\textwidth}{!}{%
			\begin{tabular}{rrrrrrrrrrr}
				\toprule
				{red} & {$h$} & {DOFs} & {$N_{\rm nl}$} & {$R_{\rm final}$}
				& \multicolumn{2}{c}{$E_{2,h}$}
				& \multicolumn{2}{c}{$E_{\theta,y^*,h}$}
				& \multicolumn{2}{c}{$\widetilde E_{\theta,y^*,h}$} \\
				\cmidrule(lr){6-7}\cmidrule(lr){8-9}\cmidrule(lr){10-11}
				& & & & & {error} & {EOC}
				& {error} & {EOC}
				& {error} & {EOC} \\
				\midrule
				\num{3} & \num{0.1768} & \num{867} & \num{3} & \num{1.981e-13} & \num{0.5693} & \multicolumn{1}{c}{--} & \num{0.5861} & \multicolumn{1}{c}{--} & \num{0.7099} & \multicolumn{1}{c}{--} \\
				\num{4} & \num{0.08839} & \num{3267} & \num{2} & \num{5.034e-09} & \num{0.3178} & \num{0.8408} & \num{0.3203} & \num{0.872} & \num{0.3571} & \num{0.9914} \\
				\num{5} & \num{0.04419} & \num{12675} & \num{2} & \num{2.063e-11} & \num{0.1643} & \num{0.9517} & \num{0.1647} & \num{0.9594} & \num{0.1752} & \num{1.027} \\
				\num{6} & \num{0.0221} & \num{49923} & \num{2} & \num{1.159e-11} & \num{0.08302} & \num{0.9851} & \num{0.08307} & \num{0.9873} & \num{0.08595} & \num{1.028} \\
				\num{7} & \num{0.01105} & \num{198147} & \num{2} & \num{1.296e-10} & \num{0.04163} & \num{0.9958} & \num{0.04164} & \num{0.9964} & \num{0.04238} & \num{1.02} \\
				\bottomrule
			\end{tabular}%
		}
	\end{table}
	\begin{table}[htbp]
		\centering\small
		\caption{Stretched cylinder with $\theta=0.5h$. The errors still exhibit linear convergence and are consistent with the second term in the estimate \eqref{eq:energy-comparison-error} for $\theta$ proportional to $h$.}
		\label{tab:num-cylinder-theta-c0p5-h}
		\resizebox{\textwidth}{!}{%
			\begin{tabular}{rrrrrrrrrrr}
				\toprule
				{red} & {$h$} & {DOFs} & {$N_{\rm nl}$} & {$R_{\rm final}$}
				& \multicolumn{2}{c}{$E_{2,h}$}
				& \multicolumn{2}{c}{$E_{\theta,y^*,h}$}
				& \multicolumn{2}{c}{$\widetilde E_{\theta,y^*,h}$} \\
				\cmidrule(lr){6-7}\cmidrule(lr){8-9}\cmidrule(lr){10-11}
				& & & & & {error} & {EOC}
				& {error} & {EOC}
				& {error} & {EOC} \\
				\midrule
				\num{2} & \num{0.3536} & \num{243} & \num{3} & \num{5.114e-10} & \num{0.9610} & \multicolumn{1}{c}{--} & \num{1.005} & \multicolumn{1}{c}{--} & \num{1.264} & \multicolumn{1}{c}{--} \\
				\num{3} & \num{0.1768} & \num{867} & \num{3} & \num{4.821e-13} & \num{0.5621} & \num{0.7737} & \num{0.5825} & \num{0.7864} & \num{0.7158} & \num{0.8203} \\
				\num{4} & \num{0.08839} & \num{3267} & \num{3} & \num{3.571e-13} & \num{0.3061} & \num{0.8767} & \num{0.3148} & \num{0.8875} & \num{0.3798} & \num{0.9142} \\
				\num{5} & \num{0.04419} & \num{12675} & \num{2} & \num{2.590e-10} & \num{0.1598} & \num{0.9377} & \num{0.1636} & \num{0.9443} & \num{0.1949} & \num{0.9626} \\
				\num{6} & \num{0.02210} & \num{49923} & \num{2} & \num{1.498e-11} & \num{0.08160} & \num{0.9697} & \num{0.08335} & \num{0.9731} & \num{0.09855} & \num{0.9837} \\
				\bottomrule
			\end{tabular}%
		}
	\end{table}
	\begin{table}[htbp]
		\centering\small
		\caption{Stretched cylinder with $\theta=2h$. The errors still exhibit linear convergence and are consistent with the second term in the estimate \eqref{eq:energy-comparison-error} for $\theta$ proportional to $h$.}
		\label{tab:num-cylinder-theta-c2-h}
		\resizebox{\textwidth}{!}{%
			\begin{tabular}{rrrrrrrrrrr}
				\toprule
				{red} & {$h$} & {DOFs} & {$N_{\rm nl}$} & {$R_{\rm final}$}
				& \multicolumn{2}{c}{$E_{2,h}$}
				& \multicolumn{2}{c}{$E_{\theta,y^*,h}$}
				& \multicolumn{2}{c}{$\widetilde E_{\theta,y^*,h}$} \\
				\cmidrule(lr){6-7}\cmidrule(lr){8-9}\cmidrule(lr){10-11}
				& & & & & {error} & {EOC}
				& {error} & {EOC}
				& {error} & {EOC} \\
				\midrule
				\num{2} & \num{0.3536} & \num{243} & \num{3} & \num{3.449e-09} & \num{1.166} & \multicolumn{1}{c}{--} & \num{1.182} & \multicolumn{1}{c}{--} & \num{1.371} & \multicolumn{1}{c}{--} \\
				\num{3} & \num{0.1768} & \num{867} & \num{3} & \num{1.106e-13} & \num{0.6232} & \num{0.9040} & \num{0.6281} & \num{0.9121} & \num{0.7027} & \num{0.9641} \\
				\num{4} & \num{0.08839} & \num{3267} & \num{2} & \num{4.474e-09} & \num{0.3228} & \num{0.9492} & \num{0.3241} & \num{0.9546} & \num{0.3521} & \num{0.9969} \\
				\num{5} & \num{0.04419} & \num{12675} & \num{2} & \num{2.195e-11} & \num{0.1641} & \num{0.9759} & \num{0.1645} & \num{0.9782} & \num{0.1758} & \num{1.002} \\
				\num{6} & \num{0.02210} & \num{49923} & \num{2} & \num{1.220e-11} & \num{0.08269} & \num{0.9889} & \num{0.08284} & \num{0.9899} & \num{0.08772} & \num{1.003} \\
				\bottomrule
			\end{tabular}%
		}
	\end{table}
	
	\subsection{Benchmark example: compressed cylinder}
	\label{sec:manufactured-local-minimizer}
	We set $\Omega=(0,1)^2$, $g=I_2$, $\mu=6$ and $\lambda=0$. We consider a manufactured solution $y_\theta^*$ in the form of \eqref{eq:cylinder-solution} with $R=\frac{1}{2\pi}$ and $a_\theta=\sqrt{1-\frac{\theta^2}{6R^2}}$. 
	We take $\Gamma_D=(\{0\}\cup\{1\})\times(0,1)$ with the Dirichlet boundary data prescribed by $y_\theta^*$.

\begin{figure}[htbp]
		\centering
		\begin{subfigure}[t]{0.48\linewidth}\centering
    \includegraphics[width=\linewidth]{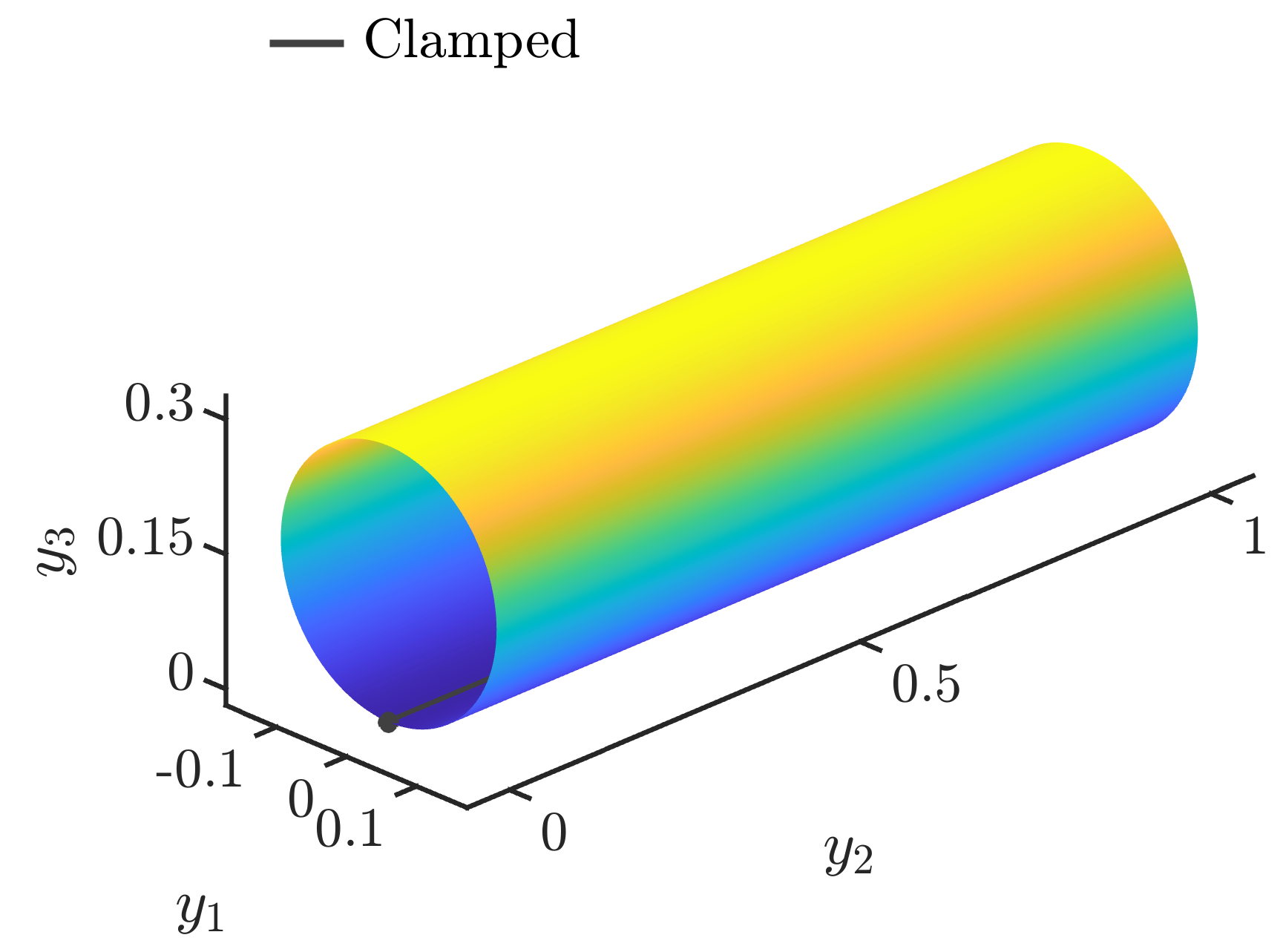}%
    \caption{Exact equilibrium $y_\theta^*$}\label{fig:compressed-cylinder-exact}
\end{subfigure}\hfill
\begin{subfigure}[t]{0.48\linewidth}\centering
    \includegraphics[width=\linewidth]{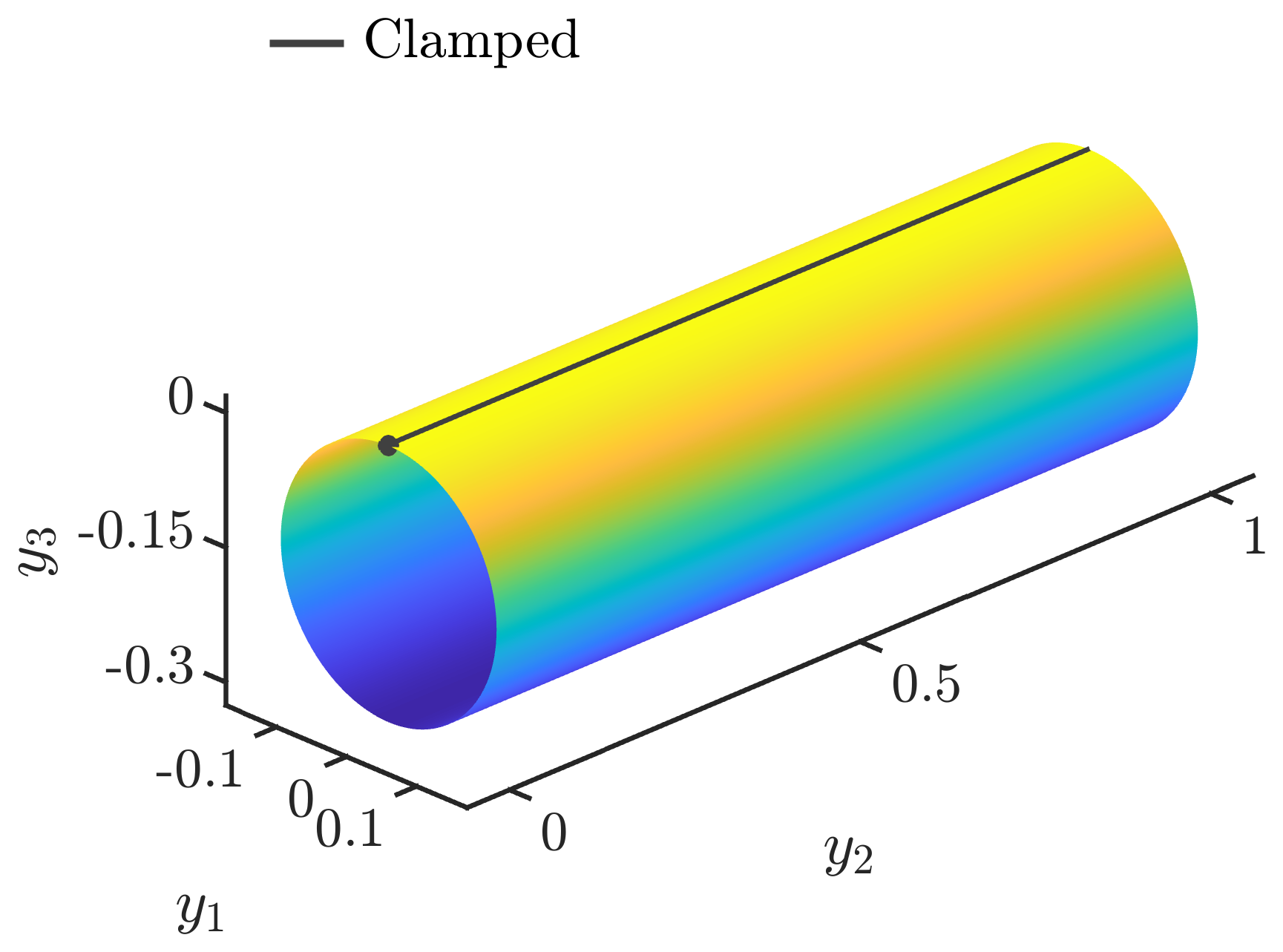}%
    \caption{Reflected equilibrium $\widetilde y_\theta$}\label{fig:compressed-cylinder-reflected}
\end{subfigure}
		\caption{Compressed cylinder with $\theta=0.1$: manufactured solution $y_\theta^*$ and its reflection $\widetilde y_\theta$.
			The dark lines mark the clamped boundary.}
		\label{fig:compressed-cylinder-reflection}
	\end{figure}

	Moreover, we take the corresponding body force to be $f_\theta=\partial_{1111}y_\theta^*+R^{-2}\partial_{11}y_\theta^*=0$.
	It is straightforward to verify that $y_\theta^*$ is an exact stationary point and  
	\begin{equation}
		\G(y_\theta^*)
		=-\frac{\theta^2}{6R^2}e_1\otimes e_1.
		\label{eq:local-manufactured-defect}
	\end{equation} 
	Using the energy identity \eqref{eq:continuous-energy-growth} together with the Poincaré-type inequality (cf.\ \cite{SteinShakarchi2003})
	\begin{equation}\label{eq:poincare-per}
		\norm{\partial_{11}v}_{L^2(\Omega)}^2\geq R^{-2}\norm{\partial_1v}_{L^2(\Omega)}^2
		\qquad\text{for any }v\in\X,
	\end{equation}
	which follows from that $v$ is periodic in the $x_1$-direction in this example (see Figure~\ref{fig:compressed-cylinder-reflection}), we obtain
	\[
	\E_\theta(y_\theta^*+v)-\E_\theta(y_\theta^*)
	=
	\frac12\left(
	\|D^2v\|_{L^2}^2-R^{-2}\|\partial_1v\|_{L^2}^2
	\right)
	+\frac{1}{\theta^2}
	\|G(y_\theta^*+v)-G(y_\theta^*)\|_s^2
	\ge 0
	\]
	for any $v\in\X$. Hence $y_\theta^*$ is a global minimizer.
	
	Unlike the benchmark example in Section \ref{subsec:num-cylinder}, the metric defect is now negative semidefinite.
	In this case, we note that a reflected deformation $\widetilde y_\theta=\operatorname{diag}(1,1,-1)y_\theta^*$ satisfies the same Dirichlet boundary condition and preserves both the metric tensor and the bending energy. As $f_\theta=0$, we have
	\[
	\E_\theta(\widetilde y_\theta)
	=\E_\theta(y_\theta^*),
	\qquad
	\widetilde y_\theta\neq y_\theta^*.
	\]
	Therefore, $y_\theta^*$ is not the unique global minimizer. In fact, it does not satisfy assumption \eqref{eq:continuous-small-compression}: although \eqref{eq:local-manufactured-defect} is indeed of order $\mathcal{O}(\theta^2)$, the constant may not be small enough as required in \eqref{eq:continuous-small-compression}.  
	Both $y_\theta^*$ and $\widetilde y_\theta$ are plotted in \Cref{fig:compressed-cylinder-reflection}.
	
	We next verify that Assumptions~\ref{ass:continuous-stability} and~\ref{ass:metric-scale}, which are required for the local theory in Section~\ref{sec:stability-consistency}, are satisfied.  
	First, $\norm{\G(y_\theta^*)}_{L^2(\Omega)}=\frac{\theta^2}{6R^2}$ implies that Assumption \ref{ass:metric-scale} holds with $\gamma=2$.
	Moreover, $\norm{y_\theta^*}_{H^3(\Omega)}$ is uniformly bounded with a constant independent of $\theta$.
	
	To verify Assumption \ref{ass:continuous-stability}, we first substitute the expression of $y_\theta^*$ into \eqref{eq:continuous-linearization} to obtain that for any $v\in X$
	\begin{equation}
		a_{\theta,y_\theta^*}(v,v)
		=T(v)+\frac{3}{\theta^2}
		\norm{L_{y_\theta^*}(v)}_{L^2(\Omega)}^2,
		\qquad T(v):=
		\norm{D^2v}_{L^2(\Omega)}^2
		-R^{-2}\norm{\partial_1v}_{L^2(\Omega)}^2.
		\label{eq:local-manufactured-second-variation}
	\end{equation}
	We deduce that $T(v)\geq0$ by \eqref{eq:poincare-per} and observe that $\ker T=\left\{(1-\cos(x_1/R))c:c\in\mathbb R^3\right\}$. 
	For $v\in\ker T$, a direct calculation leads to
	\[
	L_{y_\theta^*}(v)
	=
	\frac{\sin(x_1/R)}{R}
	\begin{pmatrix}
		2a_\theta
		\bigl(c_1\cos(x_1/R)+c_3\sin(x_1/R)\bigr)
		& c_2\\
		c_2 & 0
	\end{pmatrix}.
	\]  
	Therefore, $\ker T\cap\ker L_{y_\theta^*}=\{0\}$, and $a_{\theta,y_\theta^*}(v,v)\ge0$, with equality if and only if $v=0$.
	We next show that, if $\theta\in(0,0.1]$, 
	\begin{equation}
		T(v)+\norm{L_{y_\theta^*}(v)}_{L^2(\Omega)}^2
		\gtrsim\norm{D^2v}_{L^2(\Omega)}^2
		\qquad\forall v\in\X,
		\label{eq:compressed-cylinder-coercivity}
	\end{equation}
	with a constant independent of $\theta$.
	
	We proceed by contradiction. Suppose there exist $\{\theta_j\}_j\subset(0,0.1]$ and $\{v_j\}_j\subset\X$ such that
	\[
	\norm{D^2v_j}_{L^2(\Omega)}=1,
	\qquad
	T(v_j)+\norm{L_{y_{\theta_j}^*}(v_j)}_{L^2(\Omega)}^2
	\longrightarrow 0.
	\]
	By Poincar\'e inequality, $\{v_j\}_j$ is uniformly bounded in $H^2(\Omega;\mathbb R^3)$. Hence, along a subsequence, $v_j\rightharpoonup v$ in $H^2$ and $v_j\to v$ in $H^1$ for some $v\in\X$. Therefore,
	\[
	R^{-2}\norm{\partial_1v}_{L^2(\Omega)}^2
	=\lim_{j\to\infty} R^{-2}\norm{\partial_1v_j}_{L^2(\Omega)}^2
	=\lim_{j\to\infty}\bigl(1-T(v_j)\bigr)=1,
	\]
	and thus $v\neq0$.
	Moreover, by weak lower semicontinuity we deduce that $0\leq T(v)\leq\liminf_{j\to\infty}T(v_j)=0$. Consequently, $v\in\ker T$.
	Since $(\nabla y_\theta^*)^T\nabla y_\theta^*=\operatorname{diag}(a_\theta^2,1)$, the pointwise operator norm of $\nabla y_\theta^*$ is $1$. It follows that
	\[
	\norm{L_{y_{\theta_j}^*}(v)}_{L^2(\Omega)}
	\leq \norm{L_{y_{\theta_j}^*}(v_j)}_{L^2(\Omega)}
	+2\norm{\nabla(v-v_j)}_{L^2(\Omega)}
	\longrightarrow 0.
	\]
	On the other hand, we observe that $a_\theta$ is uniformly bounded away from zero for
	$0<\theta\leq0.1$, and calculate that for any $v=(1-\cos(x_1/R))c\in\ker T$
	\[
	\norm{L_{y_\theta^*}(v_c)}_{L^2(\Omega)}^2=\frac{a_\theta^2c_1^2+2c_2^2+3a_\theta^2c_3^2}{2R^2}\gtrsim|c|^2,
	\]
	with a constant independent of $\theta$. This leads to the contradiction and concludes the proof of \eqref{eq:compressed-cylinder-coercivity}.  
	
	Combining this estimate with \eqref{eq:local-manufactured-second-variation} yields $a_{\theta,y_\theta^*}(v,v)\geq\beta\norm{v}_{\theta,y_\theta^*}^2$ for any $v\in\X$, with $\beta>0$ independent of $\theta$.
	Consequently, this case falls within the local error estimate framework discussed in Section~\ref{sec:error}.     
	
	In Theorem \ref{thm:main-error}, with $\gamma=2$, under the mesh--thickness condition
	\[
	h\leq h_{\rm stab}(\theta),\qquad
	h\lesssim\theta,\qquad
	h^2\sqrt{\ell_h}\lesssim\theta,
	\]
	the local error estimate reads
	\[
	\norm{D_h^2(y_h-y_\theta^*)}_{L^2(\Omega)}
	\lesssim h.
	\]
	
	We take different thickness parameters and mesh refinement levels.
	On each mesh, we start from the Morley interpolant $I_hy_\theta^*$ and apply the original Newton's method \eqref{eq:num-newton-direction}. 
	The stopping tolerance for residual is $10^{-8}$, except for the case with $\theta=10^{-4}$, where we use $10^{-7}$.
	
	We report the broken $H^2$ errors $E_{2,h}$ and the state-dependent energy-norm errors $E_{\theta,y_\theta^*,h}$ in \Cref{tab:num-compressed-cylinder-theta-1em1,tab:num-compressed-cylinder-theta-1em2,tab:num-compressed-cylinder-theta-1em3,tab:num-compressed-cylinder-theta-1em4} for $\theta=10^{-1},10^{-2},10^{-3},10^{-4}$.
	In each case, we observe that, for sufficiently small $h$, the convergence rates of $E_{2,h}$ are roughly linear, consistent with the local error analysis in \Cref{thm:main-error}. Moreover, the decay rates of $E_{\theta,y_\theta^*,h}$ are also approximately linear for $\theta=10^{-1},10^{-2},10^{-3}$ on sufficiently fine meshes, whereas they are nearly quadratic for $\theta=10^{-4}$. However, we find that a very fine mesh is required for the method to converge in the case $\theta=10^{-4}$, and it is likely that the meshes are not resolved enough for the rates in \Cref{tab:num-compressed-cylinder-theta-1em4} to exhibit the correct asymptotic behavior yet.
	
	We also note that the largest mesh size for which the method attains the predicted convergence behavior decreases as $\theta$ decreases, as expected from the local error estimate theory. To further examine the mesh--thickness dependence, we test additional values of $\theta$ and report the broken $H^2$ convergence orders in \Cref{tab:num-compressed-cylinder-eoc}. The trend is consistent with the mesh--thickness condition in \Cref{thm:main-error}.

\begin{table}[htbp]
 \centering\small
 \caption{Compressed cylinder with $\theta=10^{-1}$. The method converges on all tested meshes. Both errors converge in a nearly linear rate. }
 \label{tab:num-compressed-cylinder-theta-1em1}
 \resizebox{\textwidth}{!}{%
 \begin{tabular}{rrrrrrrrr}
 \toprule
 {red} & {$h$} & {DOFs} & {$N_{\rm nl}$} & {$R_{\rm final}$}
 & \multicolumn{2}{c}{$E_{2,h}$}
 & \multicolumn{2}{c}{$E_{\theta,y_\theta^*,h}$} \\
 \cmidrule(lr){6-7}\cmidrule(lr){8-9}
 & & & & & {error} & {EOC} & {error} & {EOC} \\
 \midrule
 \num{2} & \num{0.35355} & \num{243} & \num{5} & \num{3.29e-14} & \num{3.6913} & \multicolumn{1}{c}{--} & \num{3.7538} & \multicolumn{1}{c}{--} \\
 \num{3} & \num{0.17678} & \num{867} & \num{4} & \num{4.79e-14} & \num{2.1422} & \num{0.7850} & \num{2.1852} & \num{0.7806} \\
 \num{4} & \num{0.088388} & \num{3267} & \num{3} & \num{5.09e-13} & \num{1.2103} & \num{0.8238} & \num{1.2189} & \num{0.8422} \\
 \num{5} & \num{0.044194} & \num{12675} & \num{3} & \num{1.25e-12} & \num{0.63223} & \num{0.9368} & \num{0.63363} & \num{0.9439} \\
 \num{6} & \num{0.022097} & \num{49923} & \num{2} & \num{4.61e-11} & \num{0.32039} & \num{0.9806} & \num{0.32059} & \num{0.9829} \\
 \num{7} & \num{0.011049} & \num{198147} & \num{2} & \num{7.99e-11} & \num{0.16079} & \num{0.9946} & \num{0.16082} & \num{0.9953} \\
 \num{8} & \num{0.0055243} & \num{789507} & \num{2} & \num{4.95e-10} & \num{0.080472} & \num{0.9986} & \num{0.080475} & \num{0.9988} \\
 \num{9} & \num{0.0027621} & \num{3151875} & \num{2} & \num{5.72e-09} & \num{0.040246} & \num{0.9997} & \num{0.040246} & \num{0.9997} \\
 \bottomrule
 \end{tabular}%
 }
\end{table}

\begin{table}[htbp]
 \centering\small
 \caption{Compressed cylinder with $\theta=10^{-2}$. The method converges on all tested meshes. $E_{2,h}$ exhibits a roughly linear convergence rate, whereas $E_{\theta,y_\theta^*,h}$ decays quadratically initially and then linearly on fine meshes.}
 \label{tab:num-compressed-cylinder-theta-1em2}
 \resizebox{\textwidth}{!}{%
 \begin{tabular}{rrrrrrrrr}
 \toprule
 {red} & {$h$} & {DOFs} & {$N_{\rm nl}$} & {$R_{\rm final}$}
 & \multicolumn{2}{c}{$E_{2,h}$}
 & \multicolumn{2}{c}{$E_{\theta,y_\theta^*,h}$} \\
 \cmidrule(lr){6-7}\cmidrule(lr){8-9}
 & & & & & {error} & {EOC} & {error} & {EOC} \\
 \midrule
 \num{2} & \num{0.35355} & \num{243} & \num{11} & \num{8.79e-12} & \num{8.4825} & \multicolumn{1}{c}{--} & \num{21.424} & \multicolumn{1}{c}{--} \\
 \num{3} & \num{0.17678} & \num{867} & \num{5} & \num{5.38e-10} & \num{4.2454} & \num{0.9986} & \num{5.127} & \num{2.0631} \\
 \num{4} & \num{0.088388} & \num{3267} & \num{4} & \num{4.10e-12} & \num{1.2619} & \num{1.7503} & \num{1.65} & \num{1.6356} \\
 \num{5} & \num{0.044194} & \num{12675} & \num{3} & \num{5.22e-12} & \num{0.61887} & \num{1.0279} & \num{0.6834} & \num{1.2717} \\
 \num{6} & \num{0.022097} & \num{49923} & \num{2} & \num{6.94e-10} & \num{0.32551} & \num{0.9269} & \num{0.33386} & \num{1.0335} \\
 \num{7} & \num{0.011049} & \num{198147} & \num{2} & \num{7.99e-11} & \num{0.16544} & \num{0.9764} & \num{0.16649} & \num{1.0038} \\
 \num{8} & \num{0.0055243} & \num{789507} & \num{2} & \num{9.81e-10} & \num{0.083094} & \num{0.9935} & \num{0.083229} & \num{1.0003} \\
 \num{9} & \num{0.0027621} & \num{3151875} & \num{2} & \num{4.13e-09} & \num{0.041605} & \num{0.9980} & \num{0.041622} & \num{0.9997} \\
 \bottomrule
 \end{tabular}%
 }
\end{table}

\begin{table}[htbp]
 \centering\small
 \caption{Compressed cylinder with $\theta=10^{-3}$. The method converges on all tested meshes. $E_{2,h}$ starts to exhibit the expected linear convergence rate at ${\rm red}=7$, and $E_{\theta,y_\theta^*,h}$ still decays super-linearly at the beginning and eventually linearly on fine meshes.}
 \label{tab:num-compressed-cylinder-theta-1em3}
 \resizebox{\textwidth}{!}{%
 \begin{tabular}{rrrrrrrrr}
 \toprule
 {red} & {$h$} & {DOFs} & {$N_{\rm nl}$} & {$R_{\rm final}$}
 & \multicolumn{2}{c}{$E_{2,h}$}
 & \multicolumn{2}{c}{$E_{\theta,y_\theta^*,h}$} \\
 \cmidrule(lr){6-7}\cmidrule(lr){8-9}
 & & & & & {error} & {EOC} & {error} & {EOC} \\
 \midrule
 \num{2} & \num{0.35355} & \num{243} & \num{25} & \num{4.07e-10} & \num{13.446} & \multicolumn{1}{c}{--} & \num{329.48} & \multicolumn{1}{c}{--} \\
 \num{3} & \num{0.17678} & \num{867} & \num{40} & \num{4.05e-10} & \num{16.559} & \num{-0.3004} & \num{174.03} & \num{0.9208} \\
 \num{4} & \num{0.088388} & \num{3267} & \num{14} & \num{4.18e-10} & \num{8.9075} & \num{0.8945} & \num{28.314} & \num{2.6198} \\
 \num{5} & \num{0.044194} & \num{12675} & \num{5} & \num{4.04e-10} & \num{1.1535} & \num{2.9490} & \num{2.9907} & \num{3.2429} \\
 \num{6} & \num{0.022097} & \num{49923} & \num{3} & \num{6.94e-10} & \num{0.30892} & \num{1.9008} & \num{0.77858} & \num{1.9416} \\
 \num{7} & \num{0.011049} & \num{198147} & \num{3} & \num{4.17e-10} & \num{0.15921} & \num{0.9563} & \num{0.24021} & \num{1.6965} \\
 \num{8} & \num{0.0055243} & \num{789507} & \num{2} & \num{9.54e-10} & \num{0.082232} & \num{0.9532} & \num{0.093765} & \num{1.3572} \\
 \num{9} & \num{0.0027621} & \num{3151875} & \num{2} & \num{5.38e-09} & \num{0.041502} & \num{0.9865} & \num{0.043005} & \num{1.1245} \\
 \bottomrule
 \end{tabular}%
 }
\end{table}

\begin{table}[htbp]
 \centering\small
 \caption{
 Compressed cylinder with $\theta=10^{-4}$. The dashes indicate that the method does not converge for $\mathrm{red}=3,\ldots,6$. On sufficiently fine meshes, $E_{2,h}$ exhibits a roughly linear convergence rate, whereas $E_{\theta,y_\theta^*,h}$ decays quadratically.
 }
 \label{tab:num-compressed-cylinder-theta-1em4}
 \resizebox{\textwidth}{!}{%
 \begin{tabular}{rrrrrrrrr}
 \toprule
 {red} & {$h$} & {DOFs} & {$N_{\rm nl}$} & {$R_{\rm final}$}
 & \multicolumn{2}{c}{$E_{2,h}$}
 & \multicolumn{2}{c}{$E_{\theta,y_\theta^*,h}$} \\
 \cmidrule(lr){6-7}\cmidrule(lr){8-9}
 & & & & & {error} & {EOC} & {error} & {EOC} \\
 \midrule
 \num{2} & \num{0.35355} & \num{243} & \num{34} & \num{6.76e-08} & \num{15.03} & \multicolumn{1}{c}{--} & \num{2850} & \multicolumn{1}{c}{--} \\
 \num{3} & \num{0.17678} & \num{867} & \num{100} & \num{1.47e+05} & \multicolumn{1}{c}{--} & \multicolumn{1}{c}{--} & \multicolumn{1}{c}{--} & \multicolumn{1}{c}{--} \\
 \num{4} & \num{0.088388} & \num{3267} & \num{100} & \num{6.80e+06} & \multicolumn{1}{c}{--} & \multicolumn{1}{c}{--} & \multicolumn{1}{c}{--} & \multicolumn{1}{c}{--} \\
 \num{5} & \num{0.044194} & \num{12675} & \num{100} & \num{6.45e+08} & \multicolumn{1}{c}{--} & \multicolumn{1}{c}{--} & \multicolumn{1}{c}{--} & \multicolumn{1}{c}{--} \\
 \num{6} & \num{0.022097} & \num{49923} & \num{100} & \num{7.39e+12} & \multicolumn{1}{c}{--} & \multicolumn{1}{c}{--} & \multicolumn{1}{c}{--} & \multicolumn{1}{c}{--} \\
 \num{7} & \num{0.011049} & \num{198147} & \num{4} & \num{4.64e-08} & \num{0.20716} & \multicolumn{1}{c}{--} & \num{1.8027} & \multicolumn{1}{c}{--} \\
 \num{8} & \num{0.0055243} & \num{789507} & \num{3} & \num{4.15e-08} & \num{0.077044} & \num{1.4270} & \num{0.45531} & \num{1.9852} \\
 \num{9} & \num{0.0027621} & \num{3151875} & \num{2} & \num{4.46e-08} & \num{0.040447} & \num{0.9297} & \num{0.11932} & \num{1.9320} \\
 \bottomrule
 \end{tabular}%
 }
\end{table}

	\begin{table}[htbp]
		\centering
		\small
		\caption{Compressed cylinder for different values of $\theta$. The EOCs for the broken $H^2$ error are reported. Dashes indicate that Newton's method fails to converge on at least one of the two successive meshes. The observed trend is consistent with the theoretical predictions.} 
		\label{tab:num-compressed-cylinder-eoc}
		\resizebox{\textwidth}{!}{%
			\begin{tabular}{rrrrrrrr}
				\toprule
				& {$j=3$}
				& {$j=4$}
				& {$j=5$}
				& {$j=6$}
				& {$j=7$}
				& {$j=8$}
				& {$j=9$} \\
				{$\theta$}
				& {$h_j=0.1768$}
				& {$h_j=0.0884$}
				& {$h_j=0.0442$}
				& {$h_j=0.0221$}
				& {$h_j=0.0110$}
				& {$h_j=0.0055$}
				& {$h_j=0.0028$} \\
				\midrule
				0.1
				& 0.78 & 0.82 & 0.94 & 0.98 & 0.99 & 1.0 & 1.0 \\
				0.01
				& 1.0 & 1.8 & 1.0 & 0.93 & 0.98 & 0.99 & 1.0 \\
				0.005
				& 0.55 & 2.1 & 1.5 & 0.93 & 0.96 & 0.99 & 1.0 \\
				0.0025
				& 0.093 & 1.8 & 2.3 & 1.1 & 0.93 & 0.98 & 0.99 \\
				0.001
				& $-0.30$ & 0.89 & 2.9 & 1.9 & 0.96 & 0.95 & 0.99 \\
				0.00075
				& $-0.39$ & 0.64 & 2.8 & 2.3 & 1.0 & 0.94 & 0.98 \\
				0.0005
				& -- & -- & 2.5 & 3.0 & 1.2 & 0.93 & 0.97 \\
				0.00025
				& $-0.65$ & -- & -- & -- & 2.0 & 0.96 & 0.95 \\
				0.0001
				& -- & -- & -- & -- & -- & 1.4 & 0.93 \\
				\bottomrule
			\end{tabular}%
		}
	\end{table}

	\subsection{Benchmark example: metric with prescribed curvature}
	\label{subsec:num-constantK}
	Programming a target metric into a thin sheet through nonuniform swelling or growth provides a mechanism for controlling its spontaneous deformation \cite{KleinEfratiSharon2007,NojoomiArslanLeeYum2018}.
	Disks with constant positive or negative Gaussian curvature have attracted particular interest because of their simple geometry but rich deformation patterns \cite{KleinVenkataramaniSharon2011,GemmerVenkataramani2013}. In this section we explore computationally these disks through the stretching-bending blended model \eqref{eq:continuous-minimization} and the proposed numerical method.
	
	We take $\Omega$ to be a unit disk centered at origin, define $r:=(x_1^2+x_2^2)^{1/2}$, and prescribe a metric
	\begin{equation}
		g(x):=\frac1{(1+Kr^2/4)^2}I_2,
		\qquad K\in\{1,-1\}.
		\label{eq:num-constantK-metric}
	\end{equation}
	This metric has constant Gaussian curvature $K$ on $\Omega$. 
	We also take a vanishing external load $f=0$ and consider free boundary conditions in this case, i.e. $\Gamma_D=\emptyset$.
	
	In our numerical computations, we take triangulations on a polygonal computational domain approximating $\Omega$. 
	When $\Gamma_D=\emptyset$, rigid motions belong to the kernel of problem \eqref{eq:continuous-minimization}. To pin down the six degrees of freedom associated with rigid motions, we choose three points $P_0=(0,0)$, $P_1=(1,0)$, and $P_2=(0,1)$ that are mesh vertices at every refinement level, and impose
	\begin{equation*}
		y_h(P_0)=0,\qquad
		y_{h,2}(P_1)=y_{h,3}(P_1)=0,\qquad y_{h,3}(P_2)=0.
		\label{eq:gauge-conditions}
	\end{equation*}
	These six scalar constraints fix the rigid motions and eliminate the nontrivial kernel. 
	
	Since no exact solution is known for this example, we need to construct suitable initial guesses (by trial and error) and use Newton's method with line search as described in Section~\ref{subsec:num-implementation}.
	Moreover, recall that the modified Newton method described in Section~\ref{subsec:num-implementation} requires a matrix $M_R$, which in this example with free boundary conditions takes the form
	\[
	(M_R)_{ij}:=\ip{D_h^2\Phi_j}{D_h^2\Phi_i}+\ip{\Phi_j}{\Phi_i},
	\]
	where the additional $L^2$ term ensures positive definiteness and fixes the kernel.
	
	When $K=1$, we consider the following initial state for the Newton's iterations (with line search): 
	\begin{equation*}
		y_0^+(x_1,x_2)
		=
		\frac{1}{1+r^2/4}
		\begin{pmatrix}
			x_1\\
			x_2\\
			1-r^2/4
		\end{pmatrix},
		\label{eq:num-positive-initial}
	\end{equation*}
	which is an isometric immersion of $g$ in \eqref{eq:num-constantK-metric}, i.e., $(\nabla y_0^+)^T\nabla y_0^+=g$.   
	This parametrizes a surface lying on the unit sphere. 
	
	When $K=-1$, we employ a parameter continuation strategy to generate a proper initialization for the Newton's method. We change gradually the Gaussian curvature associated with the prescribed metric from $-0.1$ to $-1$. At $s=0.1$, we conduct a Newton's method with line search to approximate a minimizer of \eqref{eq:continuous-minimization} with $g_{-s}(x)=\left(1-\frac{s r^2}{4}\right)^{-2}I_2$ in place of $g$. The initial state is taken to be Morley interpolation of  
	\begin{equation*}
		y_s^{(0)}(x_1,x_2)
		=\begin{pmatrix}
			x_1+u_1\\
			x_2+u_2\\
			w
		\end{pmatrix},
		\qquad
		w=\frac{\sqrt{s}}{2}
		\left( x_1^2-x_2^2\right),
		\label{eq:num-negative-disk-seed}
	\end{equation*}
	with in-plane displacements $u_1=s\left(-\frac{x_1^3}{12}+\frac{x_1x_2^2}{4}\right)$, $u_2=s\left(\frac{x_1^2x_2}{4}-\frac{x_2^3}{12}\right)$.
	We observe that $(\nabla y_s^{(0)})^T\nabla y_s^{(0)}=g_{-s}+\mathcal{O}(s^2)$.
	We set $s_0=0.1$, $\Delta s=0.1$ and $s_{j+1}=s_j+\Delta s$. The output of Newton's iterations at $s=s_j$ is taken as the initialization of Newton solve at $s=s_{j+1}$. We keep the mesh, thickness, and material parameters fixed and repeat this process until $s=1$. The final output is the computed solution when $g$ is as in \eqref{eq:num-constantK-metric} with $K=-1$.     
	
\begin{figure}[htbp]
		\centering
		\begin{subfigure}[t]{0.48\linewidth}\centering
    \includegraphics[width=\linewidth]{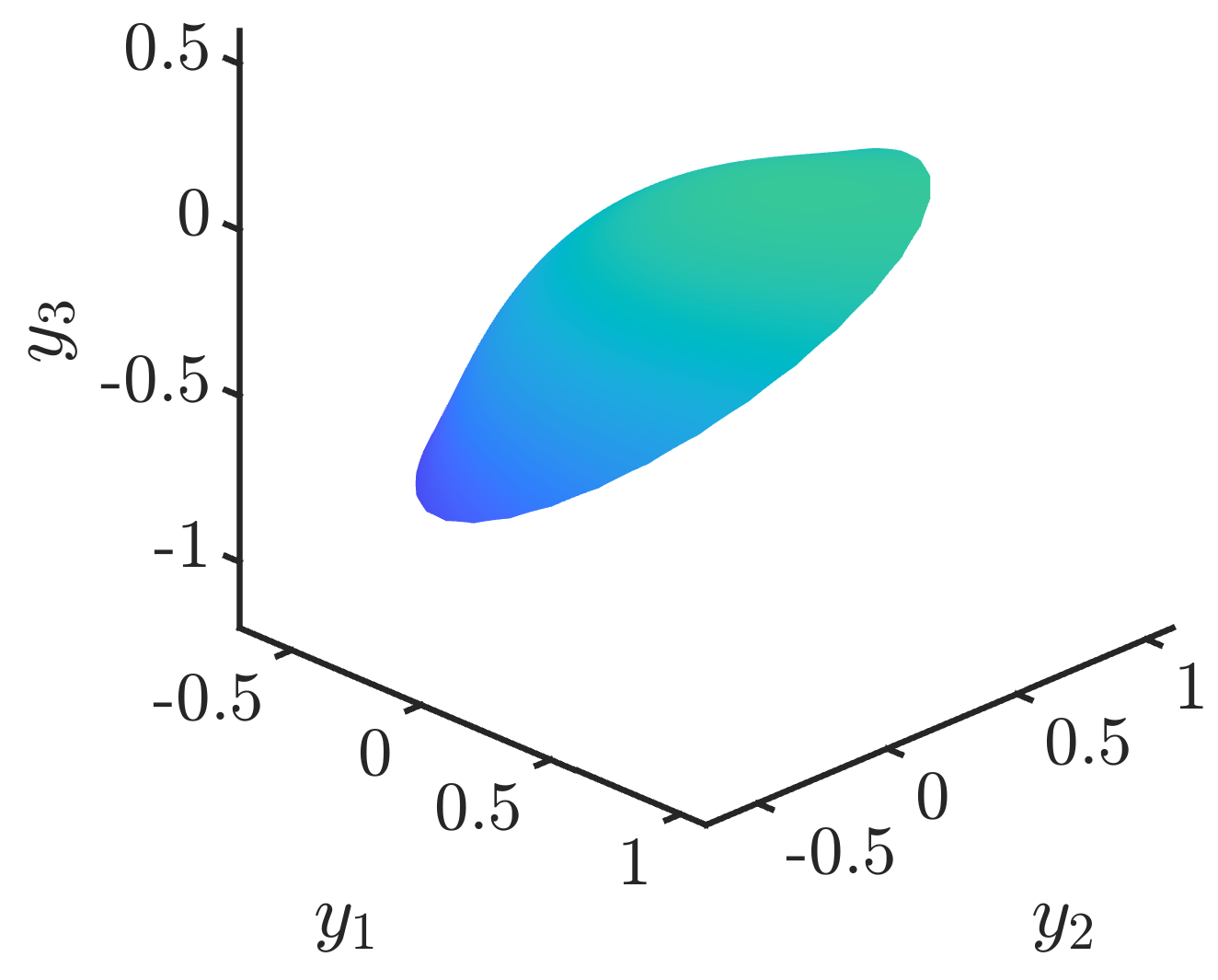}%
    \caption{Computed deformation}\label{fig:constantK-plus-shape}
\end{subfigure}\hfill
\begin{subfigure}[t]{0.48\linewidth}\centering
    \includegraphics[width=\linewidth]{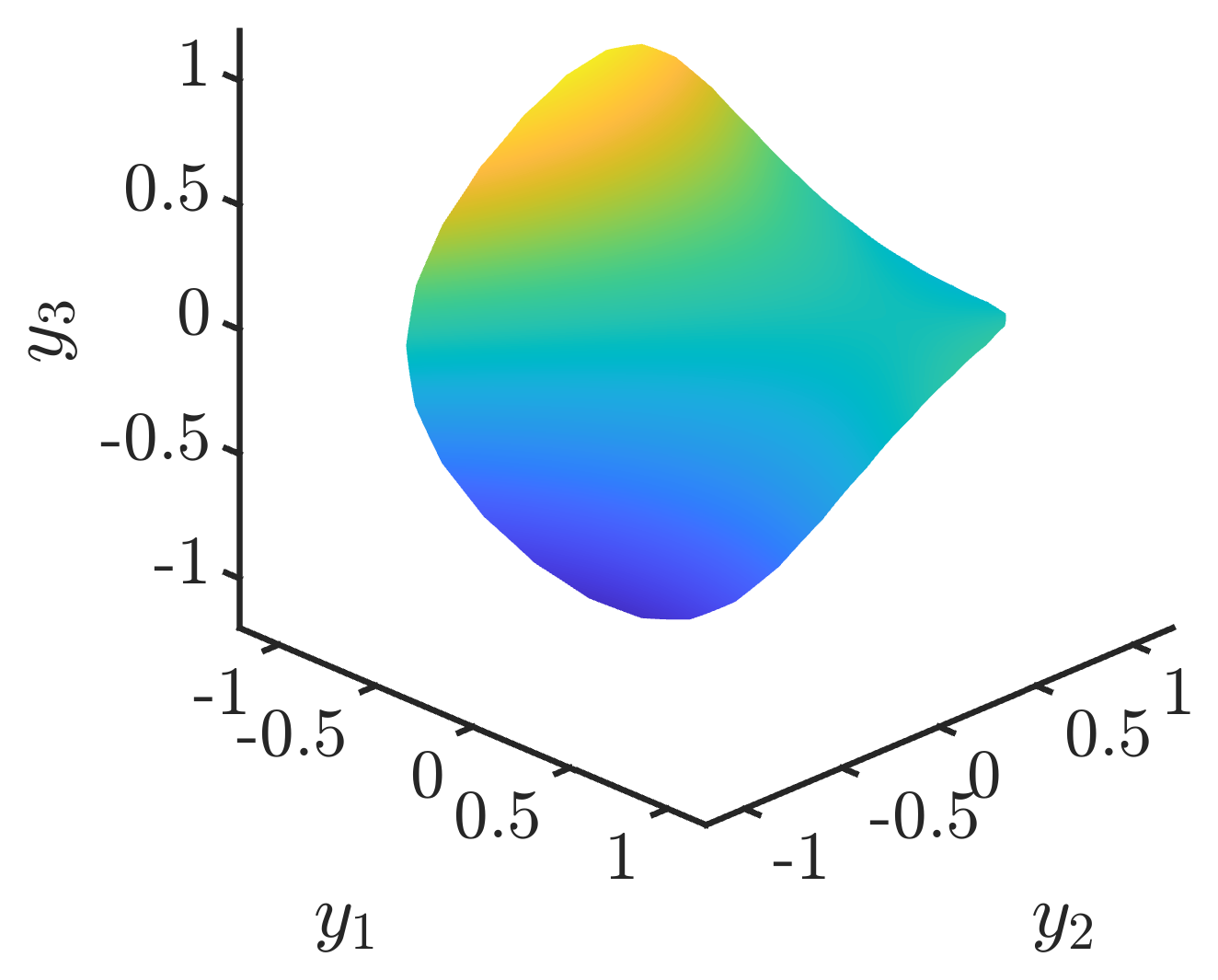}%
    \caption{Computed deformation}\label{fig:constantK-minus-shape}
\end{subfigure}
		\caption{Free disks with prescribed curvature: computed stationary shapes for $K=1$ (left) and $K=-1$ (right) at ${\rm red}=7$.}
		\label{fig:constantK-plus}
	\end{figure}

	We first examine the results for both positive and negative constant Gaussian curvature cases with $\lambda=\mu=6$ and $\theta=0.1$. The computed equilibrium shapes are shown in Figure~\ref{fig:constantK-plus}. We report the errors and convergence rates in Table~\ref{tab:num-disk-results}, where the errors are computed with reference solutions on a fine mesh of level ${\rm red}=7$. The positive-curvature case shows nearly first-order convergence, whereas the negative-curvature case exhibits reduced rates. This may be due to insufficient mesh resolution, or the stability of the selected solution branch with a norm different from Assumption \ref{ass:continuous-stability}, or errors arising from the polygonal approximation of the disk under free boundary conditions, which is related to the seminal Babu\v{s}ka paradox \cite{BabuskaPitkaranta1990,BartelsTscherner2025}.
	
\begin{figure}[htbp]
		\centering
		\includegraphics[width=\linewidth]
{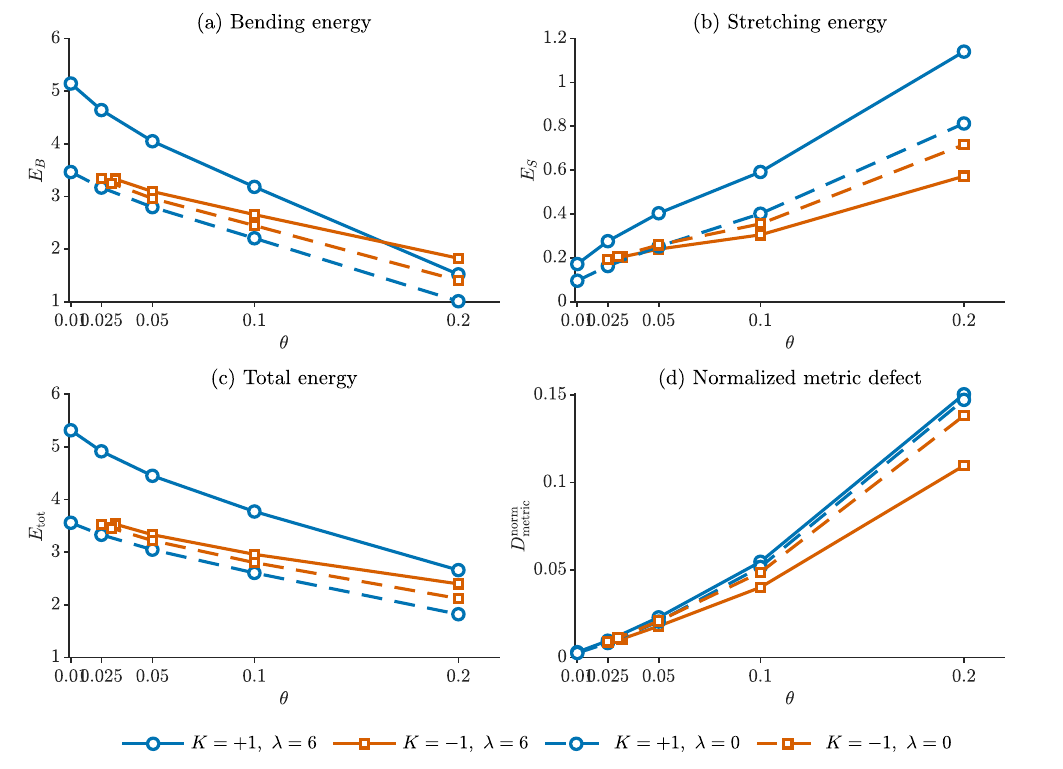}
		\caption{Energy and metric defect versus thickness $\theta$ for the free disks	(mesh at level ${\rm red}=4$, $\mu=6$).
			The four plots compare the case when $K=\pm1$ and $\lambda\in\{0,6\}$.  
			The normalized metric defect is defined as $
			D_{g,h}:=
			\norm{
				g^{-1/2}
				\Bigl(
				\bigl[\nabla(\Rh^D y_h)\bigr]^\top
				\nabla(\Rh^D y_h)-g
				\Bigr)
				g^{-1/2}
			}_{L^2(\Omega)}.$
			The stretching energy refers to the weighted contribution $\theta^{-2}E_h^S$ in $\mathcal E_{\theta,h}$.}
		\label{fig:constantK-theta-energy-defect}
	\end{figure}

	We then investigate the influence of thickness parameter $\theta$ and material constant $\lambda/\mu$ on the computed energies. 
	We fix the mesh at ${\rm red}=4$, set $\mu=6$, and vary $\theta$ and $\lambda\in\{0,6\}$.
	We plot the energy change versus $\theta$ in Figure ~\ref{fig:constantK-theta-energy-defect}, and we observe that the bending energy increases while the weighted stretching energy and metric defect reduce as $\theta$ decreases.   
	Moreover, an increase of $\lambda$ raises the total energy for both cases, but the effect is much stronger when $K=1$.
	
	\begin{table}[htbp]
		\centering\small
		\caption{Metric with constant positive/negative curvatures. Errors converge almost linearly when $K=1$ and at a reduced rate when $K=-1$.}
		\label{tab:num-disk-results}
		\begin{tabular}{lrrrrrrrrr}
\toprule
Case & {red} & {$h$} & {DOFs} & {$N_{\rm nl}$} & {$R_{\rm final}$}
 & \multicolumn{2}{c}{$E_{2,h}^{\rm ref}$}
 & \multicolumn{2}{c}{$E_{\theta,y_{\rm ref},h}^{\rm ref}$} \\
\cmidrule(lr){7-8}\cmidrule(lr){9-10}
 & & & & & & {error} & {EOC} & {error} & {EOC} \\
\midrule
positive & \num{2} & \num{0.25} & \num{3459} & \num{5} & \num{2.42e-12} & \num{0.42476} & \multicolumn{1}{c}{--} & \num{0.43341} & \multicolumn{1}{c}{--} \\
positive & \num{3} & \num{0.125} & \num{13059} & \num{3} & \num{1.71e-11} & \num{0.22452} & \num{0.9198} & \num{0.22941} & \num{0.9178} \\
positive & \num{4} & \num{0.0625} & \num{50691} & \num{3} & \num{1.32e-10} & \num{0.12604} & \num{0.8329} & \num{0.12746} & \num{0.8478} \\
positive & \num{5} & \num{0.03125} & \num{199683} & \num{2} & \num{2.08e-09} & \num{0.066171} & \num{0.9297} & \num{0.066373} & \num{0.9414} \\
\addlinespace
negative & \num{2} & \num{0.25} & \num{3459} & \num{12} & \num{9.09e-09} & \num{0.5517} & \multicolumn{1}{c}{--} & \num{0.57397} & \multicolumn{1}{c}{--} \\
negative & \num{3} & \num{0.125} & \num{13059} & \num{5} & \num{1.16e-09} & \num{0.24541} & \num{1.1687} & \num{0.25751} & \num{1.1563} \\
negative & \num{4} & \num{0.0625} & \num{50691} & \num{3} & \num{1.02e-10} & \num{0.18353} & \num{0.4192} & \num{0.18936} & \num{0.4435} \\
negative & \num{5} & \num{0.03125} & \num{199683} & \num{4} & \num{3.10e-10} & \num{0.11998} & \num{0.6132} & \num{0.12122} & \num{0.6435} \\
\bottomrule
\end{tabular}
	\end{table}
	
	\section{Conclusion}
	\label{sec:conclusion}
	We have developed and analyzed a quadratic Morley finite element method for the preasymptotic stretching-bending energy of prestrained plates.
	The factor $\theta^{-2}$ amplifies errors in the nonlinear metric, while the stretching energy is strongly non-convex, and these two features together constitute the main challenge for the numerical analysis.
	Using an $H^1$-conforming reconstruction in the stretching and load terms allows us to exploit the structure of the continuous Euler-Lagrange equation and obtain a first-order consistency estimate with a constant independent of $\theta$.
	
	For an $H^3$-regular local minimizer $y$ satisfying \eqref{eq:metric-defect-scale} and coercivity in a state-dependent energy norm, we establish a local well-posedness theory of discrete solutions near $\Ih y$ under mesh conditions \eqref{eq:main-smallness} and prove first order convergence rate in broken $H^2$ error with the fixed thickness $\theta$. 
	Beyond the local framework, we find that when the material compression is small, as in \eqref{eq:continuous-small-compression}, an exact energy expansion yields the global error estimate
	\[
	\norm{D_h^2(y_h-y)}_{L^2}
	+\theta^{-1}\norm{\G(\Rhd y_h)-\G(y)}_{L^2}
	\lesssim h+\frac{h^2}{\theta},
	\]
	for every global discrete minimizer $y_h$, without any mesh--thickness restriction.
	We verify the numerical analysis results presented above and demonstrate the capabilities of our method through three benchmark numerical examples. In practice, the condition on the mesh is mild, and the computation remains affordable even for the extremely small thickness $\theta=10^{-4}$.
	
	Potential future directions for this problem include: (i) devising methods and analysis tools to further relax the restriction on $h$ in terms of $\theta$; (ii) analyzing the case of free boundary conditions on domains with curved boundaries, i.e., the Babu\v{s}ka paradox for this problem; and (iii) designing a method that achieves arbitrarily high-order convergence rates in $h$.  
	
	\subsection*{Acknowledgment}
	This work was partially supported by the NSFC Grant No.12401512 and NSFC Grant No.W2612012. 
	
	Artificial intelligence tools (ChatGPT) were used primarily for literature searching, the construction of examples and coding. 
	We have independently reviewed and validated all mathematical content, numerical results, and text, and take full responsibility for the accuracy and integrity of the work.

	\bibliographystyle{plainnat}
	\bibliography{references}

@article{KleinEfratiSharon2007,
	author  = {Klein, Yael and Efrati, Efi and Sharon, Eran},
	title   = {Shaping of Elastic Sheets by Prescription of Non-Euclidean Metrics},
	journal = {Science},
	year    = {2007},
	volume  = {315},
	number  = {5815},
	pages   = {1116--1120},
	doi     = {10.1126/science.1135994}
}

@article{AharoniXiaZhangKamienYang2018,
	author  = {Aharoni, Hillel and Xia, Yu and Zhang, Xinyue and
	Kamien, Randall D. and Yang, Shu},
	title   = {Universal Inverse Design of Surfaces with Thin Nematic Elastomer Sheets},
	journal = {Proceedings of the National Academy of Sciences},
	year    = {2018},
	volume  = {115},
	number  = {28},
	pages   = {7206--7211},
	doi     = {10.1073/pnas.1804702115}
}

@book{Berger1977,
	author    = {Berger, Melvyn S.},
	title     = {Nonlinearity and Functional Analysis},
	publisher = {Academic Press},
	address   = {New York},
	year      = {1977}
}

@article{BhattacharyaLewickaSchaeffner2016,
	author    = {Bhattacharya, Kaushik and Lewicka, Marta and Sch{\"a}ffner, Mathias},
	title     = {Plates with incompatible prestrain},
	journal   = {Archive for Rational Mechanics and Analysis},
	volume    = {221},
	number    = {1},
	pages     = {143--181},
	year      = {2016},
	doi       = {10.1007/s00205-015-0958-7}
}

@article{BonitoGuignardMorvant2024,
	author    = {Bonito, Andrea and Guignard, Diane and Morvant, Angelique},
	title     = {Finite element methods for the stretching and bending of thin structures with folding},
	journal   = {Numerische Mathematik},
	volume    = {156},
	number    = {6},
	pages     = {2031--2068},
	year      = {2024},
	doi       = {10.1007/s00211-024-01442-7}
}

@article{BonitoGuignardNochettoYang2022,
	author    = {Bonito, Andrea and Guignard, Diane and Nochetto, Ricardo H. and Yang, Shuo},
	title     = {{LDG} approximation of large deformations of prestrained plates},
	journal   = {Journal of Computational Physics},
	volume    = {448},
	pages     = {110719},
	year      = {2022},
	doi       = {10.1016/j.jcp.2021.110719}
}

@article{BonitoGuignardNochettoYang2023,
	author    = {Bonito, Andrea and Guignard, Diane and Nochetto, Ricardo H. and Yang, Shuo},
	title     = {Numerical analysis of the {LDG} method for large deformations of prestrained plates},
	journal   = {IMA Journal of Numerical Analysis},
	volume    = {43},
	number    = {2},
	pages     = {627--662},
	year      = {2023},
	doi       = {10.1093/imanum/drab103}
}

@article{BrennerSungZhangZhang2013,
	author    = {Brenner, Susanne C. and Sung, Li-yeng and Zhang, Hongchao and Zhang, Yi},
	title     = {A {Morley} finite element method for the displacement obstacle problem of clamped {Kirchhoff} plates},
	journal   = {Journal of Computational and Applied Mathematics},
	volume    = {254},
	pages     = {31--42},
	year      = {2013},
	doi       = {10.1016/j.cam.2013.02.028}
}

@article{Brezzi1978,
	author    = {Brezzi, Franco},
	title     = {Finite Element Approximations of the von {K{\'a}rm{\'a}n} Equations},
	journal   = {RAIRO. Analyse Num{\'e}rique},
	volume    = {12},
	number    = {4},
	pages     = {303--312},
	year      = {1978},
	doi       = {10.1051/m2an/1978120403031}
}

@article{BrezziRappazRaviart1980,
	author    = {Brezzi, Franco and Rappaz, Jacques and Raviart, Pierre-Arnaud},
	title     = {Finite dimensional approximation of nonlinear problems. {Part I}: Branches of nonsingular solutions},
	journal   = {Numerische Mathematik},
	volume    = {36},
	pages     = {1--25},
	year      = {1980},
	doi       = {10.1007/BF01395985}
}

@article{CarstensenGaddamNatarajPaniShylaja2021,
	author    = {Carstensen, Carsten and Gaddam, Sharat and Nataraj, Neela and Pani, Amiya K. and Shylaja, Devika},
	title     = {{Morley} finite element method for the von {K{\'a}rm{\'a}n} obstacle problem},
	journal   = {ESAIM: Mathematical Modelling and Numerical Analysis},
	volume    = {55},
	number    = {5},
	pages     = {1873--1894},
	year      = {2021},
	doi       = {10.1051/m2an/2021042}
}

@article{CarstensenGallistlNataraj2015,
	author    = {Carstensen, Carsten and Gallistl, Dietmar and Nataraj, Neela},
	title     = {Comparison results of nonstandard {$P_2$} finite element methods for the biharmonic problem},
	journal   = {ESAIM: Mathematical Modelling and Numerical Analysis},
	volume    = {49},
	number    = {4},
	pages     = {977--990},
	year      = {2015},
	doi       = {10.1051/m2an/2014062}
}

@article{CarstensenDolzmann2004,
  author  = {Carstensen, Carsten and Dolzmann, Georg},
  title   = {An a priori error estimate for finite element discretizations
             in nonlinear elasticity for polyconvex materials under small loads},
  journal = {Numerische Mathematik},
  volume  = {97},
  number  = {1},
  pages   = {67--80},
  year    = {2004},
  doi     = {10.1007/s00211-003-0481-x}
}

@article{CarstensenDolzmann2015,
  author  = {Carstensen, Carsten and Dolzmann, Georg},
  title   = {Convergence of adaptive finite element methods for a
             nonconvex double-well minimization problem},
  journal = {Mathematics of Computation},
  volume  = {84},
  number  = {295},
  pages   = {2111--2135},
  year    = {2015},
  doi     = {10.1090/S0025-5718-2015-02947-0}
}

@article{CarstensenMallikNataraj2021,
	author    = {Carstensen, Carsten and Mallik, Gouranga and Nataraj, Neela},
	title     = {Nonconforming finite element discretization for semilinear problems with trilinear nonlinearity},
	journal   = {IMA Journal of Numerical Analysis},
	volume    = {41},
	number    = {1},
	pages     = {164--205},
	year      = {2021},
	doi       = {10.1093/imanum/drz071}
}

@article{FrieseckeJamesMuller2002,
	author    = {Friesecke, Gero and James, Richard D. and M{\"u}ller, Stefan},
	title     = {A theorem on geometric rigidity and the derivation of nonlinear plate theory from three-dimensional elasticity},
	journal   = {Communications on Pure and Applied Mathematics},
	volume    = {55},
	number    = {11},
	pages     = {1461--1506},
	year      = {2002},
	doi       = {10.1002/cpa.10048}
}

@article{FrieseckeJamesMuller2006,
	author    = {Friesecke, Gero and James, Richard D. and M{\"u}ller, Stefan},
	title     = {A hierarchy of plate models derived from nonlinear elasticity by {$\Gamma$}-convergence},
	journal   = {Archive for Rational Mechanics and Analysis},
	volume    = {180},
	number    = {2},
	pages     = {183--236},
	year      = {2006},
	doi       = {10.1007/s00205-005-0400-7}
}

@article{Gallistl2015,
	author    = {Gallistl, Dietmar},
	title     = {{Morley} finite element method for the eigenvalues of the biharmonic operator},
	journal   = {IMA Journal of Numerical Analysis},
	volume    = {35},
	number    = {4},
	pages     = {1779--1811},
	year      = {2015},
	doi       = {10.1093/imanum/dru054}
}

@article{KarakashianPascal2003,
	author    = {Karakashian, Ohannes A. and Pascal, Fr{\'e}d{\'e}ric},
	title     = {A posteriori error estimates for a discontinuous {Galerkin} approximation of second-order elliptic problems},
	journal   = {SIAM Journal on Numerical Analysis},
	volume    = {41},
	number    = {6},
	pages     = {2374--2399},
	year      = {2003},
	doi       = {10.1137/S0036142902405217}
}

@article{MallikNataraj2016,
	author    = {Mallik, Gouranga and Nataraj, Neela},
	title     = {A nonconforming finite element approximation for the von {K{\'a}rm{\'a}n} equations},
	journal   = {ESAIM: Mathematical Modelling and Numerical Analysis},
	volume    = {50},
	number    = {2},
	pages     = {433--454},
	year      = {2016},
	doi       = {10.1051/m2an/2015052}
}

@article{KleinVenkataramaniSharon2011,
	author  = {Klein, Yael and Venkataramani, Shankar C. and
	Sharon, Eran},
	title   = {Experimental Study of Shape Transitions and Energy
	Scaling in Thin Non-Euclidean Plates},
	journal = {Physical Review Letters},
	volume  = {106},
	number  = {11},
	pages   = {118303},
	year    = {2011},
	doi     = {10.1103/PhysRevLett.106.118303}
}

@article{NojoomiArslanLeeYum2018,
	author  = {Nojoomi, Amirali and Arslan, Hakan and
	Lee, Kwan and Yum, Kyungsuk},
	title   = {Bioinspired 3D Structures with Programmable
	Morphologies and Motions},
	journal = {Nature Communications},
	volume  = {9},
	pages   = {3705},
	year    = {2018},
	doi     = {10.1038/s41467-018-05569-8}
}

@article{GemmerVenkataramani2013,
	author  = {Gemmer, John and Venkataramani, Shankar C.},
	title   = {Shape Transitions in Hyperbolic Non-Euclidean Plates},
	journal = {Soft Matter},
	volume  = {9},
	number  = {34},
	pages   = {8151--8161},
	year    = {2013},
	doi     = {10.1039/C3SM50479D}
}

@article{RodriguezHogerMcCulloch1994,
	author  = {Rodriguez, Edward K. and Hoger, Anne and McCulloch, Andrew D.},
	title   = {Stress-dependent finite growth in soft elastic tissues},
	journal = {Journal of Biomechanics},
	year    = {1994},
	volume  = {27},
	number  = {4},
	pages   = {455--467},
	doi     = {10.1016/0021-9290(94)90021-3}
}

@article{Bartels2013,
	author  = {Bartels, S{\"o}ren},
	title   = {Approximation of Large Bending Isometries with Discrete Kirchhoff Triangles},
	journal = {SIAM Journal on Numerical Analysis},
	year    = {2013},
	volume  = {51},
	number  = {1},
	pages   = {516--525},
	doi     = {10.1137/110855405}
}

@article{LiMing2023,
	author  = {Li, Xiang and Ming, Pingbing},
	title   = {Specht Triangle Approximation of Large Bending Isometries},
	journal = {Annals of Applied Mathematics},
	year    = {2023},
	volume  = {39},
	number  = {4},
	pages   = {544--569},
	doi     = {10.4208/aam.OA-2023-0020}
}

@article{ArnoldBrezzi1997,
	author  = {Arnold, Douglas N. and Brezzi, Franco},
	title   = {Locking-Free Finite Element Methods for Shells},
	journal = {Mathematics of Computation},
	year    = {1997},
	volume  = {66},
	number  = {217},
	pages   = {1--14},
	doi     = {10.1090/S0025-5718-97-00785-0}
}

@article{NilssenTaiWinther2001,
	author  = {Nilssen, Trygve K. and Tai, Xue-Cheng and Winther, Ragnar},
	title   = {A Robust Nonconforming {$H^2$}-Element},
	journal = {Mathematics of Computation},
	year    = {2001},
	volume  = {70},
	number  = {234},
	pages   = {489--505},
	doi     = {10.1090/S0025-5718-00-01230-8}
}

@article{Duffy1982,
	author  = {Duffy, Michael G.},
	title   = {Quadrature Over a Pyramid or Cube of Integrands with a Singularity at a Vertex},
	journal = {SIAM Journal on Numerical Analysis},
	year    = {1982},
	volume  = {19},
	number  = {6},
	pages   = {1260--1262},
	doi     = {10.1137/0719090}
}

@article{MarderSharonSmithRoman2003,
	author  = {Marder, M. and Sharon, E. and Smith, S. and Roman, B.},
	title   = {Theory of edges of leaves},
	journal = {Europhysics Letters},
	volume  = {62},
	number  = {4},
	pages   = {498--504},
	year    = {2003},
	doi     = {10.1209/epl/i2003-00334-5}
}

@article{WangXuHu2006,
	author  = {Wang, Ming and Xu, Jin-Chao and Hu, Yu-Cheng},
	title   = {Modified Morley Element Method for a Fourth
	Order Elliptic Singular Perturbation Problem},
	journal = {Journal of Computational Mathematics},
	volume  = {24},
	number  = {2},
	pages   = {113--120},
	year    = {2006},
	doi     = {10.4208/jcm.v24.n2.p113}
}

@article{BabuskaPitkaranta1990,
	author  = {Babuška, Ivo and Pitkäranta, Juhani},
	title   = {The Plate Paradox for Hard and Soft Simple Support},
	journal = {SIAM Journal on Mathematical Analysis},
	volume  = {21},
	number  = {3},
	pages   = {551--576},
	year    = {1990},
	doi     = {10.1137/0521030}
}

@article{BartelsTscherner2025,
	author  = {Bartels, Sören and Tscherner, Philipp},
	title   = {Necessary and Sufficient Conditions for Avoiding
	Babuška's Paradox on Simplicial Meshes},
	journal = {IMA Journal of Numerical Analysis},
	volume  = {45},
	number  = {3},
	pages   = {1300--1319},
	year    = {2025},
	doi     = {10.1093/imanum/drae050}
}

@article{BrennerNeilanReiserSung2017,
	author  = {Brenner, Susanne C. and Neilan, Michael and
	Reiser, Armin and Sung, Li-Yeng},
	title   = {A {$C^0$} Interior Penalty Method for a
	von K{\'a}rm{\'a}n Plate},
	journal = {Numerische Mathematik},
	volume  = {135},
	number  = {3},
	pages   = {803--832},
	year    = {2017},
	doi     = {10.1007/s00211-016-0817-y}
}

@article{bonito2024gamma,
  title={Gamma-convergent LDG method for large bending deformations of bilayer plates},
  author={Bonito, Andrea and Nochetto, Ricardo H and Yang, Shuo},
  journal={IMA Journal of Numerical Analysis},
  volume={44},
  number={6},
  pages={3187--3233},
  year={2024},
  publisher={Oxford University Press}
}

@article{bonito2021dg,
  title={DG approach to large bending plate deformations with isometry constraint},
  author={Bonito, Andrea and Nochetto, Ricardo H and Ntogkas, Dimitrios},
  journal={Mathematical Models and Methods in Applied Sciences},
  volume={31},
  number={01},
  pages={133--175},
  year={2021},
  publisher={World Scientific}
}

@article{bartels2017bilayer,
  title={Bilayer Plates: Model Reduction, $\Gamma$-Convergent Finite Element Approximation, and Discrete Gradient Flow},
  author={Bartels, S{\"o}ren and Bonito, Andrea and Nochetto, Ricardo H},
  journal={Communications on Pure and Applied Mathematics},
  volume={70},
  number={3},
  pages={547--589},
  year={2017},
  publisher={Wiley Online Library}
}

@article{bartels2022stable,
  title={Stable gradient flow discretizations for simulating bilayer plate bending with isometry and obstacle constraints},
  author={Bartels, S{\"o}ren and Palus, Christian},
  journal={IMA Journal of Numerical Analysis},
  volume={42},
  number={3},
  pages={1903--1928},
  year={2022},
  publisher={Oxford University Press}
}

@book{SteinShakarchi2003,
	author    = {Stein, Elias M. and Shakarchi, Rami},
	title     = {Fourier Analysis: An Introduction},
	series    = {Princeton Lectures in Analysis},
	volume    = {1},
	publisher = {Princeton University Press},
	year      = {2003}
}
	
\end{document}